%% file: gt.tex
\documentclass[11pt,reqno]{article}
\newif\ifcolored
\input{TexInput/symbols.tex}
\usepackage[normalem]{ulem}
\usepackage{authblk}

\author[1,3]{Jonas Cassel}
\author[1]{Fabio Schlindwein}
\author[2,3]{Peter Albers}
\author[1,3]{Christoph Schn\"{o}rr}
\affil[1]{\small Institute for Mathematics, Image and Pattern Analysis Group, Heidelberg University}
\affil[2]{Institute for Mathematics, Symplectic Geometry Group, Heidelberg University}
\affil[3]{Research Station Geometry and Dynamics, Heidelberg University}
\date{\small\today\normalsize} 
\newcommand{\subjclass}[2][2020]{%
  \par\noindent\textit{#1 Mathematics Subject Classification: }#2\par
}
\newcommand{\keywords}[1]{%
  \par\noindent\textbf{\textit{Keywords: }}#1\par
}

\title{Vector Bundle Attention \\ A Geometric Framework for Attention and Transformers\thanks{\textbf{Acknowledgements.} This work is funded by the Deutsche Forschungsgemeinschaft (DFG) under Germany's Excellence Strategy EXC-2181/1 - 390900948 (the Heidelberg STRUCTURES Excellence Cluster). This work is funded by the Deutsche Forschungsgemeinschaft (DFG), grant SCHN 457/17-2, within the priority programme SPP 2298: Theoretical Foundations of Deep Learning.}}

\begin{document}
\maketitle

\begin{abstract}
  Transformers are the dominant architecture in machine learning, yet a comprehensive mathematical model that explains their structure and gives their parameters an interpretation is still missing. We propose a geometric framework for attention mechanisms and transformers, built on the geometry of vector bundles and mean curvature flows, that works in both smooth and discrete settings. The starting point is to read a set of token feature vectors as samples of a section of a vector bundle. We define self-attention on Riemannian manifolds and prove that, for short diffusion times, it approximates the mean curvature flow of an immersion, with inverse temperature $\beta = 1/(4t)$. We then extend this construction to vector bundle self-attention (VBSA), introduce a natural notion of mean curvature flow for bundle sections and show that VBSA approximates the corresponding flow operator. Discretizing VBSA on exponential graphs gives \textit{voltage attention}. This is a variant of softmax dot-product attention in which the query, key and value matrices are replaced by a single matrix-valued edge parameter, the \textit{voltage}, which is a discrete version of the bundle \textit{connection}. Using this framework, we define vector bundle transformer layers, relate them to area minimization under spherical constraints and derive their discrete counterpart, the \textit{voltage transformer}. Restricting to voltages that are constant up to gauge transformations and replacing such gauge transformations with position-wise networks gives a neural parametrization. Under this parametrization, the familiar alternation of attention blocks and feed-forward blocks follows directly from the geometry, with voltage attention in place of QKV-attention. This positions the parameters of transformers in the setting of gauge theory and voltage graphs.
\end{abstract}
\newpage
\tableofcontents

\input{TexInput/introduction.tex}

\input{TexInput/prelim.tex}

\input{TexInput/mcf_tf.tex}

\input{TexInput/mcfA.tex}
\input{TexInput/DT-layers.tex}

\input{TexInput/conclusion.tex}

\appendix
\input{TexInput/proofs.tex}

\bibliographystyle{acm}
\bibliography{gt.bib}

\end{document}

%% file: TexInput/symbols.tex
\usepackage{libertine}
\usepackage{algpseudocode}
\usepackage{algorithm}
\usepackage{amsmath}
\usepackage{amssymb}
\usepackage{amsthm}
\usepackage{mathtools}
\usepackage{tikz-cd}
\usepackage{float}
\usepackage{wrapfig}
\usepackage[utf8]{inputenc}
\usepackage[
  colorlinks=true,
  pdfstartview=FitV,
  linkcolor=blue,
  citecolor=blue,
  urlcolor=blue
]{hyperref}
\usepackage{wasysym}
\usepackage[margin=2.5cm]{geometry}
\numberwithin{equation}{section}

\usepackage{etoc}          
\etocsettocstyle{\smallskip\textbf{\contentsname}\par\small}{} 

\usepackage[most]{tcolorbox}        
\tcbuselibrary{breakable}     
\usepackage{booktabs}
\usepackage{array}
\usepackage{enumitem}
\setlist{noitemsep, topsep=0pt}

\newtheoremstyle{bfnote}%
{}{}
{\itshape}{}
{\bfseries}{.}
{ }{\thmname{#1}\thmnumber{ #2}\thmnote{ (#3)}}

\newtheoremstyle{bfdef}%
{}{}
{}{}
{\bfseries}{.}
{ }{\thmname{#1}\thmnumber{ #2}\thmnote{ (#3)}}

\theoremstyle{bfnote}
\newtheorem{thm}{Theorem}[section]
\newtheorem{lm}[thm]{Lemma}
\newtheorem{prop}[thm]{Proposition}
\newtheorem{cor}[thm]{Corollary}

\theoremstyle{bfdef}
\newtheorem{defi}[thm]{Definition}
\newtheorem{rem}[thm]{Remark}

\ifcolored
\definecolor{thmblue}{RGB}{0,102,204}
\definecolor{lemgreen}{RGB}{0,128,0}
\definecolor{defred}{RGB}{128,0,0}
\definecolor{proporange}{RGB}{240,128,0}
\definecolor{prfgray}{RGB}{240,240,240}

\newtcolorbox{thmbox}{
  colback=thmblue!5!white,
  colframe=thmblue,
  breakable,
  left=1mm,right=1mm,top=1mm,bottom=1mm,
  boxrule=0.6pt
}

\newtcolorbox{lembox}{
  colback=lemgreen!5!white,
  colframe=lemgreen,
  breakable,
  left=1mm,right=1mm,top=1mm,bottom=1mm,
  boxrule=0.6pt
}
\newtcolorbox{defbox}{
  colback=red!20!white,
  colframe=defred,
  breakable,
  left=1mm,right=1mm,top=1mm,bottom=1mm,
  boxrule=0.6pt
}
\newtcolorbox{propbox}{
  colback=orange!20!white,
  colframe=defred,
  breakable,
  left=1mm,right=1mm,top=1mm,bottom=1mm,
  boxrule=0.6pt
}
\newtcolorbox{corbox}{
  colback=olive!20!white,
  colframe=defred,
  breakable,
  left=1mm,right=1mm,top=1mm,bottom=1mm,
  boxrule=0.6pt
}
\newtcolorbox{rembox}{
  colback=teal!20!white,
  colframe=defred,
  breakable,
  left=1mm,right=1mm,top=1mm,bottom=1mm,
  boxrule=0.6pt
}

\newtcolorbox{prfbox}{
  colback=prfgray,
  colframe=gray!60!black,
  breakable,
  left=1mm,right=1mm,top=1mm,bottom=1mm,
  boxrule=0.4pt
}
\definecolor{c5}{RGB}{152,78,163}
\newtcolorbox{eqbox}{
  colback=c5!20!white,
  colframe=gray!60!black,
  breakable,
  left=1mm,right=1mm,top=1mm,bottom=1mm,
  boxrule=0.4pt
}

\let\prf\proof
\let\endprf\endproof
\let\oldequation\equation
\let\endoldequation\endequation
\newenvironment{theorem}{
  \begin{thmbox}
  \begin{thm}}{
    \end{thm}
\end{thmbox}}
\newenvironment{lemma}{
  \begin{lembox}
  \begin{lm}}{
    \end{lm}
\end{lembox}}
\newenvironment{definition}{
  \begin{defbox}
  \begin{defi}}{
    \end{defi}
\end{defbox}}
\newenvironment{corollary}{
  \begin{corbox}
  \begin{cor}}{
    \end{cor}
\end{corbox}}
\newenvironment{remark}{
  \begin{rembox}
  \begin{rem}}{
    \end{rem}
\end{rembox}}
\newenvironment{proposition}{
  \begin{propbox}
  \begin{prop}}{
    \end{prop}
\end{propbox}}
\renewenvironment{proof}{
\begin{prfbox}\prf}{\endprf
\end{prfbox}}
\renewenvironment{equation}{
\begin{eqbox}\oldequation}{\endoldequation
\end{eqbox}}

\else
\newtcolorbox{mybox}[1]{
  enhanced,
  colback=green!5,           
  colframe=green!70!black,   
  coltitle=white,           
  fonttitle=\bfseries,
  title={#1},
  colbacktitle=green!70!black,
  boxed title style={
    boxrule=0pt
  },
  attach boxed title to top left={
    xshift=14cm,
    yshift = -3mm,
  },
  top=\tcboxedtitleheight,
  arc=2mm,
  boxrule=0.8pt
}

\newenvironment{theorem}{
\begin{thm}}{
\end{thm}}
\newenvironment{lemma}{
\begin{lm}}{
\end{lm}}
\newenvironment{definition}{
\begin{defi}}{
\end{defi}}
\newenvironment{corollary}{
\begin{cor}}{
\end{cor}}
\newenvironment{remark}{
\begin{rem}}{
\end{rem}}
\newenvironment{proposition}{
\begin{prop}}{
\end{prop}}
\fi

\newcommand\T{\mb{T}}

\newcommand\Ar{\mrm{Area}}
\newcommand\MC{\mrm{MC}}

\def\CC{C_{0}^{\infty}(M,\R^{d})} 
\def\n#1{\left\|#1\right\|}
\def\abs#1{\left|#1\right|}
\def\F{\mc{F}}
\def\f{\mfk{f}}
\def\S{\mc{S}}
\def\C{C^{\infty}(M,\R^{d})}
\def\Au{\mc{A}}
\def\As{\mc{A}_{\beta}}
\def\au{\mc{A}^{\scriptscriptstyle{M}}}
\def\as{\mc{A}^{\scriptscriptstyle{M}}_{\beta}}
\def\T{\mc{T}}
\def\w{\kappa}
\def\AAu{\mc{A}^{\scriptscriptstyle{E}}}
\def\AAs{\mc{A}^{\scriptscriptstyle{E}}_{\beta}}
\newcommand{\TT}{\mathcal{T}^{\scriptscriptstyle{E}}_\beta}
\def\wf{\omega_{\beta}^f}
\def\ws{\omega_{\beta}^{s}}
\def\s{\mfk{s}}

\newcommand{\mc}[1]{\mathcal{#1}}

\newcommand{\mrm}[1]{\mathrm{#1}}

\newcommand{\mbf}[1]{\mathbf{#1}}

\newcommand{\mfk}[1]{\mathfrak{#1}}

\newcommand{\la}{\langle}
\newcommand{\ra}{\rangle}

\newcommand{\R}{\mathbb{R}}

\newcommand{\veps}{\varepsilon}

\newcommand{\xxx}{\textcolor{red}{CITE }}

\DeclareMathOperator{\SO}{SO}

%% file: TexInput/introduction.tex
\section{Introduction}
\subsection{Motivation}\label{ssec:mot}
\textit{Transformers} \cite{vaswaniAttentionAllYou2023} are ubiquitous in the machine learning landscape. Originally designed for machine translation, transformers are the dominant architecture for a broad range of learning tasks due to their favorable scaling properties. Despite their wide adoption and success, there is no \textit{comprehensive theoretical model} for transformers, with the consequence that fundamental properties have only been studied \textit{empirically}. While this does not impact their use practice, it limits the \textit{interpretability} of the parameters of transformers, resulting ultimately in the \textit{alignment problem} \cite{milliereAlignmentProblemContext2023}.

This deficiency has also been recognized by the mathematical machine learning community and produced many attempts to embed the transformer architecture in a deeper mathematical context. We refer to Section~\ref{ssec:rel} for references to the respective prior work. This work is devoted to extending this direction of research by providing a novel formalism and perspective on transformer architectures based on the \textit{geometry of vector bundles and mean curvature flows}. While most of the prior work is based on \textit{mean field formalisms} for transformers, we provide a \textit{geometric framework} in both \textit{discrete and continuous settings}.

\begin{figure}
\centering
\includegraphics[width=1\textwidth]{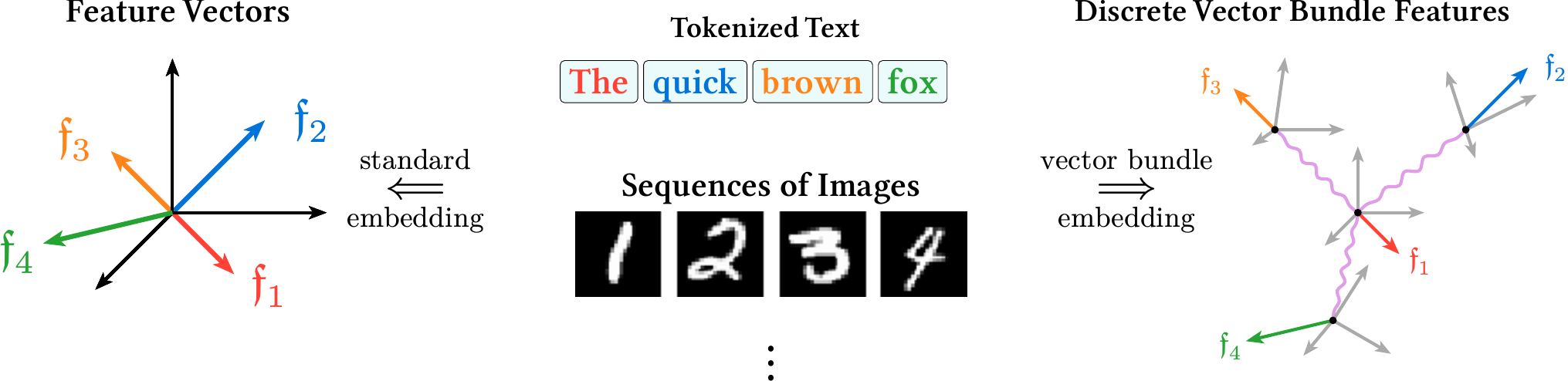}
\caption{
  \textbf{Feature vector representations.} In machine learning, various data modalities are represented by feature vectors. Most commonly, feature vectors are thought of as vectors in a shared vector space, regardless of \textit{context} (temporal position in sequence, spatial position in image, etc.). We propose a different perspective on feature vectors, where features from distinct contexts belong to \textit{distinct vector spaces}. The different vector spaces are joined together along a graph representing the context of the data.
  Features in neighboring vector spaces may be compared after \textit{parallel transport} between the vector spaces.
  Our perspective corresponds to modeling feature vectors in terms of \textit{discrete vector bundle sections}.
}
\label{fig:features}
\end{figure}

\begin{figure}
\centering
\includegraphics[width=.9\textwidth]{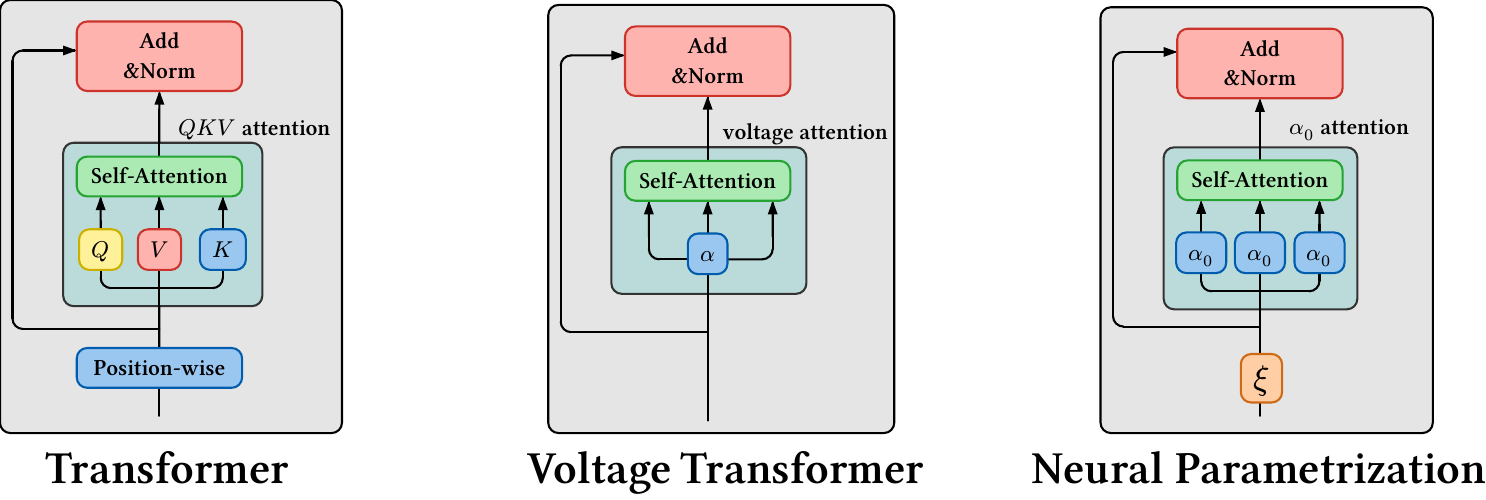}
\caption{
\textbf{Comparison of transformer architectures.} \textbf{left:} The well-known transformer architecture induced by the Key-Query-Value (QKV) attention mechanism.
\textbf{middle:} Our \textit{voltage transformer} architecture based on the geometry of vector bundles. Compared to the familiar transformer, the position-wise operations are missing and \textit{voltage attention} replaces QKV attention.
\textbf{right:} Neural parametrization of the voltage transformer. In this parametrization, position-wise layers are reintroduced via \textit{gauge transformations $\xi$} and voltage attention is simplified.
}
\label{fig:tfa}
\end{figure}

\begin{figure}[t]
\centering
\includegraphics[width=.7\textwidth]{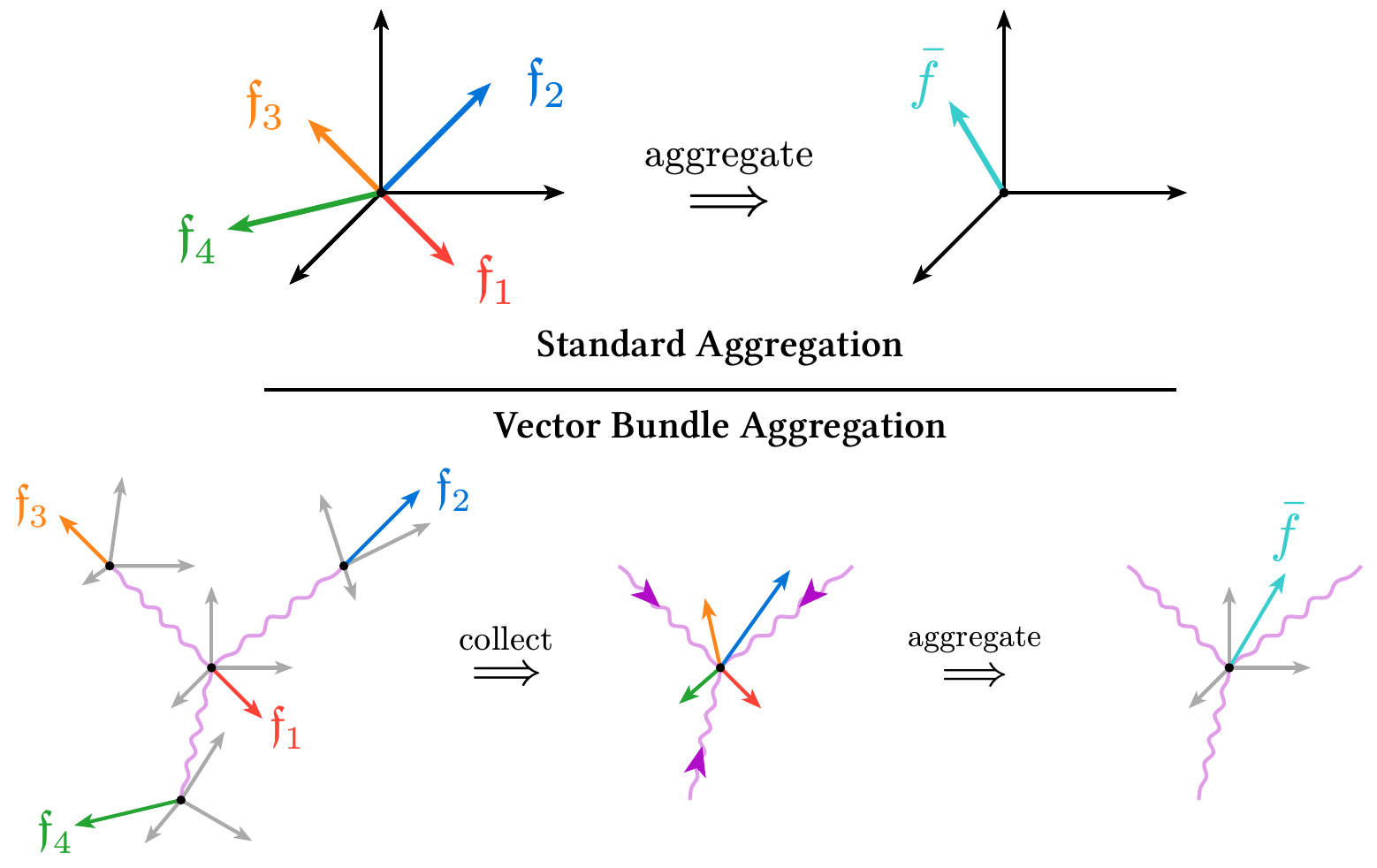}
\caption{
  \textbf{Feature aggregation.} Attention mechanisms are based on the \textit{aggregation} of feature vectors. When features live in a shared vector space, aggregation is performed by adding the vectors.
  According to our vector bundle perspective on feature vectors, features from different contexts are hosted in distinct vector spaces. The features must be transported to a common vector space before they can be added together. Transportation of feature vectors is realized by \textit{graph voltages}, which are discrete representations of vector bundle connections, illustrated by the purple edges. Our \textit{voltage attention} mechanism performs aggregation similarly to QKV-attention but respects the discrete vector bundle structure.
}
\label{fig:agg}
\end{figure}

\begin{figure}[t]
\centering
\includegraphics[width=.8\textwidth]{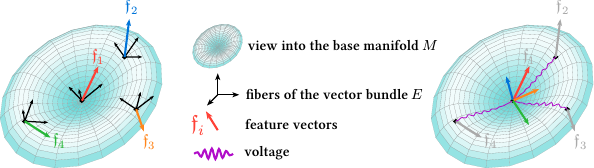}
\caption{
  \textbf{Geometric context.}
  Our discrete vector bundle interpretation for data derives from the theory of vector bundles. When the base graph of feature vectors arises as the discretization of a manifold $M$, then the features can be understood as the discretization of a section $s$ of a vector bundle $E$ over $M$. The distinct vector spaces are then represented by individual \textit{fibers of the vector bundle} and the voltage between the vector spaces is induced by \textit{parallel transport} on the vector bundle.
}
\label{fig:emb}
\end{figure}

Our work is guided by the following principles.
\begin{enumerate}
  \item Formulate attention mechanisms and transformers based on geometric principles.
  \item Smooth and discrete theory must be related by geometrically consistent discretization.
  \item The associated parameter spaces should inherit a geometric interpretation.
\end{enumerate}
This program is achieved using a \textit{vector bundle} formalism based on the observation that a set of feature vectors $\mfk{f} = \{\mfk{f}_{i} \in \R^{d}\}_{i =1}^{N}$ can be interpreted as samples of a \textit{vector bundle section}, see Figure~\ref{fig:features}. By devising geometrically consistent processing architectures for vector bundle sections, we construct \textit{attention mechanisms} and \textit{transformers}. The smooth methods induce, after discretization, discrete transformer layers that are influenced by the geometric design. The difference between our approach and the widely used Key-Query-Value (QKV) transformers is that the attention mechanism is replaced by a geometrically flavored \textit{voltage attention}, introduced in this work (Figures~\ref{fig:tfa} and \ref{fig:agg}). The parameters of our transformer layers arise as the discretization of an \textit{Ehresmann connection} of the vector bundle which defines their geometric interpretation (Figure~\ref{fig:emb}). 

\subsection{Summary}\label{ssec:results}
We devise a theoretical framework for attention and transformer methods on vector bundles. After suitable discretization, our \textit{vector bundle self-attention (VBSA)} mechanism can be implemented in terms of \textit{voltage attention}, a variant of discrete attention closely related to $QKV$-attention from \cite{vaswaniAttentionAllYou2023}.
Voltage attention calculates attention weights in terms of dot products and softmax, but the parameters enter the picture in a different way. In particular, the parameter matrices $Q,K,V$ are replaced by a single parameter $\alpha$, the \textit{voltage}.

Furthermore, we generalize the notion of \textit{mean curvature flows} naturally from manifolds to vector bundles and prove that VBSA can be understood as an approximation of the mean curvature flow operator.

Based on the VBSA formalism, we derive a processing scheme for discrete feature vectors, which we call the \textit{voltage transformer}.
We show that this transformer can be parametrized such that the resulting architecture exhibits the familiar alternation between attention blocks and `position-wise' blocks. Our model differs from the traditional transformer architecture in that the $QKV$-attention mechanism is replaced by our voltage attention. The other parts of the transformer architecture (normalization and MLP blocks) remain unchanged. Our network layer can be trained in the same way as traditional transformer layers. The voltage transformer has a more structured parameter space than the $QKV$-transformer, since its voltage parameter $\alpha$ can be interpreted in the graph theoretic context of \textit{voltage graphs} \cite{grossTopologicalGraphTheory1987} and in the geometric context as a \textit{vector bundle connection}.

Section~\ref{sec:prelim} introduces the background from differential geometry and attention mechanisms.
Section~\ref{sec:mcf} prepares the introduction of attention mechanisms on vector bundles in Section~\ref{sec:mcfa}. We define an \textit{attention mechanism on manifolds} and show how it can be related to mean curvature flows. We also provide a discretization scheme which establishes a direct connection to discrete self-attention.
Section~\ref{sec:mcfa} extends this formalism to \textit{vector bundles} by defining VBSA. Following our setup, we are able to prove that attention on vector bundles can also be related to a generalized notion of mean curvature flows. Furthermore, this section introduces \textit{voltage attention} as the core concept of this work. We show that vector bundle self-attention can be discretized in terms of voltage attention.
Section~\ref{sec:layers} then derives transformer operators on vector bundles based on VBSA. Furthermore, this transformer operator can be approximated, after discretization, by \textit{voltage transformers}, which are transformer architectures derived from our voltage attention mechanism. We introduce a parametrization of the voltage transformer which allows for an efficient implementation through alternating attention blocks and `position-wise' blocks.

This paper is devoted to the \textit{theoretical framework} of transformer methods on vector bundles. Evaluation and benchmarking of our architectures will be reported in future work.

\subsection{Related Work}\label{ssec:rel}
The paper touches on several topics of differential geometry and data science such that we cannot give an exhaustive account of all the relevant prior research. We provide a summary of literature relating to the context of this work.

\paragraph{Smooth Manifolds, Vector Bundles and Heat Kernels}
For general textbooks on smooth and Riemannian manifolds see \cite{leeRiemannianManifoldsIntroduction1997,jostRiemannianGeometryGeometric2017}. The theory of vector bundles can be found in \cite{milnor1974characteristic,husemollerFibre1994}, but this work is more focused on the gauge theory aspects of vector bundles as defined in \cite{Taubes:2011aa,hamiltonMathematicalGaugeTheory2017,baumEichfeldtheorieEinfuehrungDifferentialgeometrie2014}. The theory of Laplacians and heat kernels on manifolds is discussed in \cite{chavelEigenvaluesRiemannianGeometry1984,grigoryanHeatKernelAnalysis2012}. Another important aspect is asymptotic expansions of heat kernels \cite{varadhanBehaviorFundamentalSolution1967,avramidiHeatKernelMethod2015}. Laplacians and heat kernels can also be extended from manifolds to vector bundles, with similar asymptotic expansions as in the scalar case \cite{berlineHeatKernelsDirac2004}. For more detailed and focused expositions, we refer to \cite{ndumuHeatKernelExpansions2009,guneysuSmoothHeatKernels2017} and \cite{norrisPathIntegralFormulae1993a}. Another useful reference is \cite{baerSpin2011}.

\paragraph{Manifold Discretization and Learning}
Manifold discretization and learning is a vast and expanding field of research. Early results originate from geometry-based image processing \cite{malladiImageProcessingFlows1996,sochenGeneralFrameworkLow1998}, while more recent work employs more general notions of discrete manifolds and their differential operators \cite{heinGraphsManifoldsWeak2005,desbrunDiscreteExteriorCalculus2005,coifmanDiffusionMaps2006,singerGraphManifoldLaplacian2006a,heinGraphLaplaciansTheir2007a,belkinTheoreticalFoundationLaplacianbased2008} and \cite{wangMovingLeastsquareMethod2010}. Also closely related is the field of topological data analysis \cite{edelsbrunner2010computational}. The works \cite{craneGeodesicsHeatNew2013,craneHeatMethodDistance2017,mcinnesUMAPUniformManifold2020a,trillosFermatDistancesMetric2023} analyze how metric and topological properties of manifolds can be reconstructed from finite point clouds. 

\paragraph{Mean Curvature Flows in Geometry and Data Science}
General references on the mean curvature flow are \cite{huiskenFlowMeanCurvature1984,smoczykMeanCurvatureFlow2012,haslhoferLecturesMeanCurvature2024a}. See also the lecture notes \cite{martinINTRODUCTIONMEANCURVATURE} and works on minimal surfaces \cite{Osserman:1986aa,ossermanMinimalSurfacesGauss1980,Dierkes:2010aa}. Mean curvature flows have also been widely used in PDE-based image processing, examples of which include \cite{malladiImageProcessingFlows1996,sochenGeneralFrameworkLow1998} and \cite{duitsTotalVariationMean2019}. Another connection between image processing and mean curvature flows is given by the `MBO scheme' \cite{merrimanMotionMultipleJunctions1994} which is of particular interest for this work because the idea of approximating mean curvature flow on short time scales by heat diffusion is also central for us. See also \cite{bertozziDiffuseInterfaceModels2012,vangennipMeanCurvatureThreshold2014}.

\paragraph{Vector Bundle Methods in Machine Learning and Data Science}
Vector and fiber bundle methods in data science are an emerging field of research. See \cite{weiler2023EquivariantAndCoordinateIndependentCNNs,gerkenGeometricDeepLearning2021} for an overview and introduction. More classical approaches to image processing include \cite{batardHeatEquationsVector2011,batardPolyakovActionRGEquivariant2012,batardCovariantDerivativesTheir2014,batardClassGeneralizedLaplacians2014}. Bundle methods are also relevant for geometric deep learning \cite{bronsteinGeometricDeepLearning2021}, via various forms of parametrized network architectures \cite{bodnarNeuralSheafDiffusion2023,bambergerBundleNeuralNetworks2024a,casselBundleScaleSpaces2025,andersdotterSteerableNeuralODEs2026a,sherryDiffusionShockPDEs2026}. A theory of connections on \textit{discrete} fiber bundles is developed in \cite{leokDiscreteTheoryConnections2005} in close parallel to lattice gauge theory from theoretical physics \cite{gattringerQuantumChromodynamicsLattice2010}. Furthermore, \cite{singerVectorDiffusionMaps2011} constructs Laplacians on discrete vector bundles and \cite{gaoGeometrySynchronizationProblems2019} connects synchronization problems on graphs and the geometry of fiber bundles. See also \cite{cassel2025yangmillsmeetsdata} for a discrete Yang-Mills theory in the context of synchronization problems on graphs and equivariant methods for data analysis.

\paragraph{Formalization of Transformer Architectures}
Transformer networks were introduced in \cite{vaswaniAttentionAllYou2023} and have gained mass popularity in the deep learning community. The basic architecture has been extended and modified in numerous ways, see e.g. \cite{velickovicGraphAttentionNetworks2018,dosovitskiyImageWorth16x162021} or \cite{linSurveyTransformers2021,muComprehensiveSurveyMixtureofExperts2026} for survey articles. Much progress also has been made regarding the formalization of transformer architectures. One approach is to analyze dynamical systems whose discretization mimics the transformer layer update rule, naturally combined with mean field limits \cite{sanderSinkformersTransformersDoubly2022,geshkovskiMathematicalPerspectiveTransformers2025,barboniTrainingInfinitelyDeep2026,furuyaFunctionGraphTransformers2026}. This is interpreted as infinite depth and width limits of transformer architectures. More work on mean field modeling includes \cite{biswalUniversalApproximationMeanField2024,shihTransformersNeuralOperators2025,calvelloContinuumAttentionNeural2025a,castinUnifiedPerspectiveDynamics2026,furuyaTransformersAreUniversal2025,furuyaTransformersLensSupportpreserving2025,burgerAnalysisMeanfieldModels,geshkovskiMeasuretoMeasureInterpolationUsing2026}. Another attempt to formalize parts of the transformer architecture employs structured state space models \cite{guMambaLinearTimeSequence2024}. In addition, several works analyze the transformer architecture through the lens of discrete manifold and heat kernel methods such as \cite{ruanUnderstandingHowAttention2024,sipioCurvedSpacetimeTransformer2025,curryHeatKernelAttention2026}. \cite{wangCurvatureMeetsBispectrum2025,wangMaximalGaugeSymmetry2025} discuss gauge symmetries in the parameter spaces of transformer architectures.

\phantom{x}\\
 
We clarify similarities and points of distinction between our methods and the state of the art. 

\paragraph{General Distinctions}
To the best of our knowledge, our formulation of attention and transformers on manifolds and vector bundle is genuinely novel, as is our voltage attention and voltage transformer formalism (cf. Section~\ref{ssec:disc-vb} and \ref{sec:layers}). Furthermore, the connection between mean curvature flows and attention mechanisms is also new.

\paragraph{Mean Field Methods}
The mean field methods along the lines of \cite{geshkovskiMathematicalPerspectiveTransformers2025,barboniTrainingInfinitelyDeep2026,furuyaFunctionGraphTransformers2026} are motivated by a similar goal of defining a continuous formulation of transformer architectures.
While these methods focus on measure-theoretic foundations, we formalize transformers \textit{geometrically}.
The main difference is that our methods are based on the geometry of immersed manifolds, mean curvatures and vector bundles, which differs from the mean field perspective.
Another viewpoint on this distinction results from considering their respective motivations from physics.
The mean field perspective models an \textit{ensemble of particles} in terms of a \textit{continuous fluid medium}, whereas our method describes the continuous system in terms of \textit{vector fields}, represented as sections of a vector bundle.
These two perspectives differ in how they model interactions of the discrete particle system.
In the mean field perspective, the particles interact purely based on their proximity in feature space, whereas in the vector field picture the interactions are also sensitive to the spatial locations of particles in the base space.
In the language of physics, the mean field limit provides a \textit{thermodynamic} description of the discrete system and our method is based on a \textit{field theoretic} description.
This is underlined by the relevant PDE systems that generate time evolution in both approaches. The motivating PDEs of the mean field perspective are the \textit{continuity equations} from fluid dynamics, compared to the geometric \textit{mean curvature flow} in our formulation.

\paragraph{Heat Kernel Methods}
The approach \cite{ruanUnderstandingHowAttention2024} relates the attention mechanism directly to heat kernels on manifolds, which is closely related to our perspective. Our method identifies the mean curvature flow as the generator of attention mechanisms, whereas their method uses the \textit{drift-diffusion process}. Furthermore, we extend our PDE formalism from the manifold setting towards vector bundles. Instead of interpreting the parameters of the attention mechanism as a \textit{pseudo-metric}, we interpret them in terms of \textit{connections} of vector bundles. 
\cite{curryHeatKernelAttention2026} also relates attention to heat kernel processes, but only in the discrete setting.

\paragraph{Gauge Symmetries in Transformers}
Since our voltage attention is based on \textit{vector bundle gauge theory}, the notion of \textit{gauge symmetry} is also relevant to this work. Section~\ref{sec:mcfa} and Section~\ref{ssec:algo} both make use of gauge symmetries for reparametrizations in our architecture. See in particular Remark~\ref{rem:gauge-choice}. This differs, however, from the notion of gauge symmetry in \cite{wangCurvatureMeetsBispectrum2025,wangMaximalGaugeSymmetry2025}. Our gauge symmetry is based on the vector bundle modeling scheme and voltage attention, whereas theirs discusses gauge symmetries in the parameter space of the QKV-transformer. The two notions of gauge symmetry describe the same phenomenon, but in different settings.

\subsection{Contributions}
The main contributions of this work are the following.
\begin{enumerate}
  \item Definition~\ref{def:A-omega} introduces a smooth attention formalism on manifolds.
  \item This smooth version of attention is related to discrete self-attention (Theorem~\ref{thm:disc-mfd}) and mean curvature flows (Theorem~\ref{thm:mcf-approx}) and thus reveals a direct relationship between mean curvature flows and discrete attention mechanisms.
  \item Definition~\ref{def:vbsa} introduces VBSA. Definition~\ref{def:vb-mcf} defines a natural extension of mean curvature flows to vector bundles.
  \item Theorem~\ref{thm:mcfa} shows that VBSA can be understood as an approximation of the vector bundle mean curvature operator. Theorem~\ref{thm:disc-vb} discretizes VBSA and relates it to voltage attention.
  \item Section~\ref{sec:layers} introduces the notion of transformer layers on vector bundles, and clarifies how they can be approximated using voltage transformers and evaluated on discrete data.
\end{enumerate}

%% file: TexInput/prelim.tex
\section{Preliminaries}\label{sec:prelim}

\subsection{Basic Setup}\label{ssec:prel-basic}

\paragraph{Feature Vectors}
\textit{Feature vectors} are collections of $d$-dimensional vectors, denoted by lowercase Fraktur symbols $\mfk{f} = \{\mfk{f}_{i} \in \R^{d} \mid i \in [N]\}$. The space of such feature vectors is denoted by $\F = \R^{N \times d}$. Here and elsewhere in the text, the notation $[N]$ means the set $[N] = \{1,\ldots,N\}$ for any natural number $N$.

\paragraph{Smooth Manifolds and Riemannian Metrics}
We denote by $M$ a smooth, closed, oriented manifold of dimension $n$, with smooth functions $\C$. We will equip $M$ with several choices for Riemannian metrics $g \in \Gamma(T^{*}M^{\otimes 2})$. Once such a choice has been made, we denote by $\exp_{x}$ the associated Riemannian exponential map defined on a neighborhood of the origin of
$T_{x}M$. Points of $M$ are denoted by small Latin letters $x,y,z$ etc. If $U \subset M$ is an open subset with coordinate chart $K : U \to \R^{n}$, we denote the images of points by bold letters $K(x) = \mbf{x}$. 

\paragraph{Injectivity Radius and Riemannian Balls}
If the metric on $M$ is defined, we let $\veps > 0$ denote the
injectivity radius of $M$, which is the largest radius such that
$\exp_{x}|_{B_{\veps}}$ is a diffeomorphism onto its image for all $x
\in M$, where $B_{\veps} \subset T_{x} M $ is the open ball of radius
$\veps$ with respect to the Euclidean metric on $T_{x} M$. For any $x
\in M$, we denote by
\begin{equation}\label{eq:def-Ux}
  U_{x} = \exp_{x}(B_{\veps})
\end{equation}
the Riemannian ball around $x$ with radius $\veps$, which is a non-empty open subset
containing $x$. The set $U_{x}$ can be parametrized by tangent
vectors $v \in B_{\veps} \subset T_{x} M$ under $\exp_{x}$ which
becomes a radial isometry with respect to Riemannian normal coordinates \cite[Corollary~1.4.2]{jostRiemannianGeometryGeometric2017} 
\begin{equation}
  d(x,\exp_{x}(v)) = \n{v},  \qquad v \in B_{\veps}
\end{equation}
where $\n{\cdot}$ is the Euclidean norm on the tangent space and $d$ is
the distance function on $M$ induced by the Riemannian metric $g$.

\paragraph{Integrals}
We denote the integral of a vector-valued function $f \in \C$ over
subsets $U\subset M$
\begin{equation}\label{eq:intU}
  \int_{U} f(x) dx,
\end{equation}
where $dx$ denotes the \textit{Riemannian integral measure} induced by the metric $g$, and the integral is defined componentwise, i.e. the component functions $f^{i} : M \to \R, i \in [d]$ are integrated separately. The integral is defined in terms of coordinate integrals and partitions of unity, we refer to \cite{leeRiemannianManifoldsIntroduction1997} for the precise definitions. 

The integral can be simplified if the subset $U$ is a coordinate chart. In a coordinate chart $U \subset M$ with chart map $K : U \to \R^{n}$ and local coordinates $\mbf{x}$, the measure $dx$ has a density with respect to the Lebesgue measure $d \mbf{x}$ on the coordinate domain. If $g(\mbf{x})$ denotes the $n \times n$ matrix representing $g$ in the coordinate system $\mbf{x}$, the integral can be expressed locally as
\begin{equation}
  \int_U f(x)dx = \int_{K(U)} f(\mbf{x}) \sqrt{\det g(\mbf{x})} d\mbf{x}.
\end{equation}

\paragraph{Notation and Symbols}
For the reader's convenience, we list the notation of the major concepts that will be introduced in the remainder of the paper.
\begin{center}
\textbf{Established notions of attention and transformers}  \\
\begin{tabular}[H]{c|c}
  \hline\hline
  $\w$ & discrete convex weights for attention mechanism \\\hline
  $\Au_{\w}$ & attention mechanism parametrized by weights $\w$ \\\hline
  $\As$ & basic self-attention \\\hline
  $\Au_{\scriptscriptstyle{QKV}}$ & QKV-self-attention  \\\hline
  $\T_{\scriptscriptstyle{QKV}}$ & QKV-transformer  \\\hline
  \hline
\end{tabular}
\end{center}
\begin{center}
\textbf{General notation} \\
\begin{tabular}[H]{c|c}
  \hline\hline
  $\f \in \F$ & collection of feature vectors, feature matrix \\\hline
  $\mc{G} = (\mc{V},\mc{E})$ & data graph\\\hline
  $M$ & smooth, closed, oriented manifold\\\hline
  $G$ & Lie group with $d$-dimensional orthogonal representation $\rho$ \\\hline
  $E$ & $G$-associated vector bundle over $M$ (with connection) \\\hline
  $X$ & finite subset of $M$, stencil sites \\\hline
  $f \in \C$ & smooth function over $M$ \\\hline
  $f \in C_{0}^{\infty}(M,\R^{d})$ & smooth \textit{immersion} over $M$ \\\hline
  $s \in \Gamma(E)$ & section of a vector bundle $E$ \\\hline
  $s \in \Gamma_0(E)$ & \textit{immersive} section of a vector bundle $E$ \\\hline
  $\omega$ & convex weights on $M$ \\ \hline
  $Df$ &  structure tensor of $f$ \\\hline
  $Ds$ &  structure tensor of $s$ \\\hline
  $\Ar$ & area functional (on vector bundle and manifold, context sensitive) \\\hline
  $\MC$ & mean curvature (on vector bundle and manifold, context sensitive) \\\hline
  \hline
\end{tabular}
\end{center}
\begin{center}
\textbf{Novel notions of attention and transformers} \\
\begin{tabular}[H]{c|c}
  \hline\hline
  $\au_{\omega}$ & manifold attention parametrized by $\omega$ \\ \hline
  $\as$ & manifold self-attention \\ \hline
  $\AAu_{\omega}$ & vector bundle attention parametrized by $\omega$ \\ \hline
  $\AAs$ & vector bundle self-attention \\\hline
  $\TT$ & vector bundle transformer \\\hline
  $\Au_{\alpha}$ & voltage attention \\\hline
  $\T_{\alpha}$ & voltage transformer \\
  \hline\hline
\end{tabular}
\end{center}

\subsection{Attention Mechanism}\label{ssec:prel-A}
The \textit{attention mechanism} is a transformation of feature vectors $\f \in \F$ acting by \textit{convex combination}, denoted in the following by $\Au : \F \to \F$.
Convex averaging techniques are relevant in the research on classical machine learning and data science, dating back to \textit{archetycal analysis} \cite{Cutler:1994aa}. For more recent developments in this direction and generalizations see \cite{Seth:2016aa,Alcacer:2026aa} and the references therein. In the specific form of \textit{QKV-self-attention} maps inside \textit{transformer architectures}, attention has found numerous applications in the context of deep learning, see e.g. \cite{vaswaniAttentionAllYou2023,dosovitskiyImageWorth16x162021,liuSwinTransformerHierarchical2021}.

A goal of this work is to \textit{extend the attention method from discrete feature spaces to spaces of smooth functions}, i.e. an infinite dimensional variant of the attention mechanism. This section defines the general framework for the attention mechanism based on arbitrary convex weights.

We consider a generalized form of the attention mechanism
based on graphs. That is, the set of tokens $[N]$ will be interpreted
as the node set of a graph $\mc{G} = (\mc{V},\mc{E})$ and attention
is introduced as \textit{graph attention} similarly to
\cite{velickovicGraphAttentionNetworks2018}.
This provides a more flexible setting where tokens attend to a subset of tokes, defined by the graph relation on $\mc{G}$ and includes fully connected attention and causally masked attention as special cases. This implies that the token feature vectors $\f \in \F$ are interpreted as node features on the graph $\mc{G}$.

The edge relation defined by $\mc{G}$ is denoted by $\sim$ and the set of connected vertices is denoted
\begin{equation}\label{eq:def-VE}
  \mc{V}^{\mc{E}} \coloneqq \{ (i,j) \in \mc{V}^{2} \mid i \sim j \}.
\end{equation}
For a given edge $i \sim j$ the set $\mc{V}^{\mc{E}}$ contains \textit{both pairs} $(i,j)$ and $(j,i)$. An \textit{edge function} on $\mc{G}$ is a mapping
\begin{equation}
  \w : \mc{V}^{\mc{E}} \to \R.
\end{equation}
The values of the function $\w$ are denoted by subscripts $\w(i,j) =
\w_{ij}$ and we point out that such a function is not required to be
symmetric $\w_{ij} \neq \w_{ji}$ in general. Also self-edges $i \sim i$ are allowed.

We consider attention methods based on \textit{convex edge weights} on graphs, defined as normalized positive edge \textit{functions}
\begin{equation}\label{eq:def-kappa}
  \w : \mc{V}^{\mc{E}} \to \R_{+}, \qquad \sum_{j \sim i} \w_{ij} = 1, \quad \forall i \in \mc{V}, \quad \text{where} \quad \sum_{j\sim i} \coloneqq \sum_{j : j \sim i}.
\end{equation}
Such convex weights induce an \textit{attention-function}, which is
the linear weighted graph averaging operator
\begin{equation}\label{eq:def-aw}
  \Au_{\w} : \F \to \F ; \qquad \Au_{\w}(\f)_{i} = \sum_{j \sim i} \w_{ij} \f_{j}, \quad i \in \mc{V}.
\end{equation}
\textit{Self-attention}, or more precisely scaled dot-product
self-attention, is a special case of the former, where the weights
$\w$ are calculated based on the token vectors $\f$ as
\begin{equation}
  \w_{ij}^{\beta\f} = \frac{e^{2\beta \la \f_{i} , \f_{j} \ra}}{\sum_{k \sim i}
  e^{2\beta \la \f_{i} , \f_{k} \ra}}, \qquad \beta \in \R_+, (i,j) \in \mc{V}^{\mc{E}}
\end{equation}
with scaling factor $\beta$.
The averaging
operator associated to these weights is the self-attention operator, denoted by
\begin{equation}
  \As : \F \to \F ; \qquad \As(\f)_{i} = \sum_{j \sim i}
  \w^{\beta\f}_{ij} \f_{j}.
\end{equation}
In particular, the operator $\As$ is nonlinear and its only parameter is the scaling factor $\beta$. This variant of self-attention was considered in \cite{geshkovskiMathematicalPerspectiveTransformers2025} as a mathematical formalization of the self-attention mechanism used in machine learning models.

Variants of self-attention with learnable parameters (in particular QKV-attention) and associated \textit{transformer layers} are discussed in Section~\ref{sec:layers}. The main goal of this work is the interpretation of discrete attention mechanisms in a \textit{geometric context}, specifically by relating attention operators to heat kernels on manifolds. 

\subsection{Laplacians and Heat Kernels}\label{ssec:prel-Delta}
We briefly introduce the notion of heat kernels on Riemannian manifolds, which will be a main ingredient of the theory developed in Sections~\ref{sec:mcf} and \ref{sec:mcfa}. This subsection cannot give an exhaustive account of the theory of Laplacians and heat kernels, we refer to \cite{chavelEigenvaluesRiemannianGeometry1984,berlineHeatKernelsDirac2004,jostRiemannianGeometryGeometric2017} for further reading.

Let $g$ denote a Riemannian metric on $M$. Given
such a metric, one can define a \textit{Laplacian operator} on $M$,
a differential operator acting on smooth functions
\begin{equation}
  \Delta : \C \to \C ; \qquad \Delta = * d * d.
\end{equation}
The metric $g$ is dropped in the notation here and the $*$ denotes
the Hodge-star operator induced by $g$. In local coordinates on $M$,
the Laplacian can be calculated explicitly as
\begin{equation}\label{eq:def-LB}
  \Delta f =  \sum_{\mu,\nu = 1}^{n} \frac{1}{\sqrt{\det g}} \partial_{\mu}
  (\sqrt{\det g} g^{\mu \nu} \partial_{\nu} f).
\end{equation}

Of particular interest for us is the \textit{heat equation}, which is a
geometric evolution equation associated to the Laplacian operator.
The heat equation defines a dynamics for differentiable
one-parameter families of smooth functions $\{ f_{t} \in \C \}_{t \in
\R_{+}}$. Such a family $f_{t}$ satisfies the heat equation, if
\begin{equation}
  \partial_{t} f_{t} = \Delta f_{t}, \qquad \forall t \in \R_{+}
\end{equation}
The \textit{heat flow} $\Phi_{t}$ is the flow of the dynamical
system generated by the heat equation. A given function $f \in \C$
is embedded into a differentiable family $\{\Phi_{t}(f)\}$ satisfying
the heat equation and $\Phi_{0}(f) = f$. The heat flow can be defined
as the one-parameter family of operators
\begin{equation}
  \Phi_{t} : \C \to \C ; \qquad \partial_{t} \Phi_{t}(f) =
  \Delta \Phi_{t}(f) ,\qquad \Phi_{0}(f) = f , \qquad \forall t \in \R_{+}
\end{equation}
and encoded in terms of the \textit{heat kernel},
which is a corresponding one-parameter family of integral kernels $p_{t}$ on $M$,
allowing to represent the heat flow as an integral operator
\begin{equation}\label{eq:pt-Phit}
  p_{t} :  M \times M \to \R , \qquad \Phi_{t}(f)(x) =
  \int_{M} p_{t}(x,y) f(y) dy , \qquad \forall t \in \R_{+}
\end{equation}

The heat kernel can be approximated by an asymptotic series
in the following way \cite[Thm. 2.30]{berlineHeatKernelsDirac2004}.
There exists a $m>0$, such that
\begin{equation}
  \max_{x,y \in M}|p_{t}(x,y) - \widehat{p}_{t}(x,y)| = \mc{O}(t^{m-n/2}) , \qquad
  \forall x,y \in M
\end{equation}
where $\widehat{p}$ is of the form
\begin{equation}
  \widehat{p}_{t}(x,y) = q_{t} ( 1 + t a_{1}(x,y) + t^{2} a_{2}(x,y) +
  \cdots  + t^{m} a_{m}(x,y)),
\end{equation}
where $a_{i} : M \times M \to \R$ are smooth functions. The leading
term in the expansion around $t \to 0$ is
\begin{equation}\label{eq:def-qt}
  q_{t}(x,y) =
  \begin{dcases}
    j(x,y)^{-1/2} \frac{e^{- d^{2}(x,y)/4t  }}{(4 \pi t)^{n/2}}, &
    y \in U_{x}, \\
    0, & \text{else},
  \end{dcases}
\end{equation}
where
\begin{equation}\label{eq:def-jxy}
  j(x,y) = |\det (d \exp_{x})|_{\exp_{x}^{-1}(y)}|.
\end{equation}

\begin{remark}[smooth variant of $q_{t}$]\label{rem:smooth-q}
  In \cite{berlineHeatKernelsDirac2004} a smooth variant of $q_{t}$ is used; instead of a hard cutoff at the injectivity radius, a smooth bump function is used. The variant that we present does not formally qualify to apply the results from \cite{berlineHeatKernelsDirac2004}. We will ignore this discrepancy in this work and treat the function $q_{t}$ like a smooth function. We assume this perspective for two reasons. First and foremost, all of our results can also be derived when using the smooth variant of $q_{t}$ with some additional bookkeeping. Using the variant with the hard cutoff makes our arguments more concise. Secondly, the hard cutoff is indistinguishable from the smoothed version in practice. Applying an arbitrarily small mollification to the hard cutoff will result in a suitable smooth function.
\end{remark}
The interpretation of this result is that the heat kernel acts like a
Gaussian smoothing kernel to the order of approximation. This is
corroborated by the  $L^{1}$-estimate
\begin{equation}\label{eq:l1-est}
  \int |p_{t}(x,y) - q_{t}(x,y)| dy  = \mc{O}(t) , \qquad \forall x \in M,
\end{equation}
derived from
\begin{align}
  \int |p_{t}(x,y) - q_{t}(x,y)| dy
  &\leq
  \int | p_{t}(x,y) - \widehat{p}_{t}(x,y) | dy  +  \int |\widehat{p}_{t}(x,y) -
  q_{t}(x,y)| dy \\
  &= \mc{O}(t^{m - n/2} ) + \int_{U_{x}} q_{t} |t a_{1}(x,y) + \cdots
  + t^{m} a_{m}(x,y) | dy \\
  &= \mc{O}(t^{m - n/2}) + \mc{O}(t) = \mc{O}(t)
\end{align}
The second term behaves as $\mc{O}(t)$ since $q_{t}$ converges in the
$t \to 0$ limit to the Dirac distribution and the functions $a_{i}$ are smooth.

\begin{remark}[more general heat kernels]
	This approach to heat equations and heat kernels can be generalized to Laplacians of vector bundles. The main results stay valid with slight modifications. We will make use of the extension of this formalism to vector bundles in Section~\ref{sec:mcfa}, specifically in the proof of Theorem~\ref{thm:mcfa}.
\end{remark}

\subsection{Mean Curvature Flow}\label{ssec:prel-mcf}

Section~\ref{sec:mcf} relies on the notion of \textit{mean curvature flow}, which can be considered as a nonlinear extension of heat flow. We can only give a brief account of the general theory and refer to \cite{smoczykMeanCurvatureFlow2012,haslhoferLecturesMeanCurvature2024a} for background and more details. See also \cite{malladiImageProcessingFlows1996,sochenGeneralFrameworkLow1998} where a similar approach is followed for image processing.

We denote the subspace of \textit{smooth immersions} from $M$ to $\R^{d}$ by
\begin{equation}
	\CC = \{ f \in \C \mid f \text{ is an immersion}\}.
\end{equation}
For any function $f \in \CC$, define the \textit{structure tensor} as
\begin{equation}
	Df \in \Gamma(T^{*}M \otimes T^{*}M) , \qquad Df(x)[v,v'] = \la \partial_{v} f(x) , \partial_{v'} f(x) \ra, \qquad v,v' \in T_{x} M,
\end{equation}
where $\partial_{v}$ denotes the directional derivative along the direction $v$ at $x \in M$. If $f \in \CC$, then $Df$ is positive definite and defines a Riemannian metric on $M$, such that we can define integrals over $M$ with respect to the metric $g = Df$. Thus, a smooth immersion defines a measure on $M$, which we denote by $\mu_f$, against which functions can be integrated. In a coordinate chart $U \subset M$ with chart map $K : U \to \R^{n}$ and local coordinates $\mbf{x}$, the measure $\mu_f$ has a density 
\begin{equation}\label{eq:def-muf}
	\mu_f(\mbf{x}) =  \sqrt{\det Df(\mbf{x})} d \mbf{x},
\end{equation}
with respect to the Lebesgue measure $d \mbf{x}$ on $\R^{n}$, where $\det Df(\mbf{x})$ is the local determinant of the matrix
\begin{equation}
  Df(\mbf{x})_{\mu \nu} = \la \partial_{\mu} f(\mbf{x}) , \partial_{\nu} f(\mbf{x}) \ra, \qquad \mu,\nu \in [n].
\end{equation}
The \textit{area functional for immersions} can then be defined as the integral over $M$ with respect to measure $\mu_f$ of the constant function with value 1 over $M$,
\begin{equation}
	\Ar : \CC \to \R , \qquad \Ar(f) = \int_{M} \mu_f.
\end{equation}
The \textit{mean curvature} can be defined as the negative functional
derivative of $\Ar$ \cite{haslhoferLecturesMeanCurvature2024a}
\begin{equation}
  \MC(f) \coloneqq  -  \Ar'(f) \in \C,
\end{equation}
where the functional derivative is defined by the equation
\begin{equation}
  \frac{d}{d \eta} \Ar(f + \eta \varphi) \vert_{\eta = 0} = \int_{M} \la
  \Ar'(f) , \varphi \ra \, \mu_f
\end{equation}
for all test functions $\varphi$.

The mean curvature of an immersion can also be characterized in terms of a differential operator
\begin{equation}\label{eq:mc-delta}
  \MC(f) = \Delta_{f} f,
\end{equation}
where $\Delta_{f}$ is the Laplacian induced by the metric $g = Df$ on $M$, expressed in local coordinates as
\begin{equation}\label{eq:delta-mcf}
  \Delta_{f} f \coloneqq \sum_{\mu,\nu = 1}^{n} \frac{1}{\sqrt{\det Df}} \partial_{\mu} (\sqrt{\det Df} \;
  (Df)^{\mu \nu} \partial_{\nu} f).
\end{equation}
This equation will be derived (in a more general setting) in the proof of Theorem~\ref{thm:mcfa}, see \eqref{eq:mcs-deltas}. Comparing the right-hand side of \eqref{eq:delta-mcf} with \eqref{eq:def-LB} shows how the mean curvature operator defines a nonlinear extension of the Laplacian on the manifold $M$.

The \textit{mean curvature flow} is the gradient descent evolution
associated with the area functional. A one-parameter family $\{f_{t}\},t \in [0,\delta)$ of smooth functions satisfies the mean curvature flow equation if
\begin{equation}
  \partial_{t} f_{t} = \MC(f_{t}) , \qquad \forall t \in [0,\delta).
\end{equation}

\begin{remark}[mean curvature for graphs of functions]
  The name mean curvature is justified by the fact that it reduces to other known variants of the mean curvature operator, as used e.g. in image processing. Consider as basic example the case where $M = [0,1] \times [0,1]$ is the unit square and $f : M \to \R^{3},  f(x,y) = (x,y,I(x,y))$ is a surface in three-dimensional space with $z$-coordinate parametrized by $I : M \to \R$. This setup is often encountered in PDE-based processing for gray-value images. Evaluating the mean curvature flow equation for this special case leads to the evolution equation
  \begin{equation}
  	I_t = \sqrt{1 + \n{\nabla I}^{2}} \mrm{div} \left( \frac{\nabla I}{\sqrt{1+\n{\nabla I}^{2}}} \right)
  \end{equation}
  which is a rescaled variant of the mean curvature flow equation in \cite{malladiImageProcessingFlows1996,sochenGeneralFrameworkLow1998} commonly used in image processing for modeling the motion of level sets in gray-value images.
\end{remark}

\subsection{Trivial Associated Vector Bundles}\label{ssec:tvb}
\def\proj{\mrm{proj}}

This section describes briefly the theory of trivial vector bundles with Ehresmann connections. These concepts will be used in Section~\ref{sec:mcfa} in order to extend our attention mechanisms from vector valued functions on manifolds to sections of associated vector bundles. The former case is subsumed by the latter: vector valued functions are equivalent to vector bundle sections after gauge fixing, and the vector bundle formalism reduces to the known case of vector valued functions if the trivial connection on $E$ is chosen. This section only introduces a small part of the general theory in that we only consider a concrete trivial bundle. We refer to \cite{Taubes:2011aa,baumEichfeldtheorieEinfuehrungDifferentialgeometrie2014,hamiltonMathematicalGaugeTheory2017} for general textbooks on vector bundles.

\begin{remark}[non-trivial bundles]
  The exposition in this section targets a specific trivial associated $G$-bundle. The intent is to present an approachable and elementary summary of vector bundle concepts, accessible without background in differential geometry and omitting principal bundles. The theory developed in Section~\ref{sec:mcfa} is general, however, in that it applies also to non-trivial associated bundles.
\end{remark}

Let $G$ be a Lie group with a $d$-dimensional orthogonal
representation $\rho:G \to \SO(d)$. If $h \in G$ and $Y \in \R^{d}$,
we write $hY \coloneqq \rho(h)Y$. The representation induces an
equivalence relation $\sim_{\rho}$ on the set $G \times \R^{d}$ defined by
\begin{equation}
  (h,Y) \sim_{\rho} (h (h')^{-1} , h' Y) , \qquad h,h' \in G ,
  Y \in \R^{d},
\end{equation}
whose equivalence classes we denote with square brackets $[h,Y]$. The
set of equivalence classes is denoted by $G \times_{\rho} \R^{d}$.
It forms a vector space with respect to the operations
\begin{equation}
	 [h,Y] + [h',Y'] \coloneqq [h,Y + h^{-1} h' Y'], \qquad \lambda [h,Y] \coloneqq [h, \lambda Y], \qquad \lambda \in \R.
\end{equation}
The \textit{trivial $\rho$-associated vector bundle over $M$} is the
smooth non-compact manifold $E$ defined as the product
\begin{equation}
  E = M \times (G \times_{\rho} \R^{d}).
\end{equation}
The bundle $E$ carries a natural projection
\begin{equation}\label{eq:proj}
  \proj : E \to M , \qquad (x,[h,Y]) \mapsto x,
\end{equation}
whose fibers are denoted by
\begin{equation}\label{eq:fiber}
  E_{x} \coloneqq \proj^{-1}(x) = \{x\} \times G \times_{\rho} \R^{d}
  ,\qquad x \in M,
\end{equation}
which is the model vector space itself with an added label for the
position $x \in M$. The \textit{smooth sections of $E$} are defined by
\begin{equation}
  \Gamma(E) \coloneqq \{ s: M \to E \mid \proj \circ s = \mrm{Id}_{M}
  , s \in C^{\infty} \}
\end{equation}
and can be identified with the functions from $M$ to the fiber space
$G \times_{\rho} \R^{d}$
\begin{equation}
  \Gamma(E) = C^{\infty}(M,G \times_{\rho} \R^{d})
\end{equation}
The fibers are inner product spaces via
\begin{equation}
  \la (x,[h,Y]) , (x,[h',Y']) \ra \coloneqq \la hY , h'Y' \ra.
\end{equation}
The specific form of the inner product is chosen such that it is
well-defined with respect to the equivalence classes induced in $G
\times_{\rho} \R^{d}$. Furthermore, $E$ is endowed with a norm function defined by
\begin{equation}
  \n{(x,[h,Y])}^2 = \la (x,[h,Y]) , (x,[h,Y]) \ra = \n{Y}^2,
\end{equation}
where the norm on the right-hand side is the standard
norm on $\R^{d}$. This equation holds since the representation
$\rho$ acts in terms of orthogonal matrices on the vectors $Y$.

A \textit{local gauge} is a way to identify the bundle $E$ locally
with the product space $M \times \R^{d}$. A local gauge on a subset
$U \subset M$ is a smooth map
\begin{equation}
  \xi : U \to G.
\end{equation}
With respect to a local gauge $\xi$, a section $s \in \Gamma(E)$ may be locally
represented in terms of a function $f : U \to \R^{d}$ defined by the relation
\begin{equation}
  s(x) = [\xi(x) , f(x)], \qquad \forall x \in U.
\end{equation}
A \textit{global gauge} is a local gauge defined on the whole space, i.e. $U=M$.

Additionally, we equip the bundle $E$ with an \textit{Ehresmann
connection} inducing additional operators on the bundle. Such
an Ehresmann connection can be understood as a trivialization of the
bundle $E$ along paths. The Ehresmann connection manifests itself via
a \textit{parallel transport operator} $\mc{P}$ which induces
mappings between fibers of $E$. For any path $\gamma : [0,1] \to M$
with endpoints $x = \gamma(0), y= \gamma(1)$, there is an associated linear isomorphism
\begin{equation}
  \mc{P}_{\gamma} : E_{y} \to E_{x}.
\end{equation}
When evaluated in a local gauge $\xi$, the parallel transport
operator acts via group elements $\tau_{\gamma} \in G$ on the fiber spaces as
\begin{equation}
  \mc{P}_{\gamma}([\xi(y),Y]) = [\xi(x),\tau_{\gamma} Y], \qquad
  \forall Y \in \R^{d}.
\end{equation}
Parallel transport behaves naturally with respect to
composition and reversal of paths,
\begin{equation}\label{eq:naturality}
  \mc{P}_{\gamma^{-1}} = (\mc{P}_{\gamma})^{-1} ,\qquad
  \mc{P}_{\gamma' \circ \gamma} = \mc{P}_{\gamma'} \circ \mc{P}_{\gamma}.
\end{equation}
Based on the parallel transport operator, we may define a
\textit{covariant derivative}: a differential operator which acts
like a derivative but on the sections of the bundle. If $v \in T_{x}
M$ is a tangent vector, the covariant derivative along the direction $v$
is an operator mapping sections to sections
\begin{equation}
  \nabla_{v} : \Gamma(E) \to \Gamma(E)
\end{equation}
defined as follows. First choose a curve $\gamma : (-\delta,\delta) \to
M$ with $\dot \gamma (0) = v,\gamma(0)=x$ and define
\begin{equation}\label{eq:def-nabla}
  \nabla_{v} s (x) = \lim_{\eta \to 0}
  \frac{\mc{P}_{\gamma|_{[0,\eta]}} s(\gamma(\eta)) - s(x)}{\eta},
  \qquad \forall s \in \Gamma(E).
\end{equation}

%% file: TexInput/mcf_tf.tex
\section{Attention Mechanisms on Manifolds}\label{sec:mcf}

This section describes a formalism which allows on to define attention
mechanisms on manifolds, in terms of operators acting on vector
valued functions $f \in \C$. In particular, we propose a
self-attention variant in the manifold case in Section~\ref{ssec:attn-mfd}, which
can be related to the mean curvature flow in the limit of short
diffusion times (Section~\ref{ssec:attn-mcf}) and to discrete self-attention
(Section~\ref{ssec:disc}).

\subsection{Attention on Riemannian Manifolds}\label{ssec:attn-mfd}
We define \textit{attention mechanisms} on Riemannian manifolds, akin
to the discrete case in Section~\ref{ssec:prel-A}, as local averaging operators.

\begin{definition}[local averaging kernels and attention]\label{def:A-omega}
  Let $g$ denote a Riemannian metric on $M$. A \textit{local
  averaging kernel} on $M$ is a normalized smooth mapping
  \begin{equation}
    \omega  : M \times M \to \R_+ , \qquad \int_{M} \omega(x,y) dy = 1,
  \end{equation}
  which is supported inside the injectivity radius of $M$, i.e.
  \begin{equation}
    \omega(x,y) = 0 , \qquad \text{if} \qquad d(x,y) \geq \veps.
  \end{equation}
  A local averaging kernel defines an integral operator
  \begin{equation}\label{eq:def-aa}
    \au_{\omega} : \C \to \C ; \qquad \au_{\omega}(f)(x) = \int_{M}
    \omega(x,y)f(y) dy ,
  \end{equation}
  which we call the \textbf{manifold attention operator} induced by $\omega$.
\end{definition}
In Section \ref{ssec:disc}, $\au_{\omega}$ is related to discrete attention mechanisms, showing that, after suitable discretization, the integral operator is realized by discrete attention as in \eqref{eq:def-aw}. Limiting the support of the kernel to lie inside the injectivity radius could be omitted in this definition for a more general perspective. Yet, our main results Theorems~\ref{thm:mcf-approx} and \ref{thm:disc-mfd} are based on kernels of this type.

We can now define a self-attention variant of this basic construction, mimicking the steps from the discrete setup.
\begin{definition}[manifold self-attention]\label{def:omega-f}
  Let $f \in \CC$ be an immersion. This means that $g = Df$ is a
  Riemannian metric on $M$ with measure $\mu_f$ defined in \eqref{eq:def-muf}, with associated distance function
  $d_{f}$. In this situation, we define the \textit{manifold self-attention
  kernel} as the local averaging kernel 
  \begin{equation}
    \wf(x,y) =
    \begin{cases}
      \frac{e^{-\beta d_{f}(x,y)^{2}}}{\int_{U_{x}} e^{-\beta
      d_{f}(x,z)^{2}} \mu_f(z)} , \qquad &d_{f}(x,y) < \veps \\
      0 , & \text{else}
    \end{cases}
    .
  \end{equation}
  Furthermore, the \textbf{manifold self-attention operator} is
  defined as the associated non-linear integral operator
  \begin{equation}\label{eq:mfd-atn}
    \as : \CC \to \C , \qquad \as(f)(x) = \int_{U_{x}}
    \wf(x,y) f(y) \mu_f(y).
  \end{equation}
\end{definition}
We acknowledge that the self-attention kernel defined this way does not conform to the smoothness assumptions stated in Definition~\ref{def:A-omega}. However, we treat the function $\wf$ as smooth throughout this work, for the same reasons as explained in Remark~\ref{rem:smooth-q}.

Recall from \eqref{eq:intU} that integrals on $M$ are defined with respect to the Riemannian measure. Since this particular integral is supported entirely on a coordinate domain $U_{x}$ we can represent it in terms of a Lebesgue integral over the coordinate region. If $U_{x}$ is parametrized by tangent vectors $v \in B_{\veps} \subset T_{x} M$, the weights $\wf$ are written as 
\begin{equation}\label{eq:tangent-ccord}
  \wf(x,\exp_{x}(v)) = \frac{e^{-\beta \n{v}^{2}} }{\int_{B_{\veps}}
  e^{-\beta \n{w}^{2}} \sqrt{\det Df (w)} dw},
\end{equation}
where $dw$ is the Lebesgue measure on $B_{\veps} \subset T_{x}M$  showing that the manifold self-attention operator can be seen as a geometrically modified version of convolution with a Gaussian weight distribution. The modification of the Gaussian averaging operation is due to the fact that the Riemannian balls $U_{x}$ which define the convolution window are defined in terms of the input function $f$. Thus, we summarize this operation as a Gaussian convolution applied to $f$ in a geometry that is warped by $f$ itself. This shows that manifold self-attention is defined for immersions, since only then an input function $f$ provides a proper metric geometry for $M$.

The manifold self-attention operator \eqref{eq:mfd-atn} is related to discrete self-attention in Section~\ref{ssec:disc}.

\subsection{Self-Attention from Mean Curvature Flow}\label{ssec:attn-mcf}
This section connects manifold self-attention to mean curvature flow, by showing that the manifold self-attention operator can be seen as an approximation of the mean curvature flow in the limit of short diffusion times. This allows one to embed the manifold self-attention method into a larger geometric framework.

Recall from Section~\ref{ssec:prel-mcf} the PDE governing the mean curvature flow, for which we can define a flow operator similarly to the flow of the heat equation.
\begin{definition}[mean curvature flow]
  The \textit{mean curvature flow} is a family  of operators $\Psi_{t}:  \CC \to \CC,  t \in[0,\delta)$, with the properties
  \begin{equation}
    \Psi_{0}(f) = f, \qquad
    \partial_{t} \Psi_{t}(f) = \MC(\Psi_{t}(f)) ,
    \qquad \forall t \in [0,\delta), \quad f \in \CC.
  \end{equation}
\end{definition}

The following result gives an approximation of this flow operator in
terms of manifold self-attention in the small $t$-regime. For any
function $f \in \C$, we denote by
\begin{equation}
  \n{f}_{\infty} \coloneqq \max_{x \in M} \n{f(x)},
\end{equation}
its supremum norm over $M$.
\begin{theorem}[self-attention approximation]\label{thm:mcf-approx}
  Let $f \in \CC$ be an immersion and $\as$ be given by \eqref{eq:mfd-atn}. Then
  \begin{equation}
    \n{ \Psi_t(f) - \as(f) }_{\infty} \leq
    \n{f}_{\infty}\mc{O}(t) + \mc{O}(t^{2}), \qquad \beta = \frac{1}{4 t}.
  \end{equation}
\end{theorem}

\begin{proof}
  In a first step, approximate $\Psi$ via lagged diffusion, that is freeze
  the non-linearity of $\MC$ at time 0 and approximate the flow of
  the non-linear equation with the flow of the linear one. The non-linear
  equation solved by the mean curvature flow operator can be
  expressed via the Laplacian characterization of the mean curvature
  flow equation \eqref{eq:delta-mcf} as
  \begin{equation}
    \partial_{t} \Psi_{t}(f) = \Delta_{\Psi_{t}(f)} \Psi_{t}(f).
  \end{equation}
  When this equation is linearized via lagged diffusion, the
  non-linear operator is frozen at time $t=0$ and one obtains a heat
  equation, induced by the Riemannian metric $g=Df$ on $M$, which can
  be solved by a heat flow operator $\Phi_{t}$. The heat flow
  operator satisfies the equation
  \begin{equation}
    \partial_{t} \Phi_{t}(f) = \Delta_{f} \Phi_{t}(f),
  \end{equation}
  where $\Delta_{f}$ is given by \eqref{eq:delta-mcf}, which is the Laplacian induced by the metric $Df$. $\Phi_{t}$ approximates $\Psi_{t}$ quadratically in the limit $t \to 0$ in supremum norm
  \begin{equation}
    \n{\Psi_{t}(f) - \Phi_{t}(f)}_{\infty} = \mc{O}(t^{2}),
  \end{equation}
  which follows from Taylor expansion of the solution operators
  \begin{equation}
    \Psi_{t}(f) = \Psi_{0}(f) + t \partial_{t} \Psi_{0}(f) + \mc{O}(t^{2}),
    \qquad
    \Phi_{t}(f) = \Phi_{0}(f) + t \partial_{t} \Phi_{0}(f) + \mc{O}(t^{2})
  \end{equation}
  with
  \begin{equation}
    \partial_{t} \Psi_{0}(f) = \Delta_{f} f = \partial_{t} \Phi_{0}(f).
  \end{equation}
  The heat flow $\Phi_{t}$ may be calculated in terms of an integral,
  as mentioned in \eqref{eq:pt-Phit}, via
  \begin{equation}
    \Phi_{t}(f)(x) = \int_{M} p_{t}(x,y) f(y) \mu_f(y),
  \end{equation}
  with heat kernel $p_{t}$ associated to the metric $Df$ on $M$.

  As recalled in Section~\ref{ssec:prel-Delta}, Eq.~\eqref{eq:l1-est}, the heat kernel $p_{t}$ can be approximated in terms of the leading term in its asymptotic expansion
  \begin{equation}
    \int_{M} | p_{t}(x,y) - q_{t}(x,y) | \mu_f(y) = \mc{O}(t)
  \end{equation}
  where $q_{t}$ is defined in \eqref{eq:def-qt}. Invoking Lemma~\ref{lem:gaussain-hk}, we can approximate $q_{t}$ further in terms of the self-attention weights $\wf$
  \begin{equation}
    \int_{M} | q_{t}(x,y) - \wf(x,y) | \mu_f(y) = \mc{O}(t), \qquad \beta =
    \frac{1}{4t}.
  \end{equation}
  These approximations can be combined to yield the desired result
  \begin{subequations}
    \begin{align}\label{eq:mcf-final}
      \n{\Psi_{t}(f) - \as(f)}_{\infty}
      &\leq
      \n{\Psi_{t}(f) - \Phi_{t}(f)}_{\infty} + \n{ \Phi_{t}(f) -
      \as(f)}_{\infty}
      \\&=
      \mc{O}(t^{2}) + \max_{x}\left\|\int_{M} p_{t}(x,y)f(y)\mu_f(y) - \int_{M}
      \wf(x,y)f(y) \mu_f(y)\right\|
      \\&\leq
      \mc{O}(t^{2}) + \n{f}_{\infty}  \max_{x}\int_{M} \abs{p_{t}(x,y) - \wf(x,y) }\mu_f(y)
      \\&\leq
      \mc{O}(t^{2}) + \n{f}_{\infty}  \max_{x} \int_{M} \abs{p_{t}(x,y) -
      q_{t}(x,y)} \mu_f(y)
      \\&\quad \qquad \quad + \n{f}_{\infty} \max_{x} \int_{M} \abs{q_{t}(x,y) -
      \wf(x,y) } \mu_f(y)
      \\&=
      \mc{O}(t^{2}) + \n{f}_{\infty}\mc{O}(t)
    \end{align}
  \end{subequations}
\end{proof}
\begin{remark}[dependence on $\n{f}_\infty$]\label{rem:nfinfty}
Importantly, the approximation from the previous result can be
improved by restricting to a subclass of functions with $\n{f}_{\infty} < C$, for some constant $C$. This aspect relates to the discussion of normalizations in
transformer layers in Section~\ref{ssec:var-desc} and in the literature; in the case relevant to transformers in practice the constant $C$ is set to 1.
\end{remark}

\def\simf{\sim}
\subsection{Discretization Methods for Manifold Attention}\label{ssec:disc}
This section relates \textit{manifold self-attention} to \textit{discrete
self-attention} based on discretization through geometric Voronoi diagrams.
Throughout this section let $f \in \CC$ denote an immersion, $X = \{x_{i}\}_{i \in [N]}\subset M$ a finite subset of $M$ and $\f \in \F$ the feature vectors induced by evaluating the function $f$ at the sites $x_{i}$, i.e. $\f_i \coloneqq f(x_{i})$.

Relating the smooth with a discrete approach for attention requires
to compare discrete finite graphs $\mc{G}$ with the manifold $M$,
which will be done in the following by embedding the graph into the manifold. Recall the notation $\mc{V}^{\mc{E}}$ from \eqref{eq:def-VE}.
\begin{definition}[graph embeddings]
  Let $\mc{G} = (\mc{V},\mc{E})$ be a finite, undirected
  graph. A \textit{graph embedding} is an injective mapping $\iota : \mc{V}
  \to M$, together with a collection of paths $\ell_{ij} : [0,1] \to
  M$ for all $ij \in \mc{V}^{\mc{E}}, i \neq j$ such that $\ell_{ij}(0) =
  \iota(i)$ and $\ell_{ij}(1)=\iota(j)$, with $\ell_{ij} =
  \ell_{ji}^{-1}$.
\end{definition}

\begin{figure}
  \centering
  \includegraphics[width=0.8\textwidth]{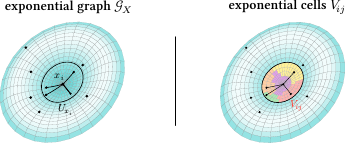}
  \caption{
    \textbf{left:} Illustration of the local structure of the exponential graph $\mc{G}_{X}$ around a vertex $x_{i} \in X$. The geodesic ball $U_{x_{i}}$ defines a perimeter around $x_{i}$ consisting of points with distance to $x_{i}$ less than $\veps$. Points $x_j \in X$ inside $U_{x_{i}}$ induce edges in the graph $\mc{G}_{X}$. \textbf{right:} The Riemannian ball $U_{x_{i}}$ can be covered by the exponential cells $V_{ij}$, which are induced by the points $x_j$ inside $U_{x_{i}}$.  
  }
  \label{fig:voronoi}
\end{figure}
An embedded graph can be generated via the immersion $f$ and the finite set $X \subset M, |X| = N$. Recall that $f$ induces a distance function on $M$ denoted by $d_f$. Furthermore, $f$ equips $M$ with a Riemannian metric with an associated injectivity radius $\veps$.
\begin{definition}[exponential graphs]\label{def:GX}
  The \textit{exponential graph $\mc{G}_{X}$ associated to $X$} is the graph with vertex set $[N]$ and edge relation $\simf$ defined by
  \begin{equation}
  	i \simf j \iff d_f(x_i,x_j) < \veps.
  \end{equation}
\end{definition}
For any edge $i \simf j$ in $\mc{G}_{X}$ there is a unique minimizing geodesic connecting $x_{i}$ and $x_{j}$ by the definition of the injectivity radius.
The exponential graph $\mc{G}_{X}$ can be embedded into $M$ by sending each vertex $i \in [N]$ to $x_{i}$ and each edge $ij$ to the
corresponding unique minimizing geodesic connecting $x_{i}$ and $x_{j}$, c.f. left panel of Figure~\ref{fig:voronoi}.

This graph is constructed similarly to the 1-skeleton of the
\textit{Vietoris-Rips complex at scale $\veps$} used in topological data analysis \cite{edelsbrunner2010computational}. The difference is that the Vietoris-Rips complex is based on \textit{ambient} distances of the embedded points, whereas the exponential graph uses the Riemannian distances on $M$. Note that this setup implies $i \simf i$, that is the exponential graph contains self-edges.

In the remainder of the section, we will discretize $M$ in terms of the
finite subset $X$ (thought of as a set of samples) and the associated
exponential graph $\mc{G}_{X}$. The link between the discrete and smooth world can
be made here by approximating the Riemannian balls in terms of cells,
as defined in the following lemma. Recall the definition of the
Riemannian balls $U_{x}$ from Section~\ref{ssec:prel-basic} with radius given by the injectivity radius of $M$.
\begin{lemma}[exponential cells]\label{lem:exp-cell}
  For every $i \in
  [N]$, there are subsets $V_{ij} \subset U_{x_{i}}$ such that
  \begin{enumerate}
    \item for all $j \simf i$ there is a unique $V_{ij}$ with $x_{j} \in V_{ij}$,
    \item $\cup_{j \simf i} V_{ij} = U_{x_{i}}$,
    \item $V_{ij} \cap V_{ik}$ has measure 0 for all $i \simf j, i \simf k $.
  \end{enumerate}
  The subsets $V_{ij}$ are the \textit{exponential cells} associated
  to the subset $X$.
\end{lemma}

\begin{proof}
  Fix an index $i$ with associated point $x_{i} \in X$. Then consider the
  neighbors $x_{j}, j\simf i$ and the corresponding points
  lifted to the tangent space $v_{j} = \exp_{x_i}^{-1}(x_{j}) \in
  B_\veps \subset T_{x_{i}}M$ with $v_{i} = 0$. This operation is
  well-defined since there is a unique minimizing geodesic between
  $x_{i}$ and $x_{j}$ by definition. Then construct a Voronoi
  tessellation of $B_{\veps}$ based on the points $v_j$ in the vector
  space $T_{x_{i}} M$. The image of these cells under $\exp_{x_{i}}$
  are the cells $V_{ij}$.
\end{proof}

When using these exponential cells as a basis for discretizing
functions and integrals on $M$, manifold attention can be
approximated by discrete attention (as defined in Section~\ref{ssec:prel-A}). Recall the definition of edge weight functions $\kappa$ on graphs in \eqref{eq:def-kappa}, associated attention maps $\Au_\w :\F \to \F$ \eqref{eq:def-aw} and averaging kernels $\omega$ from Definition~\ref{def:A-omega}.
\begin{proposition}[discrete from smooth attention]\label{prop:afa}
  Let $\omega$ be a local averaging kernel on $M$.
  This induces an edge weight function $\kappa$ on the graph $\mc{G}_X$ by
  \begin{equation}
    \w_{ij} \coloneqq \int_{V_{ij}}
    \omega(x_{i} , y) \mu_f(y)  , \qquad \forall i,j \in [N], \quad i\simf j,
  \end{equation}
  and a corresponding attention mapping $A_{\kappa} : \F \to \F$.
  Then
  \begin{equation}
    \n{ \au_{\omega}(f)(x_{i}) - \Au_{\w}(\f)_{i} } \leq C_{i},
    \qquad C_{i} = \max_{j \simf i} \sup_{y \in V_{ij}} \n{f(y) - \f_{j}}.
  \end{equation}
\end{proposition}

\begin{proof}

  \begin{subequations}
  \begin{align}
    \n{\au_{\omega}(f)(x_{i}) - \Au_{\w}(\f)_{i}}
    &=
    \n{
    \int_{M} \omega(x_{i},y)f(y) \mu_f(y) - \sum_{j \simf i} \f_{j} \int_{V_{ij}}
    \omega(x_{i},y) \mu_f(y)
    }
    \\&=
    \left\|
    \sum_{j \simf i} \int_{V_{ij}} \omega(x_{i},y)f(y) \mu_f(y) - \sum_{j
    \simf i} \f_{j} \int_{V_{ij}} w(x_{i},y) \mu_f(y)
    \right\|
    \\&\leq
    \sum_{j \simf i} \int_{V_{ij}} \omega(x_{i},y)\left\| f(y) -
    \f_{j}\right\| \mu_f(y)
    \\&\leq
    C_{i}\sum_{j \simf i} \int_{V_{ij}} \omega(x_{i},y) \mu_f(y)
    \leq C_{i}
  \end{align}
  \end{subequations}
  since $\sum_{j \simf i} \int_{V_{ij}} \omega(x_{i},y)\mu_f(y) =
  \int_{U_{x_{i}}} \omega(x_{i} , y) \mu_f(y) = 1$, which follows from the properties in Lemma~\ref{lem:exp-cell} and Definition~\ref{def:A-omega}.
\end{proof}
This result implies that the error between manifold attention and
discrete attention goes to zero in the limit where the volume of the
exponential cells goes to zero.

The following result shows that by means of the above discretization, local averaging with manifold self-attention leads to discrete self-attention operators. Recall the definition of the manifold self-attention weights $\wf$ in Definition~\ref{def:omega-f}.
We say that the exponential cells $V_{ij}$ have \textit{uniform volume distribution} if for every $i$ there is a positive constant $W_{i}$ such that 
\begin{equation}\label{eq:unif}
  \operatorname{vol}(V_{ij}) = W_{i} , \qquad \forall j \sim_{f} i.
\end{equation}
The volume of the cells $V_{ij}$ is constant for a given index $i$.
\begin{theorem}[attention from averaging]\label{thm:disc-mfd}
  Assume the exponential cells $V_{ij}$ have uniform volume distribution and the function $f$ satisfies $\n{f(x_{i})} = 1$ for all $x_{i} \in X$. Then manifold self-attention is approximated by discrete attention via
  \begin{equation}
    \n{ \as(f)(x_{i}) - \As(\f)_{i} }
    \leq
    C_{i} + W_{i} D_{i} + 2\beta \mc{O}(\veps^{4}),
  \end{equation}
  where $C_{i}$ as in Proposition~\ref{prop:afa} and
  \begin{equation}
    D_{i} = \sum_{j \simf i} \sup_{y \in V_{ij}} \left| e^{-\beta
    d_{f}^{2}(x_{i},y)} - e^{-\beta d_{f}^{2}(x_{i},x_{j})} \right|
  \end{equation}
  is the cumulative discretization error for the weights $\wf(x_{i},\cdot)$.
\end{theorem}

\begin{proof}
  Set $\chi_{ij} = \int_{V_{ij}} e^{-\beta d_{f}^{2}(x_{i} , y)} \mu_f(y)$ and note that the edge weight function $\kappa$ from Proposition~\ref{prop:afa} can be written as
  \begin{equation}
    \w_{ij} = \int_{V_{ij}} \frac{e^{-\beta
    d_{f}^{2}(x_{i},y)}}{\int_{U_{x_i}} e^{-\beta d_{f}^{2}(x_{i} ,z)}
    \mu_f(z)} \mu_f(y) = \frac{\chi_{ij}}{\sum_{k \simf i} \chi_{ik}}.
  \end{equation}
  This implies by Proposition~\ref{prop:afa}
  \begin{equation}\label{eq:naaf}
    \n{\as(f)(x_{i}) - \As(\f)_{i}} \leq
    \n{\as(f)(x_{i}) - \Au_{\w}(\f)_{i}} +
    \n{\Au_{\w}(\f)_{i} - \As(\f)_{i}}
    \leq
    C_{i} +  \n{\Au_{\w}(\f)_{i} - \As(\f)_{i}}.
  \end{equation}
  It remains to examine $\n{\Au_{\w}(\f)_{i} - \As(\f)_{i}}$. In a first step, compare the weights $\w$ with another approximation which evaluates these integrals in terms of a midpoint rule. Integral approximation yields
  \begin{equation}
    | \chi_{ij} - e^{-\beta d_{f}^{2}(x_{i},x_{j})} W_{i} | \leq
    \int_{V_{ij}} |e^{-\beta d_{f}^{2}(x_{i},y)} - e^{-\beta
    d_{f}^{2}(x_{i},x_{j})}| \mu_f(y)
    \leq
    W_{i} D_{ij} ,
  \end{equation}
  where $D_{ij} = \sup_{y \in V_{ij}} |e^{-\beta d_{f}^{2}(x_{i},y)} - e^{-\beta d_{f}^{2}(x_{i},x_{j})}|$. Using Lemma~\ref{lem:vec-norm}, this implies
  \begin{subequations}
  \begin{align}
    \sum_{j \simf i} \left| \w_{ij} -  \frac{e^{-\beta
    d_{f}^{2}(x_{i},x_{j})} }{\sum_{k \simf i} e^{-\beta
    d_{f}^{2}(x_{i},x_{k})}}\right|
    &=
    \sum_{j \simf i} \left| \w_{ij} -  \frac{e^{-\beta
    d_{f}^{2}(x_{i},x_{j})}W_{i}}{\sum_{k \simf i} e^{-\beta
    d_{f}^{2}(x_{i},x_{k})}W_{i}} \right| \\ 
    &\leq 2 \sum_{j \simf i}| \chi_{ij} - e^{-\beta d_{f}^{2}(x_{i},x_{j})} W_{i}| \\ 
    &\leq 2 W_{i} D_{i},
  \end{align}
  \end{subequations}
  with $D_{i} = \sum_{{j} \simf i} D_{ij}$.
  The approximate weights may be expressed in terms of the softmax function
  \begin{equation}
    \frac{e^{-\beta d_{f}^{2}(x_{i},x_{j})} }{\sum_{k \simf i}
    e^{-\beta d_{f}^{2}(x_{i},x_{k})}}
    = \mrm{sm}(- \beta d_{f}^{2}(x_{i} , \cdot))_j,
  \end{equation}
  such that
  \begin{equation}\label{eq:kappaij-beta}
    \sum_{j \simf i} | \kappa_{ij} - \kappa_{ij}^{\beta\f} |
    \leq 
    2 W_{i} D_{i} + \sum_{j \simf i} |  \mrm{sm}(- \beta d_{f}^2(x_{i} , \cdot))_j - \w_{ij}^{\beta \f} |.
  \end{equation}
  Then approximating the Riemannian distances by chordal distances \cite[Lem.~4.3]{belkinTheoreticalFoundationLaplacianbased2008} (see also \cite[Sec.~3.4.1]{barthMetricsRiemannianManifolds2025a})
  \begin{equation}
    | d_{f}^{2}(x_{i},x_j) - \|f(x_{i}) - f(x_{j})\|^{2} | \leq
    \mc{O}(d_{f}(x_{i},x_{j})^{4}) \leq \mc{O}(\veps^{4})
  \end{equation}
  and applying Lemma~\ref{lem:sm} for the softmax function yields the bound
  \begin{equation}\label{eq:sumjsimi}
    \sum_{j \simf i} | \mrm{sm}(- \beta d_{f}^{2}(x_{i} , x_{j})) - \mrm{sm}( - \beta \n{f(x_{i}) - f(x_{j})}^{2}) | 
    \leq
    2 \beta \max_{j \simf i} | d_{f}^{2}(x_{i},x_j) - \|f(x_{i}) - f(x_{j})\|^{2}|
    \leq
    2\beta \mc{O}(\veps^{4}).
\end{equation}
The normalization condition $\|\f_{i} \| = \n{f(x_{i})} = 1$ implies $\| \f_{i} - \f_{j} \|^{2} = 2 (1 - \la \f_{i} , \f_{j} \ra)$ such that
\begin{equation}\label{eq:mrmsm}
  \mrm{sm}(- \beta\n{f(x_{i}) - f(x_{j})}^{2}) = 
  \frac{e^{-\beta \| \f_{i} - \f_{j} \|^{2}} }{\sum_{k \simf i}
  e^{-\beta  \| \f_{i} - \f_{k} \|^{2}}} =
  \frac{e^{2\beta \la \f_{i} , \f_{j} \ra }}{\sum_{k \simf i} e^{2\beta
  \la \f_{i} , \f_{j} \ra }} = \w_{ij}^{\beta\f}
\end{equation}
and combining \eqref{eq:sumjsimi} and \eqref{eq:mrmsm} gives
\begin{equation}
    \sum_{j \simf i} \abs{ \mrm{sm}(- \beta d_{f}^{2}(x_{i} , x_{j})) - \w_{ij}^{\beta \f} } 
    \leq
    2\beta \mc{O}(\veps^{4}).
\end{equation}
Furthermore, it follows from \eqref{eq:kappaij-beta} that
\begin{equation}
  \sum_{j \simf i}|\w_{ij} - \w_{ij}^{\beta f}| \leq 2 W_{i} D_{i} +
  2\beta \mc{O}(\veps^{4}).
\end{equation}
Consequently,
\begin{subequations}
\begin{align}
\n{\Au_{\w}(\f)_{i} - \As(\f)_{i}}
&=
\n{\sum_{j \simf i} (\w_{ij} - \w_{ij}^{\beta\f})\f_{j}}
\\&\leq
\n{\f}_{\infty}  \sum_{j \simf i} |\w_{ij} - \w_{ij}^{\beta\f}|
\\&\leq
2 W_{i} D_{i} + 2 \beta \mc{O}(\veps^{4})
\end{align}
\end{subequations}
since $\n{\f}_{\infty} = 1$. Together with \eqref{eq:naaf}, this proves the claim.
\end{proof}

\begin{remark}[on convergence of the approximation]\label{rem:convergence}
The approximation result from this theorem does not guarantee
convergence in the limit of vanishing discretization errors ($C_{i} , D_{i}
\to 0$) and short time diffusion $\beta \to \infty$, since the
$\beta\mc{O}(\veps^{4})$ term does not vanish.

In practice this can be remedied however by the fact that
self-attention weights $\wf$ can be effectively truncated at the
range $4/\sqrt{\beta}$, because the Gaussian distribution is effectively only supported in this region. This allows one to replace the
cutoff radius $\veps$ by $4 / \sqrt{\beta}$, such that the theorem
provides an effective error estimate of the order
$\mc{O}(\beta^{-1})$, which does indeed vanish in the limit $\beta \to \infty$.
\end{remark}

Combining the results Theorem~\ref{thm:mcf-approx} and Theorem~\ref{thm:disc-mfd} shows that discrete attention approximates mean curvature flow $\Psi_{t}$ if the manifold $M$ is discretized by a subset $X$. 
\begin{corollary}[discrete mean curvature flow]
Under the assumptions stated in Theorems~\ref{thm:mcf-approx} and \ref{thm:disc-mfd}, one has
\begin{equation}
\n{\Psi_{t}(f)(x_{i}) - \As (\f)_{i} } \leq \n{f}_{\infty}
\mc{O}(t) + \mc{O}(t^{2}) + C_{i} +
2 W_{i} D_{i} + 2\beta \mc{O}(\veps^{4}).
\end{equation}
\end{corollary}

While this result shows that attention can be related to the mean curvature flow operator, it also shows that the accuracy of the mean curvature approximation is not optimal. Yet this result serves the main purpose to establish a relationship between the basic transformer layer and mean curvature flows.

\begin{remark}[zeroth order geometry]
Note that the assumptions that we used in this section to
approximate mean curvature flow in terms of manifold attention are
based on the limits $\beta \to \infty$ and $t \to 0 $ where the effects
of curvature can be neglected. In this limit, we can treat the
manifold $M$ locally like a Euclidean space. The only geometric
information present at that scale is encoded via the distance
function $d_{f}$ on $M$, which is induced by the function $f$. Our
interpretation is that attention is aware of the geometric
context but only at `zeroth' order in a geometric expansion, meaning
that corrections due to the infinitesimal structure and the curvature
of $M$ are ignored in the process.
\end{remark}

%% file: TexInput/mcfA.tex
\section{Attention Mechanisms on Vector Bundles}\label{sec:mcfa}
The previous section related the attention mechanism $\As$ to
mean curvature flows and manifold attention. The main shortcoming of
this attention mechanism is the \textit{absence of trainable
parameters}. This is in contrast to attention methods in practice,
such as QKV-self-attention \cite{vaswaniAttentionAllYou2023}, where the respective parameters are vital to construct trainable networks.

In this section, we address this deficiency by generalizing the smooth attention variant \eqref{eq:def-aa} from manifolds to \textit{vector bundles}. Furthermore, a suitable generalization of mean curvature flow preserves the relationship between attention and mean curvature flow established by Theorem~\ref{thm:mcf-approx}. We also show that by discretization of the bundle, a trainable attention mechanism is obtained whose parameters can be interpreted as discretization of a \textit{connection} of the vector bundle. This does not -- and is not intended to -- reproduce the QKV-attention mechanism exactly, but the resulting architecture is remarkably similar. The attention mechanism studied in this section is complemented by corresponding transformer layers that we derive in Section~\ref{sec:layers}.

Let $G$ be a Lie group with orthogonal representation $\rho : G \to
\SO(d)$ and $E$ the $\rho$-associated vector bundle over $M$,
equipped with an Ehresmann connection. The covariant derivative on
$E$ is denoted by $\nabla$ and parallel transport by $\mc{P}$.

\subsection{Attention on Vector Bundles}
We define averaging based on local weight functions for sections of the vector bundle.

\begin{definition}[local averaging on vector bundles]\label{def:AA-omega}
  Let $g$ be a Riemannian metric on $M$ and $\omega$ a local
  averaging kernel as defined in Definition~\ref{def:A-omega}. Then there is an associated averaging operator
  \begin{equation}
    \AAu_{\omega} : \Gamma(E) \to \Gamma(E),
  \end{equation}
  defined as follows.

  For a given section $s \in \Gamma(E)$, pick a local gauge $\xi : U_{x} \to
  G$ around $x \in M$ to represent $s$ locally via a function $f : U_{x} \to
  \R^{d}$. For any $y \in U_{x}$, let $\mc{P}_{xy}$ be the parallel transport
  along the unique length minimizing geodesic with endpoints $x$ and $y$,
  represented by a group element $\tau_{xy} \in G$ in the local gauge $\xi$.
  Then we define 
  \begin{equation}\label{eq:def-AA-omega}
    \AAu_{\omega}(s)(x) = \left[\xi(x) , \int_{U_{x}} \omega(x,y) \tau_{xy}
    f(y) dy \right] \in E_{x} .
  \end{equation}
\end{definition}

Importantly, this averaging operator $\AAu_{\omega}$ \textit{is
independent} of the choice of local gauge $\xi$, i.e. well-defined.
This fact derives from the transformation properties of the  elements
$\tau$ developed below and stated as Remark~\ref{rem:gauge-choice}.

\begin{remark}[vector valued functions as special case]\label{rem:subsumed}
  The bundle $E$ is trivial if it is isomorphic to $M \times \R^{d}$. A
  connection on a trivial bundle is called \textit{trivial} if there is a global
  gauge $\xi$ such that the parallel transport elements $\tau_{xy}$ in
  this gauge are the identity. The gauge $\xi$ is then called the
  \textit{trivial gauge} for $E$. 

  This averaging operator reduces to the case discussed in
  Section~\ref{sec:mcf} of vector valued functions, provided that the bundle $E$ and its connection are trivial. In this scenario, the sections of the vector bundle reduce to vector valued functions on $M$ and the parallel transport becomes the identity.

  It should be noted, however, that a connection on a trivial bundle is not necessarily trivial; for trivial bundles, the space of connections is equivalent to Lie-algebra valued one-forms on the base manifold.
\end{remark}

In order to define self-attention on vector bundles, we generalize
the notion of an immersion.
\begin{definition}[vector bundle structure tensor and immersive sections]
  The \textit{vector bundle structure tensor} is defined by
  \begin{equation}\label{eq:def-Dsmunu}
    Ds \in \Gamma(T^{*} M ^{\otimes 2}) , \qquad (Ds)_{\mu \nu} = \la
    \nabla_{\mu} s , \nabla_{\nu} s \ra,
  \end{equation}
  where $\nabla_{\mu} \coloneqq \nabla_{\partial_\mu}$ is the
  covariant derivative along a coordinate tangent vector
  $\partial_{\mu} \in T_{x} M$.
  The corresponding coordinate-free formulation reads
  \begin{equation}
    Ds(v,v') = \la \nabla_{v} s , \nabla_{v'} s \ra , \qquad v, v' \in T_{x} M.
  \end{equation}
  A section $s$ is said to be \textit{immersive} if $Ds$ is a positive
  definite form. In this case, $Ds$ defines a Riemannian metric on
  $M$, and we denote the associated distance function by $d_{s}$ and the set of immersive sections of $E$ by $\Gamma_{0}(E)$.
\end{definition}
If $s \in \Gamma_{0}(E)$ is an immersive section, one can define an induced measure on $M$ denoted by $\mu_s$ similarly to the measure associated to an immersion $\mu_{f}$ defined in \eqref{eq:def-muf}. If $U \subset M$ is a local coordinate chart with chart map $K : U \to \R^{n}$ and local coordinates $\mbf{x} = K(x) \in \R^{n}$, then $\mu_s$ can be expressed locally as
\begin{equation}\label{eq:def-mus}
	\mu_s(\mbf{x}) = \sqrt{\det Ds(\mbf{x})} d \mbf{x} ,
\end{equation}
where $d \mbf{x}$ is the Lebesgue measure on the coordinate space $\R^{n}$ and $\det Ds$ is the determinant of the matrix \eqref{eq:def-Dsmunu}. This means that locally the measure $\mu_s$ has a density with respect to the coordinate measure.

Given this definition, it is straightforward to extend Definition~\ref{def:omega-f} to the vector bundle case.
\begin{definition}[vector bundle self-attention]\label{def:vbsa}
  Let $s \in \Gamma_{0}(E)$ be an immersive section. The \textit{vector bundle self-attention kernel} is the local averaging kernel
  \begin{equation}
    \ws(x,y) =
    \begin{dcases}
      \frac{e^{-\beta d_{s}^{2}(x,y)}}{\int_{U_{x}} e^{-\beta
      d_{s}^{2}(x,z) } \mu_s(z)}, & d_{s}(x,y) < \veps  \\
      0,  & \text{else}
    \end{dcases}
    .
  \end{equation}
  Associated to the kernel is a non-linear averaging operator, which
  we call \textit{vector bundle self-attention}, defined in a local
  gauge $\xi : U_{x} \to G$ by
  \begin{equation}
    \AAs : \Gamma_{0}(E) \to \Gamma(E), \qquad
    \AAs(s)(x) = \left[\xi(x) , \int_{U_{x}} \ws(x,y)
    \tau_{xy} f(y) \mu_s(y)\right] \in E_{x}
  \end{equation}
\end{definition}
This variant of self-attention is again related to discrete attention
mechanisms in Section \ref{ssec:disc-vb}. It is a natural extension
of the manifold self-attention mechanism to vector bundles. The extension is natural in the sense that if the bundle and the connections is trivial, then this formulation reduces to manifold variant in the trivial gauge.

There is a specific choice of gauge where this definition of
vector bundle self-attention simplifies. Note that we are free to
perform the calculations in any choice of gauge. The following lemma establishes
that vector bundle self-attention can be expressed \textit{locally}
as manifold self-attention.
\begin{lemma}[exponential gauge]\label{lem:exp-gauge}
  Fix a point $x \in M$ and a local gauge $\xi : U_{x} \to G$. There
  exists another local gauge $\zeta_{x} : U_{x} \to G$ with the
  property $\zeta_{x}(x) = e_{G}$, and if $s \in \Gamma_{0}(E)$ is locally
  represented by $f : U_{x} \to \R^{d}$ in this gauge then
  \begin{equation}\label{eq:ds-eq-df}
    d_{s}(x,y) = d_{f}(x,y), \qquad \forall y \in U_{x}
  \end{equation}
  and
  \begin{equation}\label{eq:AA-ebta-aa}
    \AAs(s)(x) = [e_{G},\as(f)(x)] \in E_{x}.
  \end{equation}
  We call the gauge $\zeta_{x}$ the \textit{local exponential gauge
  around $x$ with respect to $\xi$}.
\end{lemma}

\begin{proof}
  For any point $y \in U_{x}$ there is a unique geodesic connecting
  $x$ and $y$ and, induced by the gauge $\xi$, there is also a
  parallel transport element $\tau_{x y}$. This induces the gauge transformation
  \begin{equation}
    \zeta_{x} : U_{x} \to G , \qquad \zeta_{x}(y) = \tau_{x y}
  \end{equation}
  and implies $\zeta_{x}(x) = \tau_{x x} = e_{G}$. The section $s$ may be expressed locally on $U_{x}$ in terms of a function $f : U_{x} \to \R^{d}$ with respect to $\zeta_{x}$. 

  If $y$ is fixed and $\gamma$ denotes the unique geodesic connecting $x$ and $y$, then for all $t \in [0,1]$
  \begin{equation}
    \nabla_{\dot \gamma(t)} s  = [ \zeta_{x}(\gamma(t)) ,  \dot \gamma(t)(f)],
  \end{equation}
  where $\dot\gamma(t)(f)$ is the directional derivative of the function $f$ along $\dot \gamma(t)$. We evaluate the covariant derivative (see \eqref{eq:def-nabla}) in the gauge $\zeta_{x}$ as 
  \begin{equation}
    \nabla_{\dot \gamma(t)} s \cong \lim_{\eta \to 0}
    \frac{\tau_{\gamma(t)\gamma(t + \eta)}' f(\gamma(t + \eta)) -
    f(\gamma(t))}{\eta},
  \end{equation}
  where $\tau'$ denotes parallel transport expressed in the gauge $\zeta_{x}$ and $\cong$ means that left hand is equal to the right hand side in the gauge $\zeta_{x}$. We calculate $\tau'$ based on $\tau$ via the formula
  \begin{equation}
    \tau'_{\gamma(t)\gamma(t + \eta)}
    =
    \zeta_{\gamma(t)} \tau_{\gamma(t)\gamma(t + \eta)}
    \zeta_{\gamma(t + \eta)}^{-1}
    =
    \tau_{\gamma(0) \gamma(t)} \tau_{\gamma(t)\gamma(t + \eta)}
    \tau_{ \gamma(0) \gamma(t + \eta)}^{-1}
  \end{equation}
  see Eq. \eqref{eq:naturality}. Then, using the naturality of parallel
  transport under curve composition implies that
  \begin{equation}
    \tau_{\gamma(0) \gamma(t)} \tau_{\gamma(t)\gamma(t + \eta)}
    =
    \tau_{ \gamma(0) \gamma(t + \eta)}
    \implies
    \tau_{\gamma(0) \gamma(t)} \tau_{\gamma(t)\gamma(t + \eta)}
    \tau_{ \gamma(0) \gamma(t + \eta)}^{-1} = e_{G},
  \end{equation}
  i.e. $\tau_{\gamma(0) \gamma(t)} = e_{G}$ for all $t>0$. Thus,

  \begin{equation}
    \nabla_{\dot \gamma(t)} s \cong \lim_{\eta \to 0} \frac{f(\gamma(t +
    \eta)) - f(\gamma(t))}{\eta} = \dot \gamma(t)(f).
  \end{equation}
  This implies that the pullback metric $\gamma^* Ds$ on the manifold (with
  boundary) $[0,1]$ is equal to the metric induced by the function $f
  \circ \gamma : [0,1] \to \R^{d}$.
  Therefore, the distance functions induced by the two metrics agree.
  Concretely, this means
  \begin{equation}\label{eq:dsx}
    d_{s}(x,\gamma(t)) = \int_{0}^{t} \n{\nabla_{\dot \gamma} s} dt =
    \int_{0}^{t} \n{\dot\gamma(t)(f)} dt = d_{f}(x,\gamma(t)),
    \qquad \forall t>0.
  \end{equation}
  This holds for all points $y \in U_{x}$ with associated geodesics
  $\gamma$ connecting $x$ and $y$. In particular $d_{s}(x,y) =
  d_{f}(x,y)$ for all $y \in U_{x}$ which establishes \eqref{eq:ds-eq-df}.
  Furthermore, this implies $\mu_{s} = \mu_{f}$.

  Relation \eqref{eq:AA-ebta-aa} now results from
  \begin{subequations}
  \begin{align}
    \AAs(s)(x)
    &= \left[\zeta_{x}(x),\int \ws(x,y) \tau_{xy}' f(y) \mu_s(y)\right]\\ 
    &= \left[e_{G},\int \wf(x,y) f(y) \mu_f(y)\right] \\&= \left[e_{G} , \as(f)(x)\right]
  \end{align}
  \end{subequations}
  since by \eqref{eq:dsx}
  \begin{equation}
    \ws(x,y) = \frac{e^{-\beta d_{s}^{2}(x,y)}}{\int e^{-\beta
    d_{s}^{2}(x,y)} dy} = \frac{e^{-\beta d_{f}^{2}(x,y)}}{\int
    e^{-\beta d^{2}_{f}(x,y)} dy} = \wf(x,y).
  \end{equation}
\end{proof}

\subsection{Self-Attention from Vector Bundle Mean Curvature Flow}\label{ssec:vb-mcf}
This section describes an extension of the mean curvature flow,
defined in Section~\ref{ssec:prel-mcf}, to vector bundles. Furthermore, we show how this bundle variant of mean curvature flow relates to vector bundle self-attention introduced in Definition~\ref{def:vbsa}.

We propose a generalization of mean curvature flows in terms of
an area functional, resting on the formulation developed in Section~\ref{ssec:prel-mcf}. Recall the definition of $\mu_{s}$ from \eqref{eq:def-mus}.
\begin{definition}[mean curvature on vector bundles]\label{def:vb-mcf}
  The \textit{area functional} on $E$ is defined as
  \begin{equation}\label{eq:area-vb}
    \Ar : \Gamma_{0}(E) \to \R , \qquad \Ar(s) = \int_{M} \mu_s.
  \end{equation}
  The \textit{bundle mean curvature} is the negative functional derivative
  \begin{equation}\label{eq:def-MCs}
    \MC(s) = - \Ar'(s) \in \Gamma(E).
  \end{equation}
  A differentiable family of immersive sections $\{s_{t}\}_{t \in [0,\delta)}$ satisfies the \textit{mean curvature flow equation} if
  \begin{equation}\label{eq:def-Psi}
    \partial_{t} s_{t} = \MC(s_{t}), \qquad \forall t.
  \end{equation}
  A family of operators $\{\Psi_{t} : \Gamma_{0}(E) \to \Gamma_{0}(E) \}$ is
  called a \textit{bundle mean curvature flow} if the family of
  sections $\{\Psi_{t}(s)\}$ satisfies the mean curvature flow
  equation, for any $s \in \Gamma_{0}(E)$.
\end{definition}
The functional derivative in the bundle setting is defined
analogously to regular functional derivatives in terms of test
sections $\varphi \in \Gamma(E)$
\begin{equation}\label{eq:defArp}
  \frac{d}{d \eta} \Ar(s + \eta \varphi) \vert_{\eta = 0}
  =
  \int_{M} \la \Ar'(s), \varphi \ra \mu_s.
\end{equation}

Discussing the existence of such mean curvature flow operators on
vector bundles is beyond the scope of this paper. We will assume that
such flow operators $\Psi_{t}$ exist at least for short time scales $t < \delta$. Under this assumption, we show that such an operator can be approximated in terms of vector bundle self-attention in the limit $t \to 0$.
\begin{theorem}[bundle attention via mean curvature flow]\label{thm:mcfa}
  Let $s \in \Gamma_{0}(E)$ be an immersive section and $\Psi_{t}, 
   t \in [0,\delta)$ a mean curvature flow. Then
  \begin{equation}
    \n{ \Psi_{t}(s) - \AAs(s) }_{\infty} \leq \mc{O}(t^{2}) +
    \n{s}_{\infty} \mc{O}(t), \qquad \beta = \frac{1}{4t}
  \end{equation}
\end{theorem}

\begin{proof}
  First identify the bundle mean curvature operator by means of a
  Laplacian on the bundle $E$, as we show through
  explicit evaluation of the functional derivative. Let $\varphi$ be
  a test section and $g(\eta) = D(s + \eta \varphi)$ the Riemannian
  metric on $M$ induced by $s + \eta \varphi$ (which is immersive
  for $\eta$ small enough), see \eqref{eq:def-Dsmunu}. We compute $\frac{d}{d \eta} \Ar(s + \eta \varphi)$. The integral simplifies in local coordinates; if $U \subset M$ is a coordinate chart with local coordinates $\mbf{x}$ part of the integral can be calculated over $U$ (see \cite{jostRiemannianGeometryGeometric2017} where this technique is explained in more detail) and we consider the integral
  \begin{equation}
    \int_{U} \frac{d}{d \eta} \sqrt{\det g(\eta)} \, d \mbf{x}.
  \end{equation}
  The derivative of $g(\eta)$ at $\eta = 0$ evaluates to
  \begin{equation}
    g'(0)_{\mu \nu} = 2 \la \nabla_{\mu} s , \nabla_{\nu} \varphi \ra ,
  \end{equation}
  and the derivative of the determinant is given by the Jacobi formula
  \begin{equation}
    \frac{d}{d \eta} \det g(\eta) =  \det g(\eta)\sum_{\mu,\nu=1}^{n}g(\eta)^{\mu \nu} g'(\eta)_{\mu \nu}.
  \end{equation}
  Using $g(0) = Ds$ gives
  \begin{equation}
    \int_{U} \frac{d}{d \eta} \sqrt{\det g(\eta)} \, d \mbf{x} \vert_{\eta = 0}
    =
    \sum_{\mu,\nu=1}^{n}\int_{U}  Ds^{\mu \nu} \la \nabla_{\mu} s ,
    \nabla_{\nu} \varphi \ra \, \sqrt{\det Ds} \, d \mbf{x}.
  \end{equation}
  The metric $Ds$ induces an adjoint to the covariant derivative $\nabla$, denoted by $\nabla^{*}$, and the associated Bochner Laplacian  $\Delta_{s} = \nabla^{*} \nabla : \Gamma(E) \to \Gamma(E)$ \cite{berlineHeatKernelsDirac2004} (subscript $s$ to indicate the underlying metric depends on $s$), which allows to rewrite the integral as
  \begin{equation}
    \int_{U} \frac{d}{d \eta} \sqrt{\det g(\eta)} \, d \mbf{x} \vert_{\eta = 0}
    =
    \int_{U}   \la (-\Delta_{s}) s , \varphi \ra \sqrt{\det Ds} \, d \mbf{x}
  \end{equation}
  implying the coordinate free expression
  \begin{equation}\label{eq:mcs-deltas}
    \frac{d}{d \eta} \Ar(s + \eta \varphi)\vert_{\eta = 0} =
    \int_{M} \la (-\Delta_{s}) s , \varphi \ra \, \mu_s
    \overset{\substack{\eqref{eq:def-MCs} \\ \eqref{eq:defArp}}}{\implies}
    \MC(s) = \Delta_{s} s.
  \end{equation}

  The mean curvature flow $\Psi_{t}$ is thus characterized by the equation
  \begin{equation}
    \partial_{t} \Psi_{t}(s) = \Delta_{\Psi_{t}(s)} \Psi_{t}(s),
  \end{equation}
  assuming that $\Psi_{t}(s)$ is an immersive section for small enough $t$. This equation can be linearized by
  freezing the non-linearity at $t = 0$, which results in a heat
  equation on $E$ induced by the metric $Ds$. This heat equation can
  be solved by the heat flow operator on the bundle $\Phi_{t}$
  \cite{berlineHeatKernelsDirac2004}, which exists for $t>0$ defined
  by the equation
  \begin{equation}\label{eq:def-Phi}
    \partial_{t} \Phi_{t}(s) = \Delta_{s} \Phi_{t}(s).
  \end{equation}
  Since the defining equation \eqref{eq:def-Phi} of $\Phi_{t}$ derives from the defining equation \eqref{eq:def-Psi}
  of $\Psi_{t}$ via linearization the latter approximates the former as
  \begin{equation}
    \n{\Psi_{t}(s) - \Phi_{t}(s)}_{\infty} = \mc{O}(t^{2}).
  \end{equation}
  Furthermore, the Bochner Laplacian $\Delta_{s}$ generates an
  associated heat kernel $p_{t}$ \cite{berlineHeatKernelsDirac2004}, which is a one parameter family of sections of the endomorphism bundle of $E$ over the product $M \times M$. This means that the heat kernel evaluated at two points is an linear morphism between the respective fibers $p_{t}(x,y) \in \mrm{Hom}(E_{y} ,E_{x})$. The heat flow operator can be written as an integral operator with respect to the heat kernel
  \begin{equation}
    \Phi_{t}(s)(x) = \int_{M} p_{t}(x,y) s(y) \mu_s(y).
  \end{equation}
  This integral must be evaluated in a local gauge $\xi : U \to G$,
  identifying the space $\mrm{Hom}(E_{y},E_{x})$ with  $\R^{d \times
  d}$ for all $x, y \in U$, such that the section is represented
  by a vector function $f : U \to \R^{d}$ and the heat kernel by a
  matrix-valued function, similarly to the definition of the
  averaging operator in Definition~\ref{def:AA-omega}. This yields
  \begin{equation}\label{eq:npsit-AA}
    \n{\Psi_{t}(s) - \AAs(s)}_{\infty} \leq
    \mc{O}(t^{2}) + \n{\Phi_{t}(s) - \AAs(s)}_{\infty}
    =
    \mc{O}(t^{2}) + \max_{x} \n{\int_{M} p_{t}(x,y)s(y) \, \mu_s(y) -
    \AAs(s)(x)}
  \end{equation}

  Analogously to the scalar heat kernel, the vector bundle heat
  kernel $p_{t}$ also admits an asymptotic expansion \cite[Thm
  2.30]{berlineHeatKernelsDirac2004}. Similar to \eqref{eq:l1-est}, we have the $L^{1}$ approximation result 
  \begin{equation}\label{eq:pt-rt}
    \int_{M} \n{ p_{t}(x,y) - r_{t}(x,y)}\mu_s(y) = \mc{O}(t),
  \end{equation}
  where $\n{\cdot}$ is a matrix norm and (recall \eqref{eq:def-qt}, \eqref{eq:def-jxy})
  \begin{equation}
    r_{t}(x,y) = j(x,y)^{-1/2} \frac{e^{-\beta
    d_{s}^{2}(x,y)}}{\int_{U_{x}} e^{-\beta d_{s}^{2}(x,y)}dy}
    \mc{P}_{xy} \in \mrm{Hom}(E_{y} ,E_{x}).
  \end{equation}
  $\mc{P}_{xy}$ is the parallel transport from $y$ to $x$ along
  the unique geodesic connecting the two points on the bundle $E$ and
  $d_{s}$ is the distance function associated to the metric $Ds$.

  Due to the nature of the vector bundle setting, we may evaluate the
  norms with respect to any fixed, local gauge. Thus,
  we fix a point $x$ which induces the exponential gauge $\zeta_{x} :
  U_{x} \to G, \zeta_{x}(x) = e_{G}$ (Lemma~\ref{lem:exp-gauge}), where the section $s$ is represented by a local function $f : U_{x} \to \R^{d}$, the distance functions and measures are equal $d_{s} = d_{f}, \mu_s = \mu_f$ and parallel
  transport acts as the identity. This yields
  \begin{subequations}
  \begin{align}
    \int r_{t}(x,y) s(y) \mu_s(y)
    &= \int_{U_{x}} j(x,y)^{-1/2} \frac{e^{-\beta
    d_{s}^{2}(x,y)}}{\int_{U_{x}} e^{-\beta d_{s}^{2}(x,z)} \mu_s(z)}
    \tau_{xy} s(y) \mu_s(y)
    \\&\overset{\eqref{eq:def-AA-omega}}{=}  \left[
      e_{G} , \int_{U_{x}} j(x,y)^{-1/2} \frac{e^{-\beta
      d_{f}^{2}(x,y)}}{\int_{U_{x}} e^{-\beta d_{f}^{2}(x,z)} \mu_f(z)} f(y) \mu_f(y)
    \right]
    \\&= \left[e_{G}, \int q_{t}(x,y)f(y) \mu_f(y)\right],
  \end{align}
  \end{subequations}
  where $q_{t}$ is the scalar heat kernel approximation from
  \eqref{eq:def-qt}. Vector bundle self-attention also simplifies in
  the exponential gauge
  \begin{equation}\label{eq:As-Aw}
    \AAs(s)(x)
    = \left[e_{G} , \int \ws(x,y)\tau_{xy} f(y) \mu_s(y)\right]
    = \left[e_{G} , \int \wf(x,y)f(y) \mu_f(y)\right]
    = \left[e_{G} , \as(f)(x)\right],
  \end{equation}
  where $\wf$ are the manifold self-attention weights defined
  in Definition~\ref{def:omega-f}. This allows us to simplify the
  second term in \eqref{eq:npsit-AA}
  \begin{subequations}
  \begin{align}
    \n{\Phi_{t}(s) - \AAs(s)}_\infty
    &\leq
    \max_{x} \n{\Phi_{t}(s)(x) - \int_{M}  r_{t}(x,y)s(y) \, \mu_s(y)}
    \\&\qquad\qquad\qquad\qquad+\notag
    \max_{x}
    \n{ \int_{M} r_{t}(x,y)s(y) \mu_s(y) - \AAs(s)(x) }
    \\&\leq
    \max_{x} \n{ \int (p_{t}(x,y) - r_{t}(x,y)) s(y) \mu_s(y)}
    \\&\qquad\qquad\qquad\qquad+\notag
    \max_{x} \n{ \int_{M} (q_{t}(x,y) - \wf(x,y)) f(y) \mu_f(y)  }
    \\&\leq
    \n{s}_{\infty} \Bigg(\max_{x}  \int \n{p_{t}(x,y) - r_{t}(x,y)} \mu_s(y)
    \\&\qquad\qquad\qquad\qquad+ \notag
    \max_{x}  \int_{M} \n{q_{t}(x,y) - \wf(x,y)} \mu_f(y) \Bigg)
  \end{align}
  \end{subequations}

  Now invoke the approximation result for $q_{t}$ in terms of
  $\wf$ from the scalar case (Lemma~\ref{lem:gaussain-hk})
  \begin{equation}
    \int |q_{t}(x,y) - \wf(x,y)| \mu_f(y) = \mc{O}(t)
  \end{equation}
  which combined with \eqref{eq:pt-rt}
  \begin{equation}
    \n{\Phi_{t}(s) - \AAs(s)}_\infty
    \leq \n{s}_{\infty} (\mc{O}(t) + \mc{O}(t)) = \n{s}_{\infty} \mc{O}(t)
  \end{equation}
  establishes the desired estimate
  \begin{equation}
    \n{ \Psi_{t}(s) - \AAs(s) }_{\infty} \leq \mc{O}(t^{2}) +
    \n{s}_{\infty} \mc{O}(t), \qquad \beta = \frac{1}{4t}.
  \end{equation}
\end{proof}
Remark~\ref{rem:nfinfty} applies here as well.

\subsection{Discretization Methods for Vector Bundle Attention}
\label{ssec:disc-vb}
This section describes how to discretize vector bundle self-attention in terms of a modified discrete attention mechanism. The proposed discretization method is based on graph embeddings, see Section~\ref{ssec:disc}.

The vector bundle structure entails that the graph used for discretization is equipped with a \textit{voltage}, which also appears in the corresponding discrete attention mechanism. Voltages are similar to edge weights on a graph with the addition of being \textit{oriented} and \textit{matrix valued}.
\begin{definition}[graph voltages \cite{grossTopologicalGraphTheory1987}]\label{def:voltages}
  Let $\mc{G} = (\mc{V},\mc{E})$ be a graph. A \textit{$G$-voltage}
  on $\mc{G}$ is an edge function on $\mc{G}$ with values in the group $G$
  \begin{equation}
    \alpha : \mc{V}^{\mc{E}} \to G , \qquad \text{with} \qquad \alpha_{ij} =
    \alpha_{ji}^{-1}, \qquad \alpha_{ii} = e_{G}.
  \end{equation}
  The space of $G$-voltages over $\mc{G}$ is denoted by
  \begin{equation}\label{eq:def-Omega}
    \Omega = \{ \alpha : \mc{V}^{\mc{E}} \to G \mid \alpha_{ij} = \alpha_{ji}^{-1} , \alpha_{ii} = e_{G}\}.
  \end{equation}
\end{definition}

A graph voltage induces a variant of the self-attention mechanism.
\begin{definition}[voltage attention]
  Let $\mc{G}$ be a graph with voltage $\alpha$. The \textit{voltage attention weights} are the edge weights
  \begin{equation}
    \kappa^{\alpha \f}_{ij} =
    \begin{dcases}
      \frac{e^{2\beta \la \f_{i} , \alpha_{ij} \f_{j} \ra}}{\sum_{k
      \sim i}e^{2\beta \la \f_{i} , \alpha_{ik} \f_{k} \ra}} , & i
      \sim j \\
      0 , & i \not\sim j,
    \end{dcases}
  \end{equation}
  where $\beta > 0$ is omitted in the notation. \textit{Voltage attention} is the associated attention operator
  \begin{equation}
    \Au_{\alpha} : \F \to \F , \qquad  \Au_{\alpha}(\f)_{i} = \sum_{j\sim i}
    \kappa_{ij}^{\alpha \f} \alpha_{ij} \f_{j}.
  \end{equation}
\end{definition}

Graph voltages can be constructed from connections of vector bundles
if the bundle is discretized, as shown below.
\begin{proposition}[voltages on embedded graphs]\label{prop:voltages-embed}
  Let $E \to M$ be a bundle with connection, $M$ a Riemannian
  manifold, $X = \{x_{i}\} \subset M$ a finite set and $\mc{G}_{X}$
  be the exponential graph, introduced in Definition~\ref{def:GX}.
  This induces on $\mc{G}_{X}$ a voltage $\alpha$ relative to a choice of gauge defined as follows.

  First, choose local gauges $\xi_{i} : \{x_{i}\} \to G$ for all $i
  \in \mc{V}$ (defined on singleton sets). The parallel transport
  along the unique minimizing geodesic connection $x_{i}$ and $x_{j}$
  defines isomorphisms between the respective fibers, which are
  represented by group elements $\tau_{x_{i} x_{j}} \in G$ through the gauges $\{ \xi_{i} \}$. Then the group elements defined by
  \begin{equation}
    \alpha_{ij} = \tau_{x_{i} x_{j}}
  \end{equation}
  form a voltage.
\end{proposition}

\begin{proof}
  Holds by the naturality properties of parallel transport elements \eqref{eq:naturality}.
\end{proof}

\begin{remark}[discrete connections in physics]
  Graph voltages, in the sense of the discrete vector bundle connections, also assume an important role in the context of \textit{lattice gauge theory} \cite{gattringerQuantumChromodynamicsLattice2010}, commonly referred to as \textit{link variables}.
\end{remark}

\begin{remark}[choice of gauge]\label{rem:gauge-choice}
  The graph voltages derived from vector bundles depend on the
  choices of gauge $\xi_{i}$. If $\{\xi_{i}\}$ and $\{\zeta_{i}\}$ are two
  local gauges with associated voltages $\alpha$ and $\alpha'$, then
  \cite{hamiltonMathematicalGaugeTheory2017}
  \begin{equation}
    \alpha_{ij} = \lambda_{i} \alpha_{ij}' \lambda_{j}^{-1}, \qquad
    \lambda_{i} \coloneqq \zeta_{i} \xi_{i}^{-1},
  \end{equation}
  where $\lambda_{i} : \{x_{i}\} \to G$ is the gauge transform that
  transforms $\xi_{i}$ into $\zeta_{i}$. A more comprehensive
  exposition of graph voltages constructed in this manner is given in
  \cite{cassel2025yangmillsmeetsdata}.
\end{remark}

This remark reveals that graph voltages generated by vector bundle
connections can also be interpreted in terms of \textit{discrete vector bundles}. Note that the vector bundle construction that we presented in Section~\ref{ssec:tvb} can also be applied to base manifolds of dimension 0, which is what we consider to be a discrete vector bundle. If $X \subset M$ is a finite set, then the points $x_{i}$ form a 0 dimensional manifold, and we can construct a vector bundle over $X$ by defining
\begin{equation}
  E_{X} = \bigsqcup_{i} E_{x_{i}},
\end{equation}
which is the disjoint union of the fibers of the bundle $E$ over the embedded points. A vector bundle over a zero-dimensional base space is always trivial. The sections of the bundle $E_{X}$ are collections
$\{\mfk{s}_{i}\},\s_{i} \in E_{x_{i}}$ and any section $s \in \Gamma(E)$ can be pulled back to a section $\s \in \Gamma(E_{X}), \s_{i} = s(x_{i})$. Choosing gauges $\xi_{i}$ at the embedded points $x_{i}$ is the same as choosing a global gauge for the discrete bundle $E_{X}$.

This observation, combined with Remark~\ref{rem:gauge-choice}, implies
that voltage attention can also be seen as mapping between discrete bundles, when the voltage is derived from a vector bundle connection.
\begin{definition}[self-attention on discrete bundles]
  Define \textit{self-attention on the discrete bundle $E_{x}$} as
  \begin{equation}\label{eq:defAX}
    \Au_{X} : \Gamma(E_{X}) \to \Gamma(E_{X}) , \qquad
    \Au_{X}(\mfk{s})_{i} = [\xi_{i} , \Au_{\alpha}(\f)_{i}] ,
    \qquad \mfk{s}_{i} = [\xi_{i},\f_{i}],
  \end{equation}
  where $\alpha$ is the voltage induced by the choice of gauge
  $\{\xi_{i}\}$ as in Proposition~\ref{prop:voltages-embed}.
\end{definition}
\begin{remark}[gauge invariance]
  Self-attention on discrete bundles describes the same discrete
  architecture as voltage attention, but highlights the gauge
  transformation properties of voltages and discrete sections. For a
  detailed discussion and interpretation of gauge invariance
  properties for data processing, we refer to
  \cite{weiler2023EquivariantAndCoordinateIndependentCNNs,cassel2025yangmillsmeetsdata}.
\end{remark}

The next theorem relates the mapping \eqref{eq:defAX} to vector bundle self-attention.
\begin{theorem}[voltage attention from vector bundle self-attention]\label{thm:disc-vb}
  Let $s \in \Gamma_0(E)$ be an immersive section, $X = \{x_{i}\} \subset M$ a finite subset and $\s_{i} = s(x_{i})$. The metric $Ds$ on $M$ generates exponential cells $V_{ij}$ as in Lemma~\ref{lem:exp-cell} and an exponential graph $\mc{G}_{X}$ with edge relation $\simf$ as in Definition~\ref{def:GX}. Assume the exponential cells have uniform volume distribution (c.f. \eqref{eq:unif}) and $\n{\s_{i}} = 1$ for all $x_{i} \in X$. Then one has the approximation 
  \begin{equation}
    \n{\AAs(s)(x_{i}) - \Au_{X}(\s)_{i} } \leq
    C_{i} + 2 D_{i} W_{i}  + 2\beta \mc{O}(\veps^{4}).
  \end{equation}
  The norm is calculated in $E_{x_{i}}$ and the discretization error constants are defined by
  \begin{equation}
    C_{i} = \max_{j \sim i} \sup_{y \in V_{ij}} \n{\mc{P}_{x_i y}s(y) - \s_{j}}, \qquad 
    D_{i} = \sum_{j \sim i} \sup_{y \in V_{ij}} \left| e^{-\beta
    d_{s}^{2}(x_{i},y)} - e^{-\beta d_{s}^{2}(x_{i},x_{j})} \right|.
  \end{equation}
\end{theorem}

\begin{proof}
  Denote by $\zeta_{i} : U_{x_{i}} \to G$ the local exponential gauge associated to the metric $Ds$ around $x_{i}$ (Lemma~\ref{lem:exp-gauge}). The section $s$ can be represented locally via the function $f:U_{x_{i}} \to \R^{d}$. When evaluated in this gauge, we have
  \begin{equation}
    \AAs(s)(x_{i}) = [e_{G} , \as (f) (x_{i})]  \qquad
    \text{and} \qquad
    \Au_{X}(\s)_{i} = [e_{G} , \As(\f)_{i}],
  \end{equation}
  where $\f_{i} = f(x_{i})$. Thus,
  \begin{equation}
    \n{\AAs(s)(x_{i}) - \Au_{X}(\mfk{s})_{i} }
    =
    \n{[e_{G} , \as(f)(x_{i})] -  [e_{G} ,
    \As(\f)_{i}]}
    =
    \n{\as(f)(x_{i}) -  \As(\f)_{i}}.
  \end{equation}
  In exponential gauge $\zeta_{i}$, the estimate can be evaluated as in
  scalar case.
  \begin{equation}
    \n{ \as(f)(x_{i}) - \As(\f)_{i} }
    \overset{\text{Thm } \ref{thm:disc-mfd}}{\leq}
    C_{i} +  D_{i} W_{i} + \beta \mc{O}(\veps^{4}).
  \end{equation}
  This proves the claim.
\end{proof}
Remark~\ref{rem:convergence} on the convergence properties of this approximation in the limit $\beta \to \infty$ applies here too.

\begin{remark}[flat bundles]
  \textit{Flat connections} are special connections on vector bundles, characterized by the fact that parallel transport is independent of the chosen path within a given homotopy class. Flat connections are also detectable in the discrete setting via the corresponding voltages, by considering contractible geodesic triangles. If the points $x_{i},x_{j} , x_{k}$ form a complete subgraph of the embedded exponential graph and the triangle spanned by their geodesics is contractible, then the associated voltage coefficients satisfy the \textit{cocycle condition}
  \begin{equation}
    \alpha_{ij} \alpha_{jk} = \alpha_{ik}.
  \end{equation}
  A more detailed discussion of flatness and curvature for graph voltages is given in \cite{jiangGaugeTheoryGraphs2023} and \cite{cassel2025yangmillsmeetsdata}.
\end{remark}

Combining Theorems~\ref{thm:mcfa} and \ref{thm:disc-vb} allows to connect discrete voltage attention and vector bundle mean curvature flow. 
\begin{corollary}[attention mean curvature approximation]
  Under the assumptions of Theorems~\ref{thm:mcfa} and \ref{thm:disc-vb}, voltage attention approximates vector bundle mean curvature flow as
  \begin{equation}
    \n{\Psi_{t}(s)(x_{i}) - \Au_{X}(\s)_{i}} \leq \n{s}_{\infty}
    \mc{O}(t) + \mc{O}(t^{2}) +
    C_{i} + 2 D_{i} W_{i}  +
    2\beta \mc{O}(\veps^{4}).
  \end{equation}
\end{corollary}

We are now in a position to introduce transformer architectures on vector bundles, suitable for modeling smooth and discrete data. 

%% file: TexInput/DT-layers.tex
\section{Data Modeling with Vector Bundle Transformers}\label{sec:layers}
Employing the attention mechanisms introduced in the previous sections, we focus now on expanding the notion of \textit{transformers} to the continuous vector bundle setting. This program is carried out in parallel to transformers in the discrete case, by combining a skip connection and normalization with an attention block. The trainable parameters of our transformer layers encode the connection on the corresponding vector bundle.
For practical application, the continuous layers must be discretized.
Following the discretization procedure from Section~\ref{ssec:disc-vb}, we discretize the smooth vector bundle transformer in terms of a \textit{voltage transformer}, which enables us to apply the model to discrete data. In particular, we show how to embed such data in our vector bundle approach and how our transformer variant applies to data algorithmically. The main result is that the vector bundle attention approach generates a neural network architecture that is remarkably similar to traditional QKV-transformer architectures, which emerge naturally from our geometric framework.

This section addresses transformer layers on vector bundles; as mentioned in Remark~\ref{rem:subsumed}, the \textit{basic manifold case} is also covered as a special case.

\subsection{Classical and Geometric Transformer Layers}
\def\T{\mc{T}}
\def\tmp{\mfk{g}}
\def\r{\pi}
\def\K{\mc{K}}
\subsubsection{Single-Head QKV Transformer Layers}
We review the key-query-value transformer layer as introduced in \cite{vaswaniAttentionAllYou2023}, focusing here only on the single-head variant.

Transformer layers can be understood as functions $\T$ acting on the space of normalized feature vectors
\begin{equation}\label{eq:def-TS}
  \T : \S \to \S , \qquad \S \coloneqq \{ \f \in \R^{N \times d} \mid \n{\f_{i}} = 1 , \forall  i \in [N] \}.
\end{equation}
The general transformer paradigm amounts to first processing inputs via a \textit{position-wise} operation, followed by attention combined with \textit{layer-normalization} and a \textit{skip-connection}. We model normalization and skip connection in terms of the sphere retraction
\begin{equation}\label{eq:pi}
  \r : \S \times \S \to \S, \qquad \r(\f,\tmp)_{i} = \frac{\f_{i} +
  \tmp_{i}}{\n{\f_{i} + \tmp_{i}}}.
\end{equation}
This corresponds to sphere-normalization instead of layer normalization, which is also widely used in the machine learning context and simplifies our formalism slightly. In the transformer architecture, the second argument is supplied by the \textit{QKV-attention map}
\begin{equation}
  \Au_{QKV}(\f)_{i} = \sum_{j} \frac{e^{\beta \la  Q_{i} , K_{j}
  \ra}}{\sum_{k} e^{\beta \la Q_{i} , K_{k} \ra}} V_{j}, \qquad V_{i} = V \f_{i},\quad  Q_{i} = Q \f_{i},\quad K_{i} = K \f_{i},
\end{equation}
where $Q,K,V \in \R^{d \times d}$ are the \textit{query, key and value parameter matrices}. This version of attention is a non-linear transformation, where the weights relevant to attention are computed based on the input. The MLP-blocks of the original transformer architecture are modeled here in terms of a generic smooth function
\begin{equation}
  \K_\theta : \S \to \S,
\end{equation}
parametrized by $\theta$, whose only constraint is to \textit{preserve the factors of the product space} $\S$, which is just the formal statement for being a `position-wise' operation. The formalization is intentionally unspecific in order to accommodate different transformer variants, such as inverted bottleneck models \cite{vaswaniAttentionAllYou2023}, or mixture-of-expert models with some inherent sparsity \cite{muComprehensiveSurveyMixtureofExperts2026}. The \textit{QKV}-transformer layer is then defined as the function
\begin{equation}\label{eq:TQKV}
  \T_{QKV} : \S \to \S ,  \qquad \T_{QKV}(\f) = \r(\tmp,\Au_{QKV}(\tmp)), \qquad \tmp = \K_{\theta}(\f).
\end{equation}
Algorithmically, this corresponds to the first applying the position-wise block $\K_{\theta}$ followed by an attention block. This is the opposite ordering of the blocks compared to the original transformer architecture in \cite{vaswaniAttentionAllYou2023}, which becomes immaterial however when considering deeply layered architectures.

\subsubsection{Transformer Layers on Vector Bundles}\label{ssec:tlvb}
Transformer layers on vector bundles use the basic composition model \eqref{eq:TQKV} for the QKV-transformer to construct similar mappings, but in the geometric setting. Thus, a transformer layer on a vector bundle is represented by a function of the form
\begin{equation}
  \TT : \Gamma(S(E)) \to \Gamma(S(E)) \qquad S(E) \coloneqq \{ V \in E \mid \n{V} = 1 \}.
\end{equation}
The set $S(E)$ is known as the \textit{sphere bundle} associated to $E$, a fiber bundle where the fibers are spheres instead of vector spaces. The sphere bundle inherits a projection from $E$ and fibers. Sections can be defined analogously to the bundle case, see \eqref{eq:proj} and \eqref{eq:fiber}. A section $s \in \Gamma(S(E))$ of the sphere bundle is simply a section of $E$ which is normalized $\n{s(x)} = 1$ at every point $x \in M$ and $\Gamma(S(E))$ represents a continuous counterpart to the space $\S$ in \eqref{eq:def-TS}. Analogous to \eqref{eq:pi}, there is a retraction from $E$ to $S(E)$ converting sections of $E$ to sections of the sphere bundle
\begin{equation}
  \r : \Gamma(E) \times \Gamma(E) \to \Gamma(S(E)) ; \qquad
  \r(s,s')(x) = \frac{s(x) + s'(x)}{\n{ s(x) + s'(x) }}.
\end{equation}
The \textit{vector bundle transformer layer} is then defined as the composition of retraction and attention
\begin{equation}\label{eq:def-TT}
  \TT : \Gamma_{0}(S(E)) \to \Gamma(S(E)) ; \qquad \TT(s) = \r(s,\AAs(s)).
\end{equation}

We understand this function in the same way as the transformer function \eqref{eq:TQKV}, namely as a parametrized network layer, where the parameter space in this case is the \textit{connection} of the bundle $E$. In order to make this statement concrete, one must study the discretization of $\TT$, which we discuss in Section~\ref{ssec:datamodel}.
As it turns out, the vector bundle transformer induces, after discretization and suitably sparse parametrization, algorithmic updates that resemble the QKV-transformer updates. This result is particularly interesting in our opinion, since both types of parameters $Q,K,V$ and $\theta$ of the QKV-transformer are reproduced in a unifying manner by the \textit{connection parameters} of $\TT$, and the alternation between attention and position-wise blocks arises \textit{naturally} in our geometric approach. 

\begin{remark}[neglecting immersion assumptions]
  Note that the vector bundle transformer function is only defined for \textit{immersive} sections of the sphere bundle, because $\AAs$ is only defined for immersive sections. We do not emphasize this point further, because, from a practical point of view, non-immersive sections are a `zero-measure' subset in the sense that a small noise perturbation of a non-immersive section will turn it into an immersive one. Therefore, it is safe to assume that data are represented by immersive sections in the data science context.
\end{remark}

\subsubsection{Variational Description and Relation to Mean Curvature Flows}\label{ssec:var-desc}
In view of Theorem~\ref{thm:mcfa}, there is a clear relation between vector bundle transformers and mean curvature flows, allowing us to describe vector bundle transformers from a variational perspective.

Theorem~\ref{thm:mcfa} states that $\AAs$ approximates $\Psi_{t}$, which is denoted here by $\AAs \approx \Psi_{t}$. This implies the relation 
\begin{equation}
  \r(s,\Psi_{t}(s)) \approx \r(s, \AAs(s)) = \TT(s),
\end{equation}
i.e. the vector bundle transformer approximates the operator
\begin{equation}\label{eq:def-Pi}
  \Pi(s) \coloneqq \pi(s,\Psi_{t}(s)), \qquad \Pi(s)(x) = \frac{s(x) + \Psi_{t}(s)(x)}{\n{s(x) + \Psi_{t}(s)(x)}}
\end{equation}
in the limit of short diffusion scales $t \to 0$.

The operator $\Pi$ can also be understood in a variational sense, which provides a new perspective also on $\TT$. The mean curvature flow operator $\Psi_{t}$ can be viewed as the gradient descent operator for the area functional $\Ar : \Gamma_{0}(E) \to \R$ (see \eqref{eq:area-vb}), which integrates the gradient descent equation from time 0 up to $t$. Therefore, the mean curvature flow is naturally associated to the problem of minimizing the area functional.
If we constrain the area functional to a \textit{sphere bundle}, we obtain the constrained optimization problem
\begin{equation}\label{eq:optim}
  \min_{s \in \Gamma_{0}(E)} \Ar(s), \qquad \n{s(x)} = 1,  \forall x \in M,
\end{equation}
which is challenging in the sense that neither the objective nor the constraint set are convex. Such a problem may be approached by an alternating iteration scheme: first perform gradient descent with respect to $\Ar$ (whereby the constraint is violated) and then project back to the feasible set.
One solution method is to use the gradient descent operator $\Psi_{t}$ followed by the retraction $\pi$. Iterating  these two steps amounts to computing the powers of $\Pi$ defined by \eqref{eq:def-Pi}. This argument shows a connection between $\TT$ and the optimization problem \eqref{eq:optim}, in the sense that $\TT$ is an approximation of $\Pi$.

\subsection{Data Modeling and Processing with Geometric Transformer Layers}\label{ssec:datamodel}
This subsection describes how vector bundle transformer layers may be applied in practice by showing how to interpret discrete input data $\f \in \F$ from the vector bundle perspective and to process them using $\TT$. This is based on the observations from Section~\ref{ssec:disc-vb} on discrete vector bundles. Throughout, we consider a finite subset $X = \{ x_{i}\}_{i \in [N]}$ of $M$. Recall that $\f$ are node features over some graph $\mc{G}$.

\subsubsection{Data as Smooth Sections}
In order to relate feature vectors $\f = \{ \f_{i} \}_{i \in [N]}$ to the vector bundle perspective, we assume that there exists a section $s \in \Gamma(E)$ and local gauges $\xi_{i} , i \in [N]$ at locations $x_{i}$, such that the values $s(x_{i})$ of the section are represented by the vectors $\f_{i}$ in the specified gauges $\xi_{i}$. Furthermore, we assume that the data graph $\mc{G}$ is equal to the exponential graph $\mc{G}_{X}$ induced by the structure tensor $Ds$ (Definition~\ref{def:GX} with $g = Ds$). This is expressed by the equations
\begin{equation}\label{eq:sxi-fi}
	s(x_{i}) = [\xi_{i} , \f_{i}] \in E_{x_{i}}, \qquad i \in [N].
\end{equation}
In other words, the vectors $\f_{i}$ represent the section $s$ in the specified locations $x_{i}$ in the chosen reference gauges $\xi_{i}$ and the  graph relation $\mc{G}$ between the tokens can also be captured by the exponential graph $\mc{G}_{X}$ of $s$. This assumption postulates the existence of a smooth manifold $M$ such that there is a vector bundle $E \to M$ with a section $s$ and sites $x_{i}$ such that \eqref{eq:sxi-fi} holds. The existence of these smooth structures is not a strong assumption, since for a given finite set of vectors, one can always find a suitable interpolation of them on a smooth bundle and construct sections that have the desired properties (e.g. by using the trivial bundle). See also \cite{casselBundleScaleSpaces2025} where this is specified in more detail.

While it is feasible to construct smooth functions which interpolate a finite set of points, it is not clear whether the same is true for the assumption $\mc{G}_{X} = \mc{G}$. This assumption requires that the covariant derivatives of the section $s$ can be adapted such that the edge relation of the exponential graph $\mc{G}_{X}$ matches the predefined relation $\sim$ of the graph $\mc{G}$. Using the exponential gauge from Lemma~\ref{lem:exp-gauge} it is possible to tune the edge relation of $\mc{G}_{X}$ \textit{locally} at a given embedded point $x_{i}$, but the local adaptations may \textit{globalize} or not. We use $\mc{G} = \mc{G}_{X}$ as a working assumption without investigating to which degree such an assumption can be validated in practice.

Additionally, one must choose a connection on $E$ such that the vector bundle transformer may be defined. This connection will be interpreted in the following as the set of trainable parameters of the vector bundle transformer.

\subsubsection{Approximating Vector Bundle Transformer Layers}
We consider the processing of data of the form \eqref{eq:sxi-fi} by \eqref{eq:def-TT}. Applying $\TT$ to $s$ yields a new section $\TT(s)$ which can be evaluated at the sites $x_{i}$ and represented in the chosen gauge $\xi_{i}$. This defines a mapping $\S \to \S, \f \mapsto \hat{\f}$, where $\hat\f$ satisfies the equation
\begin{equation}
	\TT(s)(x_{i}) = [\xi_{i}, \hat\f_{i}] \in E_{x_{i}}, \qquad \forall i \in [N].
\end{equation}
This equation is usually prohibitive for practical use, since it requires to build explicit models of the latent quantities $M,E$ and $s$.
Theorem~\ref{thm:disc-vb} provides a feasible approximation to $\hat\f$, however. The theorem ensures an approximation of $\AAs(s)$ by $\Au_{\alpha}(\f)$, which yields
\begin{equation}\label{eq:def-TA}
	\hat\f \approx \pi(\f, \Au_{\alpha}(\f)) \eqqcolon \T_{\alpha}(\f),
\end{equation}
where $\approx$ means equality up to the error terms specified in Theorem~\ref{thm:disc-vb}. The voltage $\alpha$ is constructed according to Proposition~\ref{prop:voltages-embed} based on the connection on $E$ and $\mc{G}_{X}$.
Equation \eqref{eq:def-TA} defines the \textit{voltage transformer} $\T_{\alpha} : \S \to \S$, which serves as a numerically feasible discrete approximation to $\TT$. The discrete architecture can be expressed compactly as
\begin{equation}\label{eq:Talpha}
  \T_{\alpha}(\f) = \pi(\f , \Au_{\alpha}(\f)), \qquad
  \Au_{\alpha} (\f)_{i} = \sum_{j \sim i} \frac{e^{2 \beta \la B_{ii} , B_{ij}} \ra}{\sum_{k \sim i} e^{2 \beta \la B_{ii} ,  B_{ik} \ra  }} B_{ij},
\end{equation}
where
\begin{equation}\label{eq:Bij}
	B_{ij} = \alpha_{ij} \f_{j} , \qquad j \sim i.
\end{equation}
\begin{remark}[comparison to the QKV transformer]
  The functional form of the voltage transformer \eqref{eq:Talpha} closely resembles the QKV-transformer \eqref{eq:TQKV}. Attention is calculated in terms of the softmax-dot-product attention based on linear transformations of the input $\f$. Whereas the QKV transformer works in terms of three independent linear transformations $Q,K,V$, the voltage transformer uses a \textit{single} linear transform, which varies across the graph, however. Every edge $ij$ of the graph holds a distinct state vector $B_{ij}$, whereas in the QKV transformer, every node $i$ holds three independent state vectors $Q_{i}, K_{i}, V_{i}$. The QKV transformer places the state on the nodes, whereas the voltage transformer places the state on the edges. Furthermore, the linear transformation $\f_{i} \mapsto B_{ij}$ is constrained by the fact that it must be realizable in terms of the group $G$, the voltage $\alpha$ and the representation $\rho$. In contrast, the transformation matrices $Q,K,V$ are unconstrained.

  The update schemes for both architectures are similar, but the voltage transformer is more complex and uses more parameters. As an example, consider the case where $\mc{G}$ is the complete graph on $N$ vertices. The parameter count of the QKV transformer is independent of $N$ whereas the parameters of the voltage transformer scale quadratically i.e. $\mc{O}(1)$ versus $\mc{O}(N^{2})$. Moreover, the voltage transformer does not use position-wise transformations as the QKV-transformer does.
\end{remark}
In the sequel we define a \textit{sparse} neural parametrization of the voltage transformer, which represents the state similarly to the QKV-transformer.

\subsection{Parametrizing Geometric Transformer Layers}
The previous subsection explained how to process data $\f$ in terms of $\TT$ under the assumption that the connection on $E$ is known. In this subsection, we assume that the connection is not fixed, but a \textit{free, learnable parameter} of the vector bundle transformer layer $\TT$. This perspective is explored here for the voltage transformer $\T_{\alpha}$, the discrete approximation to $\TT$. The parameter space of the voltage transformer is the set $\Omega$ of $G$-voltages over $\mc{G}$ as specified by Definition~\ref{def:voltages}. We define a particular subspace $\Omega_{0}$ which improves the scaling behavior of voltage transformers.

\subsubsection{Parameter Space of Voltage Transformer Layers}
Utilizing the connection of $E$ as a \textit{learnable parameter} entails for the voltage transformer architecture $\T_{\alpha}$ that the voltage $\alpha$ is not fixed, but freely parametrized within a feasible set. Recall the space of all graph voltages \eqref{eq:def-Omega}
\begin{equation}
  \Omega = \{ \alpha : \mc{V}^{\mc{E}} \to G \mid \alpha_{ij} = \alpha_{ji}^{-1} , \alpha_{ii} = e_{G}\}.
\end{equation}
We record two properties of this space. Firstly, in contrast to most machine learning architectures, the space $\Omega$ is not a vector space, but the product manifold $G^{m}$, where $m$ is the number of undirected edges in the graph (recall that $G$ is a Lie group). Therefore, training such an architecture is equivalent to optimization on this high dimensional manifold, which requires corresponding modifications of the gradient descent methods used for training in machine learning. Secondly, $\Omega$ may be too large to be used in practice, since it parametrizes the edges of the graph individually, which is infeasible for large datasets.

The size of the parameter space can be controlled by restriction to some smaller subset. A particularly simple one is constructed as follows. First equip the graph $\mc{G}$ with an orientation, that is a partial ordering relation $<$ between the graph nodes\footnote{Many data graphs possess such an orientation naturally, think of the linear ordering of text sequences.}. Then define
\begin{equation}
  \Omega_{0} \coloneqq \{ \alpha \in \Omega \mid  \exists \alpha_{0}
  \in G ,  \xi = \{ \xi_{i} \} \in G^{N} :  \; 
    \alpha_{ij} = \xi_{i} \alpha_{0} \xi_{j}^{-1}, \; \forall i > j \} \cong G^{N} \times G.
\end{equation}
The voltages in $\Omega_{0}$ are those which can be represented using a gauge transform $\xi \in G^{N}$ and a constant group element $\alpha_{0} \in G$. This implies 
\begin{equation}
  \alpha_{ij} = \alpha_{ji}^{-1} = \xi_{i} \alpha_{0}^{-1} \xi_{j}^{-1} \quad \text{if} \quad i < j.
\end{equation}
As a result, $\Omega_{0}$ scales in terms of the graph nodes instead of the edges.

If $\alpha$ is restricted to $\Omega_{0}$ the voltage transformer \eqref{eq:Talpha} simplifies. The vectors $B_{ij}$ are now calculated as
\begin{equation}\label{eq:Bij-sparse}
	B_{ij} = \begin{cases}
  	\alpha_{0} \xi_{j}^{-1}\f_{j} & i>j , \\
    \alpha_{0}^{-1} \xi_{j}^{-1}\f_{j} & i < j \\
    \xi_{i}^{-1} \f_{i} & i = j
  \end{cases}
  ,
\end{equation}
allowing to parallelize the matrix multiplication over nodes instead of edges. 

In the vector bundle context, the subspace $\Omega_{0}$ corresponds to connections on $E$, which are \textit{constant} up to gauge transformations. From the geometrical or gauge theoretic point of view, such connections are not particularly informative. In our discrete case however they lead to a more efficient parametrization of the corresponding transformer layers, still in accordance with discrete bundle theory.

\subsubsection{Neural Parametrization and Algorithmic Evaluation}\label{ssec:algo}
\begin{wrapfigure}[10]{R}{.25\linewidth}
\vspace{-2\baselineskip} 
\begin{minipage}{0.25\textwidth}
\begin{algorithm}[H]
\caption{Evaluation with auxiliary variable $\tmp$.}\label{alg:cap}
  \begin{algorithmic}
  \State \textbf{Input} $\f$
  \State $\tmp \gets \xi^{-1} \f$
  \State $\tmp \gets \T_{\alpha_{0}}(\tmp)$  
  \State $\f \gets \xi \tmp$
  \State $\tmp \gets (\xi')^{-1}\f$
  \State $\tmp \gets \T_{\alpha_{0}'}(\tmp)$
  \State \textbf{Return} $\xi'\tmp$
  \end{algorithmic}
\end{algorithm}
\end{minipage}
\end{wrapfigure}
Restricting the voltage transformer to the parameter-subset $\Omega_{0}$ reduces the number of parameters, but the parameter scaling for the voltage transformer is still steeper than for the QKV transformer. We next show how to further compress the parameter space to achieve an effective parametrization.

We consider an algorithm for computing the composition of two transformer layers. Let $\alpha , \alpha' \in \Omega_{0}$ denote two voltages which can be written as $\xi_{i} \alpha_{0} \xi_{j}^{-1}$ and $\xi'_{i} \alpha'_{0} (\xi')_{j}^{-1}$, respectively. The composition $\T_{\alpha'} \circ \T_{\alpha} $ then amounts to applying Algorithm~\ref{alg:cap}, using one auxiliary variable $\tmp \in \S$. In the algorithm, the function $\T_{\alpha_{0}}$ is defined as
\begin{subequations}
\begin{align}
	\T_{\alpha_{0}}(\tmp) = \pi(\tmp , \Au_{\alpha_{0}}(\tmp)), &\qquad
  \Au_{\alpha_{0}}(\tmp)_{i} = \sum_{j \sim i} \frac{e^{2 \beta \la B^0_{ii} , B^0_{ij}} \ra}{\sum_{k \sim i} e^{2 \beta \la B^0_{ii} ,  B^0_{ik} \ra  }} B^0_{ij},
  \qquad
  \\ 
  &B_{ij}^0 = \begin{cases}
  	\alpha_{0} \tmp_{j} & i>j , \\
    \alpha_{0}^{-1} \tmp_{j} & i < j \\
    \tmp_{i} & i = j
  \end{cases}
  ,
\end{align}
\end{subequations}
$\T_{\alpha_{0}'}$ is defined by the same form, with $\alpha_{0}'$ instead of $\alpha_{0}$. The following diagram represents the flow of variables, alternating $\tmp$ and $\f$
\begin{equation}
	\begin{tikzcd}
    & \tmp \ar[r,"\T_{\alpha_{0}}"] & \tmp \ar[rd,"\xi"] \ar[rr,dashed,color=red] &  & \tmp \ar[r,"\T_{\alpha_0'}"] & \tmp \ar[dr,"\xi'"]  \\
    \f \ar[ur,"\xi^{-1}"]  \ar[rrr,"\T_{\alpha}" ]& & & \f \ar[ur,"(\xi')^{-1}"] \ar[rrr,"\T_{\alpha'}"] &&& \f 
  \end{tikzcd}
  .
\end{equation}
The variable $\f$ is only important for input and output of the algorithm, the transformation $\tmp \to \f \to \tmp$ in the middle part of the diagram can be absorbed into a single transition $\tmp \to \tmp$ giving the more streamlined implementation
\begin{equation}
	\begin{tikzcd}
    \f \ar[r,"\xi^{-1}"] & \tmp \ar[r,"\T"] & \tmp \ar[rr,"(\xi')^{-1}\xi",color=red] &  & \tmp \ar[r,"\T'"] & \tmp \ar[r,"\xi'"] & \f  
  \end{tikzcd}
  .
\end{equation}
Furthermore, the relation between $\f$ and $\tmp$ is a gauge transformation $\xi \in G^{N}$. Also the mapping $\tmp \xrightarrow{(\xi')^{-1}\xi} \tmp$ is a gauge transformation. If $G = \SO(d)$, then such gauge transformations are universal, in view of the normalized feature vectors comprising the set $\S$. In this case, \textit{any} transformation $\S \to \S$ that splits over the factors of the product $\S$ can be represented by gauge transformations, because $\SO(d)$ acts transitively on $\S$\footnote{
  If $G \neq \SO(d)$ gauge transformations preserve invariants in the input, but we only discuss the $\SO(d)$-case.
}.
The input tokens are processed independently; features are not pooled or aggregated in this step, but processed position-wise.

The above considerations suggest a more sparse implementation of the vector bundle transformer by replacing the gauge transformations in the algorithm by the same kinds of neural networks used for QKV transformer layers, e.g. pointwise inverted bottleneck MLPs. Replacing the gauge transformations by such neural networks $\K_{\theta}$ yields the \textit{neural parametrization} for the vector bundle transformer. In the case of two layers, the neural parametrization reads
\begin{equation}
	\begin{tikzcd}
    \f \ar[r,"\K_{\theta}"] & \tmp \ar[r,"\T_{\alpha_{0}}"] & \tmp \ar[r,"\K_{\theta'}"]   & \tmp \ar[r,"\T_{\alpha'_{0}}"] & \tmp \ar[r,"\K_{\theta''}"] & \f  
  \end{tikzcd},
\end{equation}
where $\theta,\theta',\theta''$ are the parameter vectors of the neural network blocks.

Deeper layering of vector bundle transformer layers is achieved by iterating the basic block
\begin{equation}
  \tmp \xrightarrow{\K_{\theta'}} \tmp \xrightarrow{\T_{\alpha_{0}}} \tmp.
\end{equation}
This corresponds exactly to the structure of classical transformer networks, as in \cite{vaswaniAttentionAllYou2023}, which alternatingly includes attention blocks and neural network blocks, after replacing the QKV-attention block by the $\alpha_{0}$-block.

\begin{remark}[nonlinear neural parametrization]
  Note that the transformation $\f \mapsto \xi \f$ is linear in $\f$. The neural parametrization above is nonlinear, however. The interpretation is that the network $\K_{\theta}$ \textit{predicts} the suitable gauge transformation $\xi(\f)$ based on the inputs. The neural parametrization works by implementing a transformation $\f \mapsto \xi(\f) \f$ which is nonlinear, because the choice of gauge also depends on $\f$.
\end{remark}

\begin{quote}
\textbf{To summarize:} stacked voltage transformer layers, when considered in the neural parametrization, can be evaluated using an alternation of feed-forward networks and attention blocks, with voltage attention in place of classical QKV-attention.
\end{quote}

%% file: TexInput/conclusion.tex
\section{Conclusion}\label{sec:conc}
We point out some directions for future research.

While this work focused exclusively on theory building for vector bundle transformer methods, our future work will evaluate our framework as a general-purpose machine learning architecture and compare against established transformer architectures.

Furthermore, we are investigating how the vector bundle structures interact with attention maps and transformer layers. A natural question arising in this context is how the bundle geometry affects the machine learning properties of associated transformer layers. In particular, it is unclear how the bundle curvature or the bundle topology interact with learning performance. We are also interested in combining our techniques with other machine learning architectures based on \textit{Laplacians and heat kernels} on vector bundles, e.g. \cite{gaoGeometrySynchronizationProblems2019,bodnarNeuralSheafDiffusion2023,cassel2025yangmillsmeetsdata}.

Additionally, one could elaborate on the variational characterization of transformer layers. In Section~\ref{ssec:var-desc}, we show that transformer layers can be related to area minimization problems, with spherical constraints. The resulting optimization problem is complex in that neither the objective function nor the constraint exhibit convexity. This can be cured to some extent by reformulating the area functional in terms of a quadratic Polyakov functional and relaxing the hard sphere constraint to a soft constraint. Soft constraint here means that a potential function is added to the objective whose set of minimizers is the feasible set of the original optimization problem. This goal could be achieved by a \textit{Landau-Ginzburg} functional \cite{jostRiemannianGeometryGeometric2017}.
This setup also admits natural extensions to the vector bundle setting via the \textit{gauged linear sigma model} formalism \cite{horiMirrorSymmetry2003a}. Considering the Landau-Ginzburg functional could simplify the optimization procedure and establish new relationships to other geometric modeling schemes for data science, such as the \textit{diffuse interface models} \cite{bertozziDiffuseInterfaceModels2012}.

We are also working on interpreting concepts from the literature on transformer architectures, such as \textit{positional encodings} and \textit{multi-head attention}, into our geometric formalism. Of particular interest are the \textit{rotary positional encodings (RoPE)} \cite{suRoFormerEnhancedTransformer2024}. 

Recent empirical findings \cite{Fel:2026aa} indicate that elaborated \textit{dynamic} variants of \textit{archetypal analysis} \cite{Cutler:1994aa} play a major role for representation learning by foundation models, in terms of tokens formed by the sum of convex mixtures of archetypes through multi-head attention. This empirical finding is, in turn, reminiscent of the classical union-of-subspaces signal model of compressed sensing \cite{Lu:2008vv,Blumensath:2009uj,Wimalajeewa:2015tl}. We hope that our results on the dynamics of attention in terms of mean curvature flows might stimulate further insights into these mechanisms.

Delving into these issues is beyond the scope of our paper. We merely conjecture at this point that our \textit{geometric} approach to \textit{self-attention} in \textit{vector bundle transformers}, whose parameterization is \textit{derived} using a natural regularization principle (mean curvature flow) and hence has a clear mathematical interpretation, might provide a good basis for advancing our understanding of transformer architectures, combining aspects from differential geometry and machine learning.

%% file: TexInput/proofs.tex
\section{Additional Lemmata}

\begin{lemma}[Gaussian heat kernel approximation]\label{lem:gaussain-hk}
  \begin{equation}
    \int_{M} | q_{t}(x,y) - \wf(x,y) | \mu_f(y) = \mc{O}(t), \qquad \beta =
    \frac{1}{4t}.
  \end{equation}
\end{lemma}
\begin{proof}
  \def\pit{(4\pi t)^{n/2}}
  \def\ef#1{e^{-d_{f}^{2}(x,#1) / 4t}}
  \def\e#1{\mbf{e}(#1)}
  \def\r#1{\mbf{r}(#1)}
  Set
  \begin{equation}
    \beta = \frac{1}{4t}, \qquad \r{v} = \mc{O}(\n{v}^{2})   \qquad \text{and} \qquad \e{v} = \frac{e^{- \n{v}^{2} / 4t}}{\pit}
  \end{equation}
  in this proof. The $L^{1}$-distance between $q_{t}$ and $\wf$ evaluates to 
  \begin{equation}
    \int_{M} \abs{ q_{t}(x,y) - \wf(x,y) } \mu_f(y)
    =
    \int_{U_{x}} \frac{\ef{y}}{\pit} \abs{ j(x,y)^{-1/2} -
    \frac{\pit}{ \int_{U_{x}} \ef{z} dz} } \mu_f(y) .
  \end{equation}
  Recall from \eqref{eq:tangent-ccord} that the integrals in the last expression can be calculated in tangent space coordinates $v \in B_\veps \subset  T_{x} M$ around $x$, i.e. $y = \exp_{x}(v)$. With this parametrization we have $d_{f}(x,y) = \n{v}$ and integrals reduce to Lebesgue integrals
  \begin{equation}
    \int_{M} \abs{q_{t}(x,y) - \wf(x,y)} \mu_f(y)
    = \int_{B_{\veps}} \e{v} \abs{ \det Df(v)^{-1/4} -
    \frac{1}{ \int_{B_{\veps}} \e{w} \sqrt{\det Df(w)} dw}}
    \sqrt{\det Df(v)} dv.
  \end{equation}
  Then expand the metric determinant around $v=0$ to second order \cite[Proposition~1.28]{berlineHeatKernelsDirac2004} (first order term vanishes)
  \begin{equation}
    \det Df(v) = 1 + \r v.
  \end{equation}
  This implies
  \begin{equation}
    \det Df(v)^{-1/4} = 1 - \frac{1}{4} \r v = 1 + \r v, \qquad \text{and} \qquad \sqrt{\det Df(v)} = 1 + \r v.
  \end{equation}
  Thus,
  \begin{subequations}
  \begin{align}
    \int_{M} | q_{t}(x,y) - \wf(x,y) | \mu_f(y)
    &=
    \int_{B_{\veps}}
    \e{v}
    \abs{ 1 + \r{v}  - \frac{1}{ \int_{B_{\veps}} \e{w} (1 + \r w)
    dw}} (1 + \r v) dv
    \\&=
    \int_{B_{\veps}}
    \e{v}
    \abs{ 1  - \frac{1}{ \int_{B_{\veps}} \e{w} (1 + \r w) dw}} (1 + \r v) dv
    \\ &\qquad \qquad \qquad + \int_{B_{\veps}} \notag
    \e{v} \r v(1 + \r v) dv
    \intertext{
      Since $\mbf{r}$ is a shorthand for big-O notation, the relation $\r{v}(1 + \r{v}) = \r{v}$ holds, and we obtain \notag
    }
    \\
    \int_{M} | q_{t}(x,y) - \wf(x,y) | \mu_f(y)
    &=
    \abs{ 1  - \frac{1}{ \int_{B_{\veps}} \e{w} (1 + \r w) dw}}
    \int_{B_{\veps}}
    \e{v} (1 + \r v) dv
    + \int_{B_{\veps}} \e{v} \r v dv.
  \end{align}
  \end{subequations}
  After a change of variables $v \mapsto \sqrt{\beta} v$, the integral over $\e{v}$ can be expressed in terms of the $n$-dimensional error function
  \begin{equation}
    \int_{B_{\veps}} \e{v} dv
    =
    \int_{B_{\sqrt{\beta}\veps}} \frac{e^{- \n{v}^2}}{\pi^{n/2}} dv
    =
    \mrm{erf}^{n}(\sqrt{\beta}\veps).
  \end{equation}
  The integral over $\e{v}\r{v}$ can be estimated to be $\mc{O}(\beta^{-1})$, because there is a constant $C > 0$ such that
  \begin{equation}
    \abs{\int_{B_{\veps}} \e{v} \r v dv} \leq
    C
    \int_{\R^{d}} \e{v} \n{v}^{2} dv = \mc{O}(t) = \mc{O}(\beta^{-1}) .
  \end{equation}
  This produces
  \begin{equation}
    \int \abs{ q_{t}(x,v) - \wf(x,v) } dv
    =
    \left|1 - \frac{1}{\mrm{erf}^{n}(\sqrt{\beta}\veps) +
    \mc{O}(\beta^{-1})} \right| (\mrm{erf}^{n}(\sqrt{\beta}\veps) +
    \mc{O}(\beta^{-1})) + \mc{O}(\beta^{-1})
  \end{equation}
  Then use the following expansion for the error function \cite[p.~299]{abramowitz1964handbook} in the limit $\beta \to \infty$
  \begin{equation}
    \mrm{erf}^{n}(\sqrt{\beta}\veps) = 1 -
    \mc{O}\left(\frac{e^{-\beta\veps^2}}{{\beta^{1/2}}} \right),
  \end{equation}
  such that
  \begin{align}
    \int \abs{ q_{t}(x,v) - \wf(x,v) } dv
    &=
    \abs{1 - \frac{1}{1 - \mc{O}(\frac{e^{-\beta\veps^2}}{\beta^{1/2}}) +
    \mc{O}(\beta^{-1})} } \left(1 -     \mc{O}\left(\frac{e^{-\beta\veps^2}}{{\beta^{1/2}}} \right) + \mc{O}(\beta^{-1})\right) + \mc{O}(\beta^{-1}).
  \end{align}
  Using further the properties of the big-O notation yields $\mc{O}(\frac{e^{-\beta\veps^2}}{\beta^{1/2}}) + \mc{O}(\beta^{-1}) = \mc{O}(\beta^{-1})$ and the estimate becomes
  \begin{equation}
    \int \abs{ q_{t}(x,v) - \wf(x,v) } dv
    =
    \abs{1 - \frac{1}{1 + \mc{O}(\beta^{-1})} } (1  + \mc{O}(\beta^{-1})) + \mc{O}(\beta^{-1}).
  \end{equation}
  The last expression can be further simplified using the first order approximation
  \begin{equation}
    \frac{1}{1 + \mc{O}(\beta^{-1})}
    = 1 - \mc{O}(\beta^{-1}).
  \end{equation}
  This leads to the desired result
  \begin{align}\label{eq:qt-omegaf}
    \int \abs{ q_{t}(x,v) - \wf(x,v) } dv
    &=
    \abs{1 - 1 + \mc{O}(\beta^{-1})} (1  + \mc{O}(\beta^{-1})) + \mc{O}(\beta^{-1})
    \\&=
    \mc{O}(\beta^{-1}) (1  + \mc{O}(\beta^{-1})) + \mc{O}(\beta^{-1}) =
    \mc{O}(\beta^{-1}) = \mc{O}(t)
  \end{align}
\end{proof}

Notation in the following lemmas is independent of the main text.
\begin{lemma}[vector normalization]\label{lem:vec-norm}
	Let $x,y \in \R^{n}_{+}$ be two vectors with $\n{x - y}_{1} \leq \veps$ with sums $s_{x} = \sum_{i} x_{i}$ and $s_{y} = \sum_{i} y_{i}$ and $s_{x} \geq 1$. Then
  \begin{equation}
    \n{\frac{x}{s_{x}} - \frac{y}{s_{y}}}_{1} \leq 2\veps
  \end{equation}
\end{lemma}

\begin{proof}
  First note that
  \begin{equation}
  	| s_{x} - s_{y} | \leq \sum_{i} | x_{i} - y_{i} | \leq \veps
  \end{equation}
  and
  \begin{equation}
    \n{\frac{x}{s_{x}} - \frac{y}{s_{y}}}_{1}
    \leq \n{\frac{x}{s_{x}} - \frac{y}{s_{x}}}_{1}
    +
    \n{\frac{y}{s_{x}} - \frac{y}{s_{y}}}_{1}
  \end{equation}
  For the first term
  \begin{equation}
    \n{\frac{x}{s_{x}} - \frac{y}{s_{x}}}_{1}
    = \frac{1}{s_{x}} \n{x - y}_{1} \leq \veps.
  \end{equation}
  For the second term use $\n{y}_{1} = s_{y}$ and 
  \begin{equation}
    \n{\frac{y}{s_{x}} - \frac{y}{s_{y}}}_{1}
    = \n{y}_{1} \abs{ \frac{1}{s_{x}} - \frac{1}{s_{y}} }
    = s_{y} \abs{ \frac{s_{y} - s_{x}}{s_{x}s_{y}}}
    =  \frac{1}{s_{x}}\abs{ s_{y} - s_{x} } \leq \veps
  \end{equation}
  This proves the claim.
\end{proof}

\def\sm{\mrm{sm}}
\begin{lemma}[softmax Lipschitz condition]\label{lem:sm}
	Let $x,y \in \R^{n}$ be two vectors. Then
  \begin{equation}
    \n{\sm(x) - \sm(y)}_{1} \leq 2 \n{x-y}_{\infty}
  \end{equation}
\end{lemma}

\begin{proof}
  Use the mean value theorem
  \begin{equation}
    \n{\sm(x) - \sm(y)}_{1} = \n{d\sm(z)[x - y]}_{1},
  \end{equation}
  where $d\sm$ is the Jacobian of $\sm$ and $z$ some vector. The explicit equation for the Jacobian is with $w = x - y$
  \begin{equation}
  	d \sm(z)[w]_i =  p_{i} (w_{i} - \sum_{j} w_{j} p_{j}), \qquad p = \sm(z) \in \R^{n}.
  \end{equation}
  Then note
  \begin{equation}
  	\n{d \sm(z)[w]}_{1} = \sum_{i} \Big|p_{i} (w_{i} - \sum_{j} w_{j} p_{j})\Big|
    \leq \sum_{i} p_{i} |w_{i}| + \sum_{j} p_{j} |w_{j}| \sum_{i} p_{i}.
  \end{equation}
  and $\sum_{i} p_{i} = 1$. This implies
  \begin{equation}
  	\n{d \sm(z)[w]}_{1} 
    \leq 2 \sum_{i} p_{i} |w_{i}|  \leq 2 \n{w}_\infty,
  \end{equation}
  since the convex combination of the absolute values is bounded from above by the max value of the $w_{i}$. To conclude
  \begin{equation}
    \n{\sm(x) - \sm(y)}_{1} = \n{d\sm(z)[x - y]}_{1} \leq 2 \n{x - y}_\infty.
  \end{equation}
\end{proof}

%% file: gt.bbl
\begin{thebibliography}{10}

\bibitem{abramowitz1964handbook}
{\sc Abramowitz, M., and Stegun, I.~A.}
\newblock {\em Handbook of mathematical functions with formulas, graphs, and
  mathematical tables}, vol.~55.
\newblock US Government printing office, 1964.

\bibitem{Alcacer:2026aa}
{\sc Alcacer, A., Epifanio, I., Mair, S., and M\o{}rup, M.}
\newblock {A Survey on Archetypal Analysis}.
\newblock {\em arXiv:2504.12392\/} (2026).

\bibitem{andersdotterSteerableNeuralODEs2026a}
{\sc Andersdotter, E., Persson, D., and Ohlsson, F.}
\newblock Steerable neural odes on homogeneous spaces.
\newblock {\em arXiv preprint arXiv:2605.11133\/} (2026).

\bibitem{avramidiHeatKernelMethod2015}
{\sc Avramidi, I.}
\newblock {\em Heat {{Kernel Method}} and Its {{Applications}}}.
\newblock Springer International Publishing, Cham, 2015.

\bibitem{bambergerBundleNeuralNetworks2024a}
{\sc Bamberger, J., Barbero, F., Dong, X., and Bronstein, M.}
\newblock Bundle neural network for message diffusion on graphs.
\newblock In {\em International Conference on Learning Representations\/}
  (2025), vol.~2025, pp.~16788--16813.

\bibitem{baerSpin2011}
{\sc B{\"a}r, C.}
\newblock Spin geometry, 2011.

\bibitem{barboniTrainingInfinitelyDeep2026}
{\sc Barboni, R., de~Hoop, M.~V., Furuya, T., and Peyr{\'e}, G.}
\newblock Training infinitely deep and wide transformers.
\newblock {\em arXiv preprint arXiv:2605.17660\/} (2026).

\bibitem{barthMetricsRiemannianManifolds2025a}
{\sc Barth, L.~S., Fahimi, H., Joharinad, P., Jost, J., and Keck, J.}
\newblock Metrics and {{Riemannian Manifolds}}.
\newblock In {\em Data {{Visualization}} with {{Category Theory}} and
  {{Geometry}}: {{With}} a {{Critical Analysis}} and {{Refinement}} of
  {{UMAP}}}, L.~S. Barth, H.~Fahimi, P.~Joharinad, J.~Jost, and J.~Keck, Eds.
  Springer Nature Switzerland, Cham, 2025, pp.~25--104.

\bibitem{batardHeatEquationsVector2011}
{\sc Batard, T.}
\newblock Heat {{Equations}} on {{Vector Bundles}}---{{Application}} to {{Color
  Image Regularization}}.
\newblock {\em Journal of Mathematical Imaging and Vision 41}, 1 (Sept. 2011),
  59--85.

\bibitem{batardCovariantDerivativesTheir2014}
{\sc Batard, T., and Bertalm{\'\i}o, M.}
\newblock On {{Covariant Derivatives}} and {{Their Applications}} to {{Image
  Regularization}}.
\newblock {\em SIAM Journal on Imaging Sciences 7}, 4 (Jan. 2014), 2393--2422.

\bibitem{batardPolyakovActionRGEquivariant2012}
{\sc Batard, T., and Sochen, N.}
\newblock Polyakov {{Action}} on ({$\rho$},{{G}})-{{Equivariant Functions
  Application}} to {{Color Image Regularization}}.
\newblock In {\em Scale {{Space}} and {{Variational Methods}} in {{Computer
  Vision}}}, A.~M. Bruckstein, B.~M. {ter Haar Romeny}, A.~M. Bronstein, and
  M.~M. Bronstein, Eds., vol.~6667. Springer Berlin Heidelberg, Berlin,
  Heidelberg, 2012, pp.~483--494.

\bibitem{batardClassGeneralizedLaplacians2014}
{\sc Batard, T., and Sochen, N.}
\newblock A {{Class}} of {{Generalized Laplacians}} on {{Vector Bundles
  Devoted}} to {{Multi-Channel Image Processing}}.
\newblock {\em Journal of Mathematical Imaging and Vision 48}, 3 (Mar. 2014),
  517--543.

\bibitem{baumEichfeldtheorieEinfuehrungDifferentialgeometrie2014}
{\sc Baum, H.}
\newblock {\em {Eichfeldtheorie: Eine Einf\"uhrung in die Differentialgeometrie
  auf Faserb\"undeln}}.
\newblock Springer Berlin Heidelberg, Berlin, Heidelberg, 2014.

\bibitem{belkinTheoreticalFoundationLaplacianbased2008}
{\sc Belkin, M., and Niyogi, P.}
\newblock Towards a theoretical foundation for {{Laplacian-based}} manifold
  methods.
\newblock {\em Journal of Computer and System Sciences 74}, 8 (Dec. 2008),
  1289--1308.

\bibitem{berlineHeatKernelsDirac2004}
{\sc Berline, N., Getzler, E., and Vergne, M.}
\newblock {\em Heat Kernels and {{Dirac}} Operators}.
\newblock Grundlehren Text Editions. Springer, Berlin ; New York, 2004.

\bibitem{bertozziDiffuseInterfaceModels2012}
{\sc Bertozzi, A.~L., and Flenner, A.}
\newblock Diffuse {{Interface Models}} on {{Graphs}} for {{Classification}} of
  {{High Dimensional Data}}.
\newblock {\em Multiscale Modeling \& Simulation 10}, 3 (Jan. 2012),
  1090--1118.

\bibitem{biswalUniversalApproximationMeanField2024}
{\sc Biswal, S., Elamvazhuthi, K., and Sonthalia, R.}
\newblock Universal approximation of mean-field models via transformers.
\newblock {\em arXiv preprint arXiv:2410.16295\/} (2024).

\bibitem{Blumensath:2009uj}
{\sc Blumensath, T., and Davies, M.~E.}
\newblock {Sampling Theorems for Signals From the Union of Finite-Dimensional
  Linear Subspaces}.
\newblock {\em IEEE Trans. Information Theory 55}, 4 (2009), 1872--1882.

\bibitem{bodnarNeuralSheafDiffusion2023}
{\sc Bodnar, C., Di~Giovanni, F., Chamberlain, B., Lio, P., and Bronstein, M.}
\newblock Neural sheaf diffusion: A topological perspective on heterophily and
  oversmoothing in gnns.
\newblock {\em Advances in Neural Information Processing Systems 35\/} (2022),
  18527--18541.

\bibitem{bronsteinGeometricDeepLearning2021}
{\sc Bronstein, M.~M., Bruna, J., Cohen, T., and Veli{\v{c}}kovi{\'c}, P.}
\newblock Geometric deep learning: Grids, groups, graphs, geodesics, and
  gauges.
\newblock {\em arXiv preprint arXiv:2104.13478\/} (2021).

\bibitem{burgerAnalysisMeanfieldModels}
{\sc Burger, M., Kabri, S., Korolev, Y., Roith, T., and Weigand, L.}
\newblock Analysis of mean-field models arising from self-attention dynamics in
  transformer architectures with layer normalization.
\newblock {\em Philosophical transactions. Series A, Mathematical, physical,
  and engineering sciences 383}, 2298, 20240233.

\bibitem{calvelloContinuumAttentionNeural2025a}
{\sc Calvello, E., Kovachki, N.~B., Levine, M.~E., and Stuart, A.~M.}
\newblock Continuum {{Attention}} for {{Neural Operators}}.
\newblock {\em Journal of Machine Learning Research 26}, 300 (2025), 1--52.

\bibitem{casselBundleScaleSpaces2025}
{\sc Cassel, J., Schlindwein, F., Albers, P., and Schn{\"o}rr, C.}
\newblock Bundle {{Scale Spaces}} and~{{Local Gauge Symmetries}} for~{{Graph
  Networks}}.
\newblock In {\em Scale {{Space}} and {{Variational Methods}} in {{Computer
  Vision}}\/} (Cham, 2025), T.~A. Bubba, R.~Gaburro, S.~Gazzola,
  K.~Papafitsoros, M.~Pereyra, and C.-B. Sch{\"o}nlieb, Eds., Springer Nature
  Switzerland, pp.~245--257.

\bibitem{cassel2025yangmillsmeetsdata}
{\sc Cassel, J., Schlindwein, F., Albers, P., and Schn{\"o}rr, C.}
\newblock Yang-mills meets data.
\newblock {\em arXiv preprint arXiv:2510.19431\/} (2025).

\bibitem{castinUnifiedPerspectiveDynamics2026}
{\sc Castin, V., Ablin, P., Carrillo, J.~A., and Peyr{\'e}, G.}
\newblock A unified perspective on the dynamics of deep transformers.
\newblock {\em arXiv preprint arXiv:2501.18322\/} (2025).

\bibitem{chavelEigenvaluesRiemannianGeometry1984}
{\sc Chavel, I.}
\newblock {\em Eigenvalues in {{Riemannian}} Geometry}.
\newblock No.~115 in Pure and Applied Mathematics. Academic Press, Orlando,
  1984.

\bibitem{coifmanDiffusionMaps2006}
{\sc Coifman, R.~R., and Lafon, S.}
\newblock Diffusion maps.
\newblock {\em Applied and Computational Harmonic Analysis 21}, 1 (July 2006),
  5--30.

\bibitem{craneGeodesicsHeatNew2013}
{\sc Crane, K., Weischedel, C., and Wardetzky, M.}
\newblock Geodesics in heat: {{A}} new approach to computing distance based on
  heat flow.
\newblock {\em ACM Transactions on Graphics 32}, 5 (Sept. 2013), 1--11.

\bibitem{craneHeatMethodDistance2017}
{\sc Crane, K., Weischedel, C., and Wardetzky, M.}
\newblock The heat method for distance computation.
\newblock {\em Communications of the ACM 60}, 11 (Oct. 2017), 90--99.

\bibitem{curryHeatKernelAttention2026}
{\sc Curry, J.}
\newblock Heat kernel attention: Provable sparsity via diffusion dynamics.
\newblock {\em Available at SSRN 5959898\/} (2025).

\bibitem{Cutler:1994aa}
{\sc Cutler, A., and Breiman, L.}
\newblock {Archetypical Analysis}.
\newblock {\em Technometrics 36}, 4 (1994), 338--347.

\bibitem{desbrunDiscreteExteriorCalculus2005}
{\sc Desbrun, M., Hirani, A.~N., Leok, M., and Marsden, J.~E.}
\newblock Discrete exterior calculus.
\newblock {\em arXiv preprint math/0508341\/} (2005).

\bibitem{Dierkes:2010aa}
{\sc Dierkes, U., Hildebrandt, S., and Sauvigny, F.}
\newblock {\em {Minimal Surfaces}}, 2nd~ed.
\newblock Springer, 2010.

\bibitem{dosovitskiyImageWorth16x162021}
{\sc Dosovitskiy, A., Beyer, L., Kolesnikov, A., Weissenborn, D., Zhai, X.,
  Unterthiner, T., Dehghani, M., Minderer, M., Heigold, G., Gelly, S.,
  Uszkoreit, J., and Houlsby, N.}
\newblock An {{Image}} is {{Worth}} 16x16 {{Words}}: {{Transformers}} for
  {{Image Recognition}} at {{Scale}}, June 2021.

\bibitem{edelsbrunner2010computational}
{\sc Edelsbrunner, H., and Harer, J.}
\newblock {\em Computational topology: an introduction}.
\newblock American Mathematical Soc., 2010.

\bibitem{Fel:2026aa}
{\sc Fel, T., Wang, B., Lepori, M.~A., Kowal, M., Lee, A., Balestriero, R.,
  Joseph, S., Lubana, E.~S., Konkle, T., Ba, D., and Wattenberg, M.}
\newblock {Into the Rabbit Hull: From Task-Relevant Concepts in DINO to
  Minkowsky Geometry}.
\newblock In {\em ICLR\/} (2026).

\bibitem{furuyaFunctionGraphTransformers2026}
{\sc Furuya, T., de~Hoop, M.~V., and Lassas, M.}
\newblock Transformers through the lens of support-preserving maps between
  measures.
\newblock {\em arXiv preprint arXiv:2509.25611\/} (2025).

\bibitem{furuyaTransformersLensSupportpreserving2025}
{\sc Furuya, T., de~Hoop, M.~V., and Lassas, M.}
\newblock Transformers through the lens of support-preserving maps between
  measures.
\newblock {\em arXiv preprint arXiv:2509.25611\/} (2025).

\bibitem{furuyaTransformersAreUniversal2025}
{\sc Furuya, T., {de Hoop}, M.~V., and Peyr{\'e}, G.}
\newblock Transformers are {{Universal In-context Learners}}.
\newblock {\em International Conference on Learning Representations 2025\/}
  (May 2025), 80820--80845.

\bibitem{gaoGeometrySynchronizationProblems2019}
{\sc Gao, T., Brodzki, J., and Mukherjee, S.}
\newblock The geometry of synchronization problems and learning group actions.
\newblock {\em Discrete \& Computational Geometry 65}, 1 (2021), 150--211.

\bibitem{gattringerQuantumChromodynamicsLattice2010}
{\sc Gattringer, C., and Lang, C.~B.}
\newblock {\em Quantum {{Chromodynamics}} on the {{Lattice}}: {{An Introductory
  Presentation}}}, vol.~788 of {\em Lecture {{Notes}} in {{Physics}}}.
\newblock Springer, Berlin, Heidelberg, 2010.

\bibitem{gerkenGeometricDeepLearning2021}
{\sc Gerken, J.~E., Aronsson, J., Carlsson, O., Linander, H., Ohlsson, F.,
  Petersson, C., and Persson, D.}
\newblock Geometric deep learning and equivariant neural networks.
\newblock {\em Artificial Intelligence Review 56}, 12 (2023), 14605--14662.

\bibitem{geshkovskiMathematicalPerspectiveTransformers2025}
{\sc Geshkovski, B., Letrouit, C., Polyanskiy, Y., and Rigollet, P.}
\newblock A mathematical perspective on transformers.
\newblock {\em Bulletin of the American Mathematical Society 62}, 3 (Apr.
  2025), 427--479.

\bibitem{geshkovskiMeasuretoMeasureInterpolationUsing2026}
{\sc Geshkovski, B., Rigollet, P., and {Ruiz-Balet}, D.}
\newblock Measure-to-{{Measure Interpolation Using Transformers}}.
\newblock {\em Foundations of Computational Mathematics\/} (June 2026).

\bibitem{grigoryanHeatKernelAnalysis2012}
{\sc Grigor'yan, A.}
\newblock {\em Heat {{Kernel}} and {{Analysis}} on {{Manifolds}}}, vol.~47 of
  {\em {{AMS}}/{{IP Studies}} in {{Advanced Mathematics}}}.
\newblock American Mathematical Society, Providence, Rhode Island, Nov. 2012.

\bibitem{grossTopologicalGraphTheory1987}
{\sc Gross, J.~L., and Tucker, T.~W.}
\newblock {\em Topological Graph Theory}.
\newblock Willey Interscience Series in Discrete Mathematics and Optimization.
  J.Wiley \& sons, New York Chichester Brisbane [etc], 1987.

\bibitem{guMambaLinearTimeSequence2024}
{\sc Gu, A.}
\newblock Mamba: Linear-time sequence modeling with selective state spaces.
\newblock {\em arXiv preprint arXiv:2312.00752\/} (2023).

\bibitem{guneysuSmoothHeatKernels2017}
{\sc G{\"u}neysu, B.}
\newblock Smooth {{Heat Kernels}} on {{Vector Bundles}}.
\newblock In {\em Covariant {{Schr\"odinger Semigroups}} on {{Riemannian
  Manifolds}}}, B.~G{\"u}neysu, Ed. Springer International Publishing, Cham,
  2017, pp.~21--26.

\bibitem{hamiltonMathematicalGaugeTheory2017}
{\sc Hamilton, M.~J.}
\newblock {\em Mathematical {{Gauge Theory}}}.
\newblock Universitext. Springer International Publishing, Cham, 2017.

\bibitem{haslhoferLecturesMeanCurvature2024a}
{\sc Haslhofer, R.}
\newblock Lectures on mean curvature flow of surfaces.
\newblock {\em arXiv preprint arXiv:2105.10485\/} (2021).

\bibitem{heinGraphsManifoldsWeak2005}
{\sc Hein, M., Audibert, J.-Y., and Von~Luxburg, U.}
\newblock From {{Graphs}} to {{Manifolds}} -- {{Weak}} and {{Strong Pointwise
  Consistency}} of {{Graph Laplacians}}.
\newblock In {\em Learning {{Theory}}}, D.~Hutchison, T.~Kanade, J.~Kittler,
  J.~M. Kleinberg, F.~Mattern, J.~C. Mitchell, M.~Naor, O.~Nierstrasz,
  C.~Pandu~Rangan, B.~Steffen, M.~Sudan, D.~Terzopoulos, D.~Tygar, M.~Y. Vardi,
  G.~Weikum, P.~Auer, and R.~Meir, Eds., vol.~3559. Springer Berlin Heidelberg,
  Berlin, Heidelberg, 2005, pp.~470--485.

\bibitem{heinGraphLaplaciansTheir2007a}
{\sc Hein, M., Audibert, J.-Y., and von Luxburg, U.}
\newblock Graph {{Laplacians}} and their {{Convergence}} on {{Random
  Neighborhood Graphs}}.
\newblock {\em Journal of Machine Learning Research 8}, 48 (2007), 1325--1368.

\bibitem{horiMirrorSymmetry2003a}
{\sc Hori, K.}, Ed.
\newblock {\em Mirror Symmetry}.
\newblock No.~v. 1 in Clay Mathematics Monographs. American Mathematical
  Society ; Clay Mathematics Institute, Providence, RI : Cambridge, MA, 2003.

\bibitem{huiskenFlowMeanCurvature1984}
{\sc Huisken, G.}
\newblock Flow by mean curvature of convex surfaces into spheres.
\newblock {\em Journal of Differential Geometry 20}, 1 (Jan. 1984).

\bibitem{husemollerFibre1994}
{\sc Husem{\"o}ller, D.}
\newblock {\em Fibre bundles}, 3. ed~ed.
\newblock No.~20 in Graduate texts in mathematics. Springer, New York
  Heidelberg, 1994.

\bibitem{jiangGaugeTheoryGraphs2023}
{\sc Jiang, S.}
\newblock Gauge theory on graphs.
\newblock {\em arXiv preprint arXiv:2211.17195\/} (2022).

\bibitem{jostRiemannianGeometryGeometric2017}
{\sc Jost, J.}
\newblock {\em Riemannian {{Geometry}} and {{Geometric Analysis}}}.
\newblock Universitext. Springer International Publishing, Cham, 2017.

\bibitem{leeRiemannianManifoldsIntroduction1997}
{\sc Lee, J.~M.}
\newblock {\em Riemannian Manifolds: An Introduction to Curvature}.
\newblock No.~176 in Graduate Texts in Mathematics. Springer, New York, 1997.

\bibitem{leokDiscreteTheoryConnections2005}
{\sc Leok, M., Marsden, J.~E., and Weinstein, A.~D.}
\newblock A discrete theory of connections on principal bundles.
\newblock {\em arXiv preprint math/0508338\/} (2005).

\bibitem{linSurveyTransformers2021}
{\sc Lin, T., Wang, Y., Liu, X., and Qiu, X.}
\newblock A survey of transformers.
\newblock {\em AI open 3\/} (2022), 111--132.

\bibitem{liuSwinTransformerHierarchical2021}
{\sc Liu, Z., Lin, Y., Cao, Y., Hu, H., Wei, Y., Zhang, Z., Lin, S., and Guo,
  B.}
\newblock Swin transformer: Hierarchical vision transformer using shifted
  windows.
\newblock In {\em 2021 IEEE/CVF international conference on computer vision
  (ICCV)\/} (2021), Ieee, pp.~9992--10002.

\bibitem{Lu:2008vv}
{\sc Lu, Y.~M., and Do, M.~N.}
\newblock {A Theory for Sampling Signals From a Union of Subspaces}.
\newblock {\em IEEE Trans. Signal Proc. 56}, 6 (2008), 2334--2345.

\bibitem{malladiImageProcessingFlows1996}
{\sc Malladi, R., and Sethian, J.}
\newblock Image {{Processing}}: {{Flows}} under {{Min}}/{{Max Curvature}} and
  {{Mean Curvature}}.
\newblock {\em Graphical Models and Image Processing 58}, 2 (Mar. 1996),
  127--141.

\bibitem{martinINTRODUCTIONMEANCURVATURE}
{\sc MART{\'I}N, F., and P{\'e}rez, J.}
\newblock An introduction to the mean curvature flow.
\newblock In {\em XXIII International Fall Workshop on Geometry and Physics,
  held in Granada. https://www. ugr. es/jpgarcia/investigacion. html\/} (2014).

\bibitem{mcinnesUMAPUniformManifold2020a}
{\sc McInnes, L., Healy, J., and Melville, J.}
\newblock Umap: Uniform manifold approximation and projection for dimension
  reduction.
\newblock {\em arXiv preprint arXiv:1802.03426\/} (2018).

\bibitem{merrimanMotionMultipleJunctions1994}
{\sc Merriman, B., Bence, J.~K., and Osher, S.~J.}
\newblock Motion of {{Multiple Junctions}}: {{A Level Set Approach}}.
\newblock {\em Journal of Computational Physics 112}, 2 (June 1994), 334--363.

\bibitem{milliereAlignmentProblemContext2023}
{\sc Milli{\`e}re, R.}
\newblock The alignment problem in context.
\newblock {\em arXiv preprint arXiv:2311.02147\/} (2023).

\bibitem{milnor1974characteristic}
{\sc Milnor, J.~W., and Stasheff, J.~D.}
\newblock {\em Characteristic classes}.
\newblock No.~76 in Annals of Mathematical Studies. Princeton University Press,
  1974.

\bibitem{muComprehensiveSurveyMixtureofExperts2026}
{\sc Mu, S., and Lin, S.}
\newblock A {{Comprehensive Survey}} of {{Mixture-of-Experts}}: {{Algorithms}},
  {{Theory}}, and {{Applications}}.
\newblock {\em arXiv preprint}, arXiv:2503.07137 (Jan. 2026).

\bibitem{ndumuHeatKernelExpansions2009}
{\sc Ndumu, M.~N.}
\newblock Heat kernel expansions in vector bundles.
\newblock {\em Nonlinear Analysis: Theory, Methods \& Applications 71}, 12
  (Dec. 2009), e445--e473.

\bibitem{norrisPathIntegralFormulae1993a}
{\sc Norris, J.~R.}
\newblock Path integral formulae for heat kernels and their derivatives.
\newblock {\em Probability Theory and Related Fields 94}, 4 (Dec. 1993),
  525--541.

\bibitem{ossermanMinimalSurfacesGauss1980}
{\sc Osserman, R.}
\newblock Minimal {{Surfaces}}, {{Gauss Maps}}, {{Total Curvature}},
  {{Eigenvalue Estimates}}, and {{Stability}}.
\newblock In {\em The {{Chern Symposium}} 1979\/} (New York, NY, 1980), W.-Y.
  Hsiang, S.~Kobayashi, I.~M. Singer, J.~Wolf, H.-H. Wu, and A.~Weinstein,
  Eds., Springer, pp.~199--227.

\bibitem{Osserman:1986aa}
{\sc Osserman, R.}
\newblock {\em {A Survey of Minimal Surfaces}}.
\newblock Dover Publications, Inc., 1986.

\bibitem{ruanUnderstandingHowAttention2024}
{\sc Ruan, T., and Zhang, S.}
\newblock Towards understanding how attention mechanism works in deep learning.
\newblock {\em arXiv preprint}, arXiv:2412.18288 (Dec. 2024).

\bibitem{sanderSinkformersTransformersDoubly2022}
{\sc Sander, M.~E., Ablin, P., Blondel, M., and Peyr{\'e}, G.}
\newblock Sinkformers: {{Transformers}} with {{Doubly Stochastic Attention}}.
\newblock In {\em Proceedings of {{The}} 25th {{International Conference}} on
  {{Artificial Intelligence}} and {{Statistics}}\/} (May 2022), PMLR,
  pp.~3515--3530.

\bibitem{Seth:2016aa}
{\sc Seth, S., and Eugster, M.}
\newblock {Probabilistic Archetypal Analysis}.
\newblock {\em Machine Learning 102}, 1 (2016), 85--113.

\bibitem{sherryDiffusionShockPDEs2026}
{\sc Sherry, F.~M., Schaefer, K., and Duits, R.}
\newblock Diffusion--{{Shock PDEs}} for {{Deep Learning}} on
  {{Position}}--{{Orientation Space}}.
\newblock {\em Journal of Mathematical Imaging and Vision 68}, 3 (May 2026),
  17.

\bibitem{shihTransformersNeuralOperators2025}
{\sc Shih, B., Peyvan, A., Zhang, Z., and Karniadakis, G.~E.}
\newblock Transformers as neural operators for solutions of differential
  equations with finite regularity.
\newblock {\em Computer Methods in Applied Mechanics and Engineering 434\/}
  (Feb. 2025), 117560.

\bibitem{singerGraphManifoldLaplacian2006a}
{\sc Singer, A.}
\newblock From graph to manifold {{Laplacian}}: {{The}} convergence rate.
\newblock {\em Applied and Computational Harmonic Analysis 21}, 1 (July 2006),
  128--134.

\bibitem{singerVectorDiffusionMaps2011}
{\sc Singer, A., and Wu, H.-T.}
\newblock Vector diffusion maps and the connection {{Laplacian}}.
\newblock {\em Communications on Pure and Applied Mathematics 65}, 8 (Aug.
  2012), 1067--1144.

\bibitem{sipioCurvedSpacetimeTransformer2025}
{\sc Sipio, R.~D., {Diaz-Rodriguez}, J., and Serrano, L.}
\newblock The {{Curved Spacetime}} of {{Transformer Architectures}}.
\newblock {\em arXiv preprint}, arXiv:2511.03060 (Nov. 2025).

\bibitem{duitsTotalVariationMean2019}
{\sc Smets, B.~M., Portegies, J., St-Onge, E., and Duits, R.}
\newblock Total variation and mean curvature pdes on the homogeneous space of
  positions and orientations.
\newblock {\em Journal of Mathematical Imaging and Vision 63}, 2 (2021),
  237--262.

\bibitem{smoczykMeanCurvatureFlow2012}
{\sc Smoczyk, K.}
\newblock Mean {{Curvature Flow}} in {{Higher Codimension}}: {{Introduction}}
  and {{Survey}}.
\newblock In {\em Global {{Differential Geometry}}\/} (Berlin, Heidelberg,
  2012), C.~B{\"a}r, J.~Lohkamp, and M.~Schwarz, Eds., Springer, pp.~231--274.

\bibitem{sochenGeneralFrameworkLow1998}
{\sc Sochen, N., Kimmel, R., and Malladi, R.}
\newblock A general framework for low level vision.
\newblock {\em IEEE transactions on image processing: a publication of the IEEE
  Signal Processing Society 7}, 3 (1998), 310--318.

\bibitem{suRoFormerEnhancedTransformer2024}
{\sc Su, J., Ahmed, M., Lu, Y., Pan, S., Bo, W., and Liu, Y.}
\newblock {{RoFormer}}: {{Enhanced}} transformer with {{Rotary Position
  Embedding}}.
\newblock {\em Neurocomputing 568\/} (Feb. 2024), 127063.

\bibitem{Taubes:2011aa}
{\sc Taubes, C.~H.}
\newblock {\em {Differential Geometry: Bundles, Connections, Metrics and
  Curvature}}.
\newblock Oxford Univ. Press, 2011.

\bibitem{trillosFermatDistancesMetric2023}
{\sc Trillos, N.~G., Little, A., McKenzie, D., and Murphy, J.~M.}
\newblock Fermat {{Distances}}: {{Metric Approximation}}, {{Spectral
  Convergence}}, and {{Clustering Algorithms}}, July 2023.

\bibitem{vangennipMeanCurvatureThreshold2014}
{\sc {van Gennip}, Y., Guillen, N., Osting, B., and Bertozzi, A.~L.}
\newblock Mean {{Curvature}}, {{Threshold Dynamics}}, and {{Phase Field
  Theory}} on {{Finite Graphs}}.
\newblock {\em Milan Journal of Mathematics 82}, 1 (June 2014), 3--65.

\bibitem{varadhanBehaviorFundamentalSolution1967}
{\sc Varadhan, S. R.~S.}
\newblock On the behavior of the fundamental solution of the heat equation with
  variable coefficients.
\newblock {\em Communications on Pure and Applied Mathematics 20}, 2 (1967),
  431--455.

\bibitem{vaswaniAttentionAllYou2023}
{\sc Vaswani, A., Shazeer, N., Parmar, N., Uszkoreit, J., Jones, L., Gomez,
  A.~N., Kaiser, {\L}., and Polosukhin, I.}
\newblock Attention is all you need.
\newblock In {\em Proceedings of the 31st {{International Conference}} on
  {{Neural Information Processing Systems}}\/} (Red Hook, NY, USA, Dec. 2017),
  {{NIPS}}'17, Curran Associates Inc., pp.~6000--6010.

\bibitem{velickovicGraphAttentionNetworks2018}
{\sc Veli{\v{c}}kovi{\'c}, P., Cucurull, G., Casanova, A., Romero, A., Lio, P.,
  and Bengio, Y.}
\newblock Graph attention networks.
\newblock {\em arXiv preprint arXiv:1710.10903\/} (2017).

\bibitem{wangCurvatureMeetsBispectrum2025}
{\sc Wang, H., and Wang, K.}
\newblock Curvature {{Meets Bispectrum}}: {{A Correspondence Theory}} for
  {{Transformer Gauge Invariants}}.

\bibitem{wangMaximalGaugeSymmetry2025}
{\sc Wang, H., and Wang, K.}
\newblock Maximal {{Gauge Symmetry}} in {{Transformer Architectures}}.

\bibitem{wangMovingLeastsquareMethod2010}
{\sc Wang, H.-Y., Xiang, D.-H., and Zhou, D.-X.}
\newblock Moving least-square method in learning theory.
\newblock {\em Journal of Approximation Theory 162}, 3 (Mar. 2010), 599--614.

\bibitem{weiler2023EquivariantAndCoordinateIndependentCNNs}
{\sc Weiler, M., Forr{\'e}, P., Verlinde, E., and Welling, M.}
\newblock {\em {Equivariant and Coordinate Independent Convolutional
  Networks}}.
\newblock 2023.

\bibitem{Wimalajeewa:2015tl}
{\sc Wimalajeewa, T., Eldar, Y.~C., and Varshney, P.~K.}
\newblock {Subspace Recovery From Structured Union of Subspaces}.
\newblock {\em IEEE Trans. Information Theory 61}, 4 (2015), 2101--2114.

\end{thebibliography}
